\documentclass[11pt,a4paper]{article}
\usepackage[margin=25mm]{geometry}
\usepackage[T1]{fontenc}
\usepackage{lmodern}
\usepackage{amsmath,amsthm,amssymb,mathtools,mathrsfs}
\usepackage{microtype}
\usepackage{enumitem,booktabs}
\usepackage[font=small,labelfont=bf,labelsep=period]{caption}
\usepackage[numbers,sort&compress]{natbib}
\usepackage[hidelinks,bookmarksopen,bookmarksopenlevel=1]{hyperref}
\hypersetup{
    pdftitle={Filter stability and local asymptotic normality for hidden switching diffusions},
    pdfauthor={Yuzhong Cheng},
    pdfsubject={Nonlinear filtering and statistical inference for switching diffusions},
    pdfkeywords={Filter stability, Nonlinear filtering, Hidden switching diffusion, Local asymptotic normality, High-frequency observations, Missing information, 60G35, 62M05, 60J60, 62F12, 93E11}
}

\theoremstyle{plain}
\newtheorem{proposition}{Proposition}[section]
\newtheorem{theorem}[proposition]{Theorem}
\newtheorem{lemma}[proposition]{Lemma}
\newtheorem{corollary}[proposition]{Corollary}
\theoremstyle{definition}

\newtheorem{remark}[proposition]{Remark}

\newcommand{\R}{\mathbb R}
\newcommand{\E}{\mathbb E}
\newcommand{\dd}{\,\mathrm d}
\newcommand{\diag}{\operatorname{diag}}
\newcommand{\Prob}{\mathbb P}

\newcommand{\Cov}{\operatorname{Cov}}

\makeatletter
\newcommand{\namedcondition}[2]{%
  \MakeLinkTarget*{condition.#1}%
  \begingroup\def\@currentlabel{(#1)}\label{#2}\endgroup
  \textbf{(#1)}}
\makeatother

\title{\bfseries Filter stability and local asymptotic normality\\
    for hidden switching diffusions}
\author{Yuzhong Cheng\\[3pt]
    \normalsize Institute of Mathematics for Industry, Kyushu University\\
    \small\href{mailto:cheng.yuzhong.451@m.kyushu-u.ac.jp}{\texttt{cheng.yuzhong.451@m.kyushu-u.ac.jp}}}
\date{}

\begin{document}
\maketitle

\begin{abstract}
	How much information is lost when a switching diffusion is observed
	only through its positions at discrete times? We group regimes by
	covariance matrix. Under continuous observation, quadratic variation
	reveals the active group.
	The within-group filter forgets its initial distribution exponentially
	in elapsed time, uniformly in the drift and the position record.
	For drift and switching parameters, the first two filter derivatives
	forget exponentially in $L^q$, even with unbounded drift and
	position-dependent rates. The stationary filter gradient is a series
	of conditional covariances between the filter error and past score
	increments.
	For $\Delta_n\to0$, $T_n=n\Delta_n\to\infty$ and $n\Delta_n^2\to0$,
	we establish local asymptotic normality at rates $\sqrt n$ for diffusion
	parameters and $\sqrt{T_n}$ for drift and switching parameters.
	To our knowledge, this is the first such result for discretely observed
	switching diffusions with hidden regimes. Positions retain all diffusion
	information and, when covariances distinguish the regimes, all drift
	and switching information. With diffusion parameters fixed,
	discrete and continuous position records carry the same limiting
	information without $n\Delta_n^2\to0$.
	In a run-and-tumble example, positions retain an estimated $49.0\%$ to
	$94.5\%$ of the drift and switching information across directions.
	In an active/passive model, they retain all information about the
	variances and both group transition rates.
\end{abstract}

\begingroup\small
\noindent\textbf{Keywords.} Filter stability, Nonlinear filtering, Hidden switching diffusion, Local asymptotic normality, High-frequency observations, Missing information.\par
\smallskip
\noindent\textbf{2020 Mathematics Subject Classification.}
Primary 60G35, 62M05. Secondary 60J60, 62F12, 93E11.\par
\endgroup

\section{Introduction}\label{sec:introduction}
\subsection{What positions reveal}\label{sec:intro-background}\label{sec:model}
A particle reverses its direction of propulsion at a constant rate.
If we observed the reversals, we could estimate this rate by dividing
their number by the observation time. Suppose
that we record only the position of the particle, subject to thermal
noise. How much precision do we lose? Can we recover it by sampling more
frequently?

The same questions arise whenever a hidden state governs the dynamics
of an observed process. A change of behavior can alter both the speed
and the variability of an animal's movements
\citep{Blackwell1997,MichelotBlackwell2019}. A change of market regime
can affect both the expected return and the volatility of an asset
\citep{Hamilton1989,AngTimmermann2012,BuffingtonElliott2002,ZhouYin2003}. In run-and-tumble motion, a reversal changes
the direction of propulsion while leaving the thermal diffusivity
unchanged \citep{TailleurCates2008,SolonCatesTailleur2015,SantraOlsenGupta2024}. Switching diffusions
\citep{MaoYuan2006,YinZhu2010} provide a common model for these examples.

On a filtered probability space $(\mathcal W,\mathscr F,(\mathscr F_t)_{t\ge0},\Prob_\theta)$
satisfying the usual conditions, the joint process
$Z^\theta\coloneqq(X^\theta,\Lambda^\theta)$ satisfies
\begin{equation}\label{eq:physical-model}
	\dd X_t^\theta=b_{\Lambda_{t-}^\theta}(X_t^\theta;\alpha)\dd t
	+\sigma_{\Lambda_{t-}^\theta}(X_t^\theta;\beta)\dd B_t,
\end{equation}
where $X_t^\theta\in\R^d$ is the position, $\Lambda_t^\theta\in\mathcal S\coloneqq \{1,\ldots,N\}$
is the regime, for integers $d,N\ge1$, and $B$ is a
$d$-dimensional $(\mathscr F_t)$-Brownian motion. The functions
$b_i(x;\alpha)$ and $\sigma_i(x;\beta)$ take values in
$\R^d$ and $\R^{d\times d}$, respectively. At state $(x,i)$, the regime
jumps to $j\ne i$ at rate $q_{ij}(x;\gamma)\ge0$. On
$\{\Lambda_t^\theta=i\}$,
$\Prob_\theta(\Lambda_{t+h}^\theta=j\mid\mathscr F_t)=q_{ij}(X_t^\theta;\gamma)h+o(h)$
as $h\downarrow0$. The pair $Z^\theta$ is Markov, but in general neither
$X^\theta$ nor $\Lambda^\theta$ is Markov on its own.
Set $A_i\coloneqq \sigma_i\sigma_i^\top$, $q_{ii}\coloneqq -\sum_{j\ne i}q_{ij}$ and
$Q\coloneqq (q_{ij})_{i,j=1}^N$. The Brownian and Poisson driving noises are
mutually independent and independent of $Z_0^\theta\sim\varpi$. See
\citet[Section~2]{NguyenYinZhu2017} for the Poisson construction.

Write the model parameter as $\theta\coloneqq(\alpha^\top,\beta^\top,\gamma^\top)^\top$. The parameter domain is
$\Theta\coloneqq \Theta_\alpha\times\Theta_\beta\times\Theta_\gamma
\subset\R^{p_\alpha}\times\R^{p_\beta}\times\R^{p_\gamma}$, with
$p\coloneqq p_\alpha+p_\beta+p_\gamma$, compact and convex coordinate
domains and the true parameter $\theta_0\in\operatorname{int}\Theta$.
Unless another parameter is specified, $b_i(x)$, $\sigma_i(x)$, $A_i(x)$,
$q_{ij}(x)$ and $Q(x)$ denote the coefficients at $\theta_0$.
Write $(X,\Lambda)\coloneqq(X^{\theta_0},\Lambda^{\theta_0})$ and
$Z\coloneqq(X,\Lambda)$. We observe $X_{t_k}$ at $t_k\coloneqq k\Delta_n$, $0\le k\le n$,
with horizon $T_n\coloneqq n\Delta_n$, $\Delta_n\to0$ and $T_n\to\infty$ as $n \to \infty$.

The leading Gaussian laws of a single normalized increment overlap
even when covariances differ. Over $k$ intervals with $k\to\infty$ and
$k\Delta_n\to0$, the local sample covariance distinguishes separated
matrices while the probability of a switch tends to zero. Over the
same stretch drift differences contribute order $k\Delta_n$ against
noise of order $\sqrt{k\Delta_n}$. They therefore leave uncertainty
about the regime even at high sampling frequencies.

Regimes with the same covariance function form a group. Quadratic
variation of the continuous position record reveals the group, and the regime within its group must be
filtered from the position record. Our central idea is to use this
\emph{covariance partition} to determine how much information positions
retain. We first study the stability of the within-group filter and its
parameter derivatives, and then establish local asymptotic normality (LAN)
for positions alone and for both components on the same grid.

To our knowledge, this paper gives the first characterization of the
local experiment and its information bound for diffusions driven by a
hidden regime and observed at discrete times. Exponential forgetting
of the first two filter derivatives also appears to be new for filters
with position-dependent switching rates, unbounded drift and exactly
observed changes of covariance group. We allow multidimensional
positions and state-dependent coefficients, including the switching
rates.

\subsection{Relation to previous work}\label{sec:intro-previous}
For ergodic diffusions observed at discrete times,
\citet{Gobet2002} proves local asymptotic normality by Malliavin calculus,
working with the transition densities of the observed process. See
\citet{OgiharaUehara2023} for jump-diffusions. Here $X$ alone is generally
not Markov, and the position likelihood integrates over unobserved regime
paths without explicit transition densities, so this approach does not
apply directly. For fixed hidden Markov models,
\citet{BickelRitovRyden1998} establish asymptotic normality of the maximum
likelihood estimator, and \citet{DoucMoulinesRyden2004} treat
autoregressions with Markov regime, as in \citet{Hamilton1989}. A central
tool is exponential forgetting of the initial distribution, which
\citet{LeGlandMevel2000} establish for the prediction filter and its first
derivative. \citet{TadicDoucet2020} prove exponential forgetting of the
higher-order parameter derivatives of the optimal filter in general
state-space models.

When the observed path is available continuously, Girsanov's theorem
expresses the likelihood through a filter. \citet{Chigansky2009} derives
the large-sample properties of the maximum likelihood estimator for a
continuous-time Markov chain observed in white noise, using uniform-in-time
bounds on the parameter derivative of the filter, and
\citet{NadtochiyYin2026} and \citet{EkrenNadtochiy2026} prove consistency
of maximum likelihood for partially observed diffusions observed
continuously. Stability of continuous-time filters for finite-state
signals goes back to \citet{AtarZeitouni1997}, and \citet{CohenFausti2023}
give a projective contraction argument that we adapt. For a finite-state
chain observed in white noise, \citet{ChiganskyvanHandel2007} prove that the
filter is robust to misspecified transition rates and observation function
uniformly in time, using exponential decay of the derivative of the filter
with respect to its initial condition. In these continuous-time results the chain is homogeneous and is observed through a
function of the state in white noise. Here the switching rates depend on
the observed position, the drift entering the observation is unbounded, and
changes of covariance group are observed exactly.
\citet[Section~3]{BorisovSokolov2020} group states with the same
observation noise covariance and use quadratic variation to identify
the current group.
For the diffusion score we adapt the conditioning argument of
\citet{GloterGobet2008}, who showed that local means preserve diffusion
information over a fixed horizon.

\subsection{Filtering the hidden regime}\label{sec:intro-filter}
The likelihood of the sampled positions integrates over unobserved regime
paths and has no explicit form. We work instead with the filter of the
regime given the continuous position record. Four difficulties arise.

First, the filter has two kinds of input. Within a covariance group the
regime affects the positions only through the drift, which is observed in
noise, as for the Wonham filter. Changes of group are observed exactly,
because quadratic variation reveals them, so the filter jumps at these
times onto the new group. The observation noise covariance itself changes
with the group. Proposition~\ref{prop:filter-likelihood} gives the filter
equations and the likelihood of the position record.

Second, forgetting must hold in elapsed time. Asymptotic theory for hidden
Markov models uses forgetting of the initial distribution at each
observation step. Here the transition matrix of an autonomous regime chain
over one sampling interval is $\exp(Q\Delta_n)=I+\Delta_nQ+O(\Delta_n^2)$,
and with position-dependent rates a transition from $(x,i)$ to $j\ne i$ has
probability $q_{ij}(x;\gamma)\Delta_n+o(\Delta_n)$. Mixing per observation
therefore vanishes as the mesh shrinks. We show instead that the
within-group filter contracts in Hilbert's projective metric at rate $2q_*$
per unit time, pathwise, for every drift and every position record, and
that changes of group do not increase the distance
(Theorem~\ref{hg:filter-contraction}). The rate depends only on the lower
bound $q_*$ on the switching rates.

Third, the information depends on the parameter derivatives of the
filter. On a finite window, the derivative of a filtering probability
is a conditional covariance with the score of the joint record.
Conditioning on the positions before changing the law gives a polynomial
bound in the window length for the third derivatives of the filtering
probabilities, even with unbounded drift.
Central differences then transfer the pathwise contraction to the first
two derivatives in $L^q$ (Proposition~\ref{hg:filter-derivatives}).
The gradient of the stationary filter at the true parameter is a sum
of conditional covariances between the filter error and past score
increments (Theorem~\ref{hg:filter-gradient}).

Fourth, the filter uses the continuous position record, but the data are
sampled. Small errors in approximating the score on each unit interval
could accumulate over a growing record. Forgetting lets us approximate
each score increment by a function of a fixed observation window.
Lemma~\ref{hg:projection-lemma} then controls the sum of the
covariances of the centered approximation errors. The mesh can then be sent to
zero before the window grows, so no rate of approximation on a fixed
window is needed.

\subsection{Main results}\label{sec:intro-results}
The results cover complete separation, common covariance and partial
separation, defined in Section~\ref{sec:setting}.
\begin{enumerate}[label=(\roman*),leftmargin=2em]
	\item \emph{Filter stability.} The within-group filter forgets its
	initial distribution exponentially in elapsed time
	(Theorem~\ref{hg:filter-contraction}). Its first two parameter derivatives
	forget exponentially in $L^q$ uniformly near the true parameter
	(Proposition~\ref{hg:filter-derivatives}). The stationary filter exists
	(Proposition~\ref{hg:stationary-filter}) and is twice continuously
	differentiable in $L^q$. Theorem~\ref{hg:filter-gradient} gives a score
	representation of its gradient at the true parameter.

	\item \emph{Local asymptotic normality.} The experiment generated by the
	sampled positions alone is LAN under $n\Delta_n^2\to0$ at rates $\sqrt n$
	and $\sqrt{T_n}$ (Theorem~\ref{thm:hidden-grid-lan}). Its information is
	\[
	\mathcal I_X=\operatorname{diag}(\mathcal I_C,\mathcal J_X),\qquad
	\mathcal J_X\preceq\mathcal I_G ,
	\]
	where $\mathcal I=\operatorname{diag}(\mathcal I_C,\mathcal I_G)$ is the
	information with observed regimes (Theorem~\ref{thm:joint-lan-bound}).
	Positions retain all diffusion information, and under complete separation
	all drift and switching information.

	\item \emph{Recovery from the grid.} With the diffusion parameters fixed,
	sampled positions retain the information of the continuous position
	record whenever $\Delta_n\to0$ and $T_n\to\infty$
	(Proposition~\ref{prop:slow-experiment}).

	\item \emph{Bounds and missing information.} When $\mathcal I_X\succ0$,
	$\mathcal I_X^{-1}$ is the local asymptotic minimax and convolution bound
	for estimators based on positions (Corollary~\ref{cor:minimax}). The loss
	$\mathcal I_G-\mathcal J_X$ is the limiting expected conditional
	covariance of the complete-record score given the positions
	(Remark~\ref{rem:missing-information}).

	\item \emph{Three models.} When the regimes have distinct variances, as
	in Markov-modulated Ornstein--Uhlenbeck dynamics, positions lose no
	information.
	In run-and-tumble motion they retain an estimated $49.0\%$ to $94.5\%$ of
	the drift and switching information at a representative parameter
	(Table~\ref{tab:relative-information}). In an active/passive model, where
	the filter tracks the propulsion sign within the active group and changes
	between the active and passive groups are observed exactly, positions
	retain all information about the variances and the rates of these
	changes, and the loss is confined to the trap, propulsion and reversal
	parameters (Proposition~\ref{prop:ps-information}).
\end{enumerate}

\paragraph*{Organization}
Section~\ref{sec:setting} collects the assumptions and notation.
Section~\ref{sec:filter} studies the filter within covariance groups.
Section~\ref{sec:tuning} gives the two LAN results, the information
with hidden regimes and the resulting bounds for estimation.
Section~\ref{sec:applications} compares the information with observed and
hidden regimes in three models, and Section~\ref{sec:scope} discusses the
scope of the results. Sections~\ref{sec:filter-proofs} and~\ref{sec:lan-proofs}
prove filter stability and LAN for the position experiment, respectively.
Appendix~\ref{app:joint-lan-bounds} proves Theorem~\ref{thm:joint-lan-bound}
by adapting \citet{Gobet2002} and \citet{OgiharaUehara2023}.
Appendix~\ref{app:filter-appendix} derives the filtering formulas and the
second moments of the slow scores. Appendix~\ref{app:models} verifies
the model assumptions and gives the computations for
Tables~\ref{tab:relative-information} and~\ref{tab:ps-information}.

	\subsection{Assumptions and notation}\label{sec:setting}
	\paragraph*{Coordinates and experiments}
	We also write
	$\theta=(\eta^\top,\xi^\top)^\top$ with \emph{diffusion coordinates}
	$\eta\in\R^{p_c}$, $0\le p_c<p$, remaining coordinates $\xi\in\R^{p-p_c}$,
	true value $(\eta_0^\top,\xi_0^\top)^\top$, and
	$\Theta=\Theta_\eta\times\Theta_\xi$ compact and convex. The diffusion
	coordinates contain the diffusion parameters, $\beta=\beta(\eta)$, so
	varying $\xi$ at fixed $\eta$ leaves every $A_i$ unchanged. For the original
	parameters we take $\eta=\beta$ and $\xi=(\alpha^\top,\gamma^\top)^\top$,
	so the diffusion coordinates come first in the rate matrix below.
	Parameter derivatives act on the coefficients through
	$\alpha=\alpha(\eta,\xi)$, $\beta=\beta(\eta)$ and $\gamma=\gamma(\eta,\xi)$.
	An omitted parameter argument in a derivative denotes evaluation at $\theta_0$
	after differentiation, unless another parameter is specified.

	Write $\E_\theta$ for expectation under $\Prob_\theta$, and $\Prob$
	and $\E$ for probability and expectation at $\theta_0$ with initial
	law $\varpi$. Set
	$\Delta_kX\coloneqq X_{t_{k+1}}-X_{t_k}$ and
	$\mathscr X_n\coloneqq\sigma(X_{t_k}:0\le k\le n)$. The \emph{position
	experiment} consists of the laws $\Prob_\theta^{X,n}$ of
	$(X_{t_k}^\theta)_{k=0}^n$, and the \emph{joint experiment} of the laws
	$\Prob_\theta^{Z,n}$ of $(Z_{t_k}^\theta)_{k=0}^n$, for $\theta\in\Theta$.
	Write $\E_\theta^{X,n}$ for expectation under $\Prob_\theta^{X,n}$.
	For the \emph{fast} block $\eta$ and \emph{slow} block $\xi$, use the \emph{rate matrix} and local parameters
	\[
	\mathsf R_n\coloneqq\operatorname{diag}(\sqrt n\,I_{p_c},\sqrt{T_n}\,I_{p-p_c}),
	\qquad \theta_{n,u}\coloneqq\theta_0+\mathsf R_n^{-1}u,\quad u\in\R^p .
	\]

	\paragraph*{Basic assumptions}
	\begin{enumerate}[label=(A\arabic*),leftmargin=2.7em]
		\item\label{ass:well-posedness}
		\emph{Existence and nonexplosion.}
		For each $i$, $b_i$ and $\sigma_i$ are locally Lipschitz, with
		$|b_i(x)|+\|\sigma_i(x)\|\le C(1+|x|)$.
		For $i\ne j$, $q_{ij}$ is bounded and continuous.
		\item\label{ass:hf-process}\label{ass:initialization}
		\emph{Exponential ergodicity in total variation.}
		The joint process has a unique invariant law $\mu$ and a measurable
		$V_{\rm L}:\R^d\times\mathcal S\to[1,\infty)$ such that
		\[
		\|P_t(z,\cdot)-\mu\|_{\rm TV}
		\le C_{\rm erg}V_{\rm L}(z)e^{-\kappa_{\rm erg}t},\qquad
		\int V_{\rm L}\dd\mu+\int V_{\rm L}\dd\varpi<\infty,
		\]
		for positive $C_{\rm erg},\kappa_{\rm erg}$, every state $z$ and $t\ge0$.
		Here $P_t$ is the transition semigroup and
		$\|\nu_1-\nu_2\|_{\rm TV}\coloneqq \sup_{\mathcal D}|\nu_1(\mathcal D)-\nu_2(\mathcal D)|$
		over measurable sets.
	\end{enumerate}
	Condition~\ref{ass:well-posedness} gives a unique nonexplosive strong
	switching diffusion. See \citet[Theorems~2.1 and~5.1]{NguyenYinZhu2017}.
	A Lyapunov drift condition and a minorization condition imply~\ref{ass:hf-process}. See
	\citet[Theorems~1.2 and~3.2]{Hairer2011} and
	\citet[Theorem~3.4 and Lemma~4.2]{TongMajda2016}.
	We keep \ref{ass:hf-process} in this general form because a switching
	diffusion can be exponentially ergodic even when some regimes are unstable
	on their own. For example, for an irreducible autonomous
	regime chain with stationary law $\pi$ and $\beta_i>0$, the process
	$\dd X_t=-\alpha_{\Lambda_t}X_t\dd t+\beta_{\Lambda_t}\dd B_t$
	is ergodic when $\sum_i\pi_i\alpha_i>0$, even if $\alpha_i<0$ for some $i$
	\citep{GuyonIovleffYao2004}.

	\paragraph*{Notation}
	For $\mu_i(\dd x)\coloneqq \mu(\dd x,i)$ and $\mu$-integrable $f$, write
	$\mu(f)\coloneqq\sum_{i=1}^N\int f(x,i)\mu_i(\dd x)$, componentwise for
	vector or matrix functions. We use Euclidean and operator norms unless otherwise indicated. The notation
	$A\preceq B$ means that $B-A$ is positive semidefinite, and $\Rightarrow$
	denotes convergence in distribution. For nonnegative $a,b$,
	$a\lesssim b$ means $a\le Cb$ uniformly over the stated range. For scalar
	functions $\partial_\theta$ and $\nabla_\theta$ denote the column
	gradient. For vector maps $\partial_\theta$ is the Jacobian with rows
	indexed by outputs. Mixed derivatives are
	$\partial_x^\nu\partial_\theta^\varsigma$ with multi-indices
	$\nu\in\mathbb N_0^d$ and $\varsigma\in\mathbb N_0^p$. For derivatives
	in $\xi$, $\varsigma\in\mathbb N_0^{p-p_c}$. Subscripts and superscripts $C$
	and $G$ mark the diffusion block and the drift and switching block.

	For $1\le q<\infty$, write $\|H\|_{L^q}\coloneqq(\E\|H\|^q)^{1/q}$,
	using $\Prob$ unless another law is indicated. For $a_n>0$,
	$R_n=O_{L^q}(a_n)$ means $\|R_n\|_{L^q}\lesssim_q a_n$, and
	$R_n=o_{L^q}(a_n)$ means $\|R_n\|_{L^q}/a_n\to0$. A subscript on
	$\lesssim$ records dependence of the constant on the indicated quantities.

	\paragraph*{Likelihood conditions}
	The joint two-rate likelihood expansion uses the mesh condition
	\begin{equation}\label{eq:comparison-sampling}
		\Delta_n\to0,\qquad T_n=n\Delta_n\to\infty,\qquad n\Delta_n^2\to0 ,
	\end{equation}
	and the following coefficient conditions.
	\begin{description}[leftmargin=1.7cm,style=nextline]
		\item[\namedcondition{J}{ass:joint-lan}]
		On some open ball $B(\theta_0,\varepsilon)$, the functions $b_i,A_i,q_{ij}$
		have jointly continuous mixed derivatives
		$\partial_x^{\nu}\partial_\theta^{\varsigma}$ for
		$|\nu|\le6$, $|\varsigma|\le3$.
		For some $0<a_*\le a^*<\infty$, uniformly on this ball and over $x,i,j\ne i$,
		\[
		a_*I_d\preceq A_i\preceq a^*I_d,\qquad
		0<q_*\le q_{ij}\le q^*<\infty.
		\]
		All the indicated derivatives of $A_i$ and $q_{ij}$ are uniformly bounded.
		For the same derivative orders and some $m_b\ge1$, uniformly over
		$\theta\in B(\theta_0,\varepsilon)$, $x\in\R^d$ and $i$,
		\[
		\|\partial_x b_i(x;\alpha(\eta,\xi))\|\lesssim 1,\qquad
		|\partial_x^\nu\partial_\theta^\varsigma b_i(x;\alpha(\eta,\xi))|
		\lesssim (1+|x|)^{m_b}.
		\]
		For every $m\ge1$,
		$\sup_{\theta\in B(\theta_0,\varepsilon)}\sup_{t\ge0}\E_\theta|X_t^\theta|^m<\infty.$
	\end{description}
	For $N=1$ the conditions on $q_{ij}$ are void and $q_*>0$ is arbitrary.

	\paragraph*{Covariance patterns}
	Regimes can have distinct covariances, share one covariance, or form several groups with a common covariance within each
	group.
	Condition \textup{\ref{ass:hidden-covariance-groups}} fixes the partition into covariance groups, with
	separation uniform in $x\in\R^d$.
	\begin{description}[leftmargin=1.7cm,style=nextline]
		\item[\namedcondition{HG}{ass:hidden-covariance-groups}]
		Fix a partition $(\mathcal P_g)_{g=1}^{N_{\mathrm v}}$ of $\mathcal S$
		and representatives $j_g\in\mathcal P_g$. Write
		$A^{(g)}(x;\eta)\coloneqq A_{j_g}(x;\beta(\eta))$ and
		$A^{(g)}(x)\coloneqq A^{(g)}(x;\eta_0)$. On an open ball
		about $\eta_0$, assume $A_i(x;\beta(\eta))=A^{(g)}(x;\eta)$ for every
		$i\in\mathcal P_g$ and $x\in\R^d$. If $N_{\mathrm v}>1$, require
		$\delta_A\coloneqq\inf_{x\in\R^d}\min_{g\ne g'}
		\|A^{(g)}(x;\eta_0)-A^{(g')}(x;\eta_0)\|_{\rm F}>0$,
		where $\|\cdot\|_{\rm F}$ is the Frobenius norm.
	\end{description}
	The three patterns are $N_{\mathrm v}=N$ (\emph{complete separation}), $N_{\mathrm v}=1$ (\emph{common
		covariance}) and
	$1<N_{\mathrm v}<N$ (\emph{partial separation}). The \emph{covariance group} has index $G_t=g$ when
	$\Lambda_t\in\mathcal P_g$.
	Write $Z^\xi=(X^\xi,\Lambda^\xi)$ for the candidate process at $(\eta_0,\xi)$,
	with drift $b_i^\xi(x)\coloneqq b_i(x;\alpha(\eta_0,\xi))$ and switching
	rates $q_{ij}^\xi(x)\coloneqq q_{ij}(x;\gamma(\eta_0,\xi))$.
	\section{Filtering a hidden regime within its covariance group}\label{sec:filter}
	At the true diffusion parameter $\eta_0$, the likelihood of the
	continuous position record depends on the conditional law of the
	regime given the positions. To compute the information per unit time
	in Section~\ref{sec:hidden-grid-lan}, we need the stationary version
	of this filter and its gradient with respect to $\xi$.

	\subsection{The filter and the position likelihood}\label{sec:within-group-filter}
	To identify the drift and switching information in the positions,
	we first consider a continuous position record on $[0,T]$ at fixed diffusion parameter
	$\eta_0$. Under the
	covariance partition in \textup{\ref{ass:hidden-covariance-groups}} at $\eta_0$,
	the right derivative of the quadratic variation,
	\[
	\partial_t^+[X]_t=A^{(G_t)}(X_t),\qquad 0\le t<T,
	\]
	identifies $G_t$, and $G_T=G_{T-}$ almost surely at deterministic $T$.

	\paragraph*{The within-group regime filter}
	Write $\Prob_\xi$ for the law of $Z^\xi$ started from $\varpi$ and
	$\E_\xi$ for the corresponding expectation. Then $\Prob_{\xi_0}=\Prob$.
	Let $\mathscr X_t^c\coloneqq\sigma(X_s:0\le s\le t)$
	with the usual augmentation. For each $(\eta_0,\xi)$ in the ball of
	\textup{\ref{ass:joint-lan}}, we compute the conditional regime probabilities
	under $\Prob_\xi$ and evaluate them on the same observed position record $X$.
	The \emph{within-group regime filter}
	$\Pi^{\xi,\mathrm{fin}}$ is their right-continuous version. For deterministic $t>0$,
	\[
	\Pi_{t,i}^{\xi,\mathrm{fin}}\coloneqq
	\left.\Prob_\xi\!\left(\Lambda_t^\xi=i\,\middle|\,X^\xi_{[0,t]}=x\right)
	\right|_{x=X_{[0,t]}},\qquad i\in\mathcal S.
	\]
	Since the position record reveals $G_0$, the initial probabilities are
	\[
	\Pi_{0,i}^{\xi,\mathrm{fin}}\coloneqq\Prob(\Lambda_0=i\mid X_0,G_0),
	\qquad i\in\mathcal S.
	\]
	At time $t$ the filter assigns probability only to regimes in $\mathcal P_{G_t}$.
	The filter combines the noisy drift signal of the Wonham filter with
	the noise-free observation of group changes \citep{ConfortolaFuhrman2013}.
	The holding time reflects the total exit rate, and the destination
	reflects the relative rates of exit to the other groups.

	\paragraph*{The observed likelihood}
	On $\{G_{t-}=g\}$ the left limit of the filter gives the \emph{predicted drift} and
	\emph{predicted group transition rates}
	\[
	\begin{aligned}
	\bar B_t^\xi&\coloneqq\sum_{i\in\mathcal P_g}\Pi_{t-,i}^{\xi,\mathrm{fin}}b_i^\xi(X_t),\\
	\bar Q_{gg',t}^\xi&\coloneqq\sum_{i\in\mathcal P_g}\Pi_{t-,i}^{\xi,\mathrm{fin}}
	\sum_{j\in\mathcal P_{g'}}q_{ij}^\xi(X_t),\qquad g'\ne g .
	\end{aligned}
	\]
	Put $A_t\coloneqq A^{(G_{t-})}(X_t)$ and let $N_{gg'}^G(t)$ count the
	changes from $g$ to $g'$ up to time $t$. When $G_{t-}\ne g$, the
	intensity of $N_{gg'}^G$ is zero. We then set $\bar Q_{gg',t}^\xi=1$
	so that its logarithm is defined in the likelihood formula.

	Let $L_t^\xi$ denote the likelihood of the position record through $t$
	under $\Prob_\xi$, relative to the law with the same initial distribution
	of $(X_0,G_0)$ and group covariances, zero drift and unit transition rates
	between distinct groups. We write the filter and the predictors as
	functions of the observed record $X$. On the candidate record $X^\xi$,
	we evaluate all these functions, the group process and its jump counts
	on $X^\xi$ instead.

	\begin{proposition}[Within-group regime filter and observed likelihood]\label{prop:filter-likelihood}
		Assume \ref{ass:well-posedness}, \textup{\ref{ass:joint-lan}} and the covariance
		partition in \textup{\ref{ass:hidden-covariance-groups}} at $\eta_0$.
		Take $(\eta_0,\xi)$ in the ball of \textup{\ref{ass:joint-lan}}.\nopagebreak

		\textup{(i)} For $i\in\mathcal P_g$ put $v_i^\xi(x)\coloneqq A^{(g)}(x)^{-1}b_i^\xi(x)$.
		On the observed record $X$, start the unnormalized weights at
		$U_{0,i}^\xi\coloneqq\Pi_{0,i}^{\xi,\mathrm{fin}}$. Between group changes
		and at a change $g\to g'$, respectively, evolve them by
		\begin{equation}\label{eq:within-group-recursion}
			\begin{aligned}
				\dd U_{t,i}^\xi
				&=\Big\{\sum_{j\in\mathcal P_g}q_{ji}^\xi(X_t) U_{t,j}^\xi
				+(N_{\mathrm v}-1)U_{t,i}^\xi\Big\}\dd t
				+U_{t,i}^\xi v_i^\xi(X_t)^\top\dd X_t,\quad i\in\mathcal P_g,\\
				U_{t,j}^\xi&=\sum_{i\in\mathcal P_g}q_{ij}^\xi(X_t) U_{t-,i}^\xi,
				\quad j\in\mathcal P_{g'} ,
			\end{aligned}
		\end{equation}
		and set $U_{t,i}^\xi\coloneqq0$ for $i\notin\mathcal P_{G_t}$.
		The sum of the weights gives the likelihood of the position record
		through $t$, and normalizing them gives the filter,
		\[
		L_t^\xi=\sum_{i\in\mathcal S} U_{t,i}^\xi,\qquad
		\Pi_{t,i}^{\xi,\mathrm{fin}}=\frac{U_{t,i}^\xi}{L_t^\xi},\quad i\in\mathcal S.
		\]

		\textup{(ii)} On the candidate record $X^\xi$ under $\Prob_\xi$, the drift
		in the position filtration is $\bar B_t^\xi$ and the
		intensity of $N_{gg'}^G$ is $\mathbf1_{\{G_{t-}=g\}}\bar Q_{gg',t}^\xi$.
		On the observed record $X$, the log likelihood satisfies
		\begin{equation}\label{eq:position-likelihood}
		\begin{aligned}
		\log L_T^\xi
		&=\int_0^T(\bar B_t^\xi)^\top A_t^{-1}\dd X_t
		-\tfrac12\int_0^T|A_t^{-1/2}\bar B_t^\xi|^2\dd t\\
		&\quad+\sum_{g\ne g'}\int_0^T\big\{\log\bar Q_{gg',t}^\xi\,\dd N_{gg'}^G(t)
		-\mathbf1_{\{G_{t-}=g\}}(\bar Q_{gg',t}^\xi-1)\dd t\big\}.
		\end{aligned}
		\end{equation}
	\end{proposition}
	Lemma~\ref{hg:group-filter}(a)--(b) in Appendix~\ref{hg:filter} proves
	the proposition. In run-and-tumble motion there is only one covariance group, so the
	sum over group changes in \eqref{eq:position-likelihood} is absent.
	The reversal rate still enters the likelihood through the predicted drift.
	It changes the probabilities assigned by the filter to the two directions
	of propulsion.

	\subsection{Pathwise forgetting}\label{sec:pathwise-forgetting}
	The contraction is a pathwise property of \eqref{eq:within-group-recursion}.
	For nonnegative vectors $u,\widetilde u$ that are positive on a group
	$\mathcal P$, \emph{Hilbert's projective distance} on $\mathcal P$ is
	\[
	d_{\mathcal P}(u,\widetilde u)\coloneqq\max_{i\in\mathcal P}\log\frac{u_i}{\widetilde u_i}
	-\min_{i\in\mathcal P}\log\frac{u_i}{\widetilde u_i}.
	\]

	\begin{theorem}[Pathwise forgetting of the within-group filter]\label{hg:filter-contraction}
		Fix $\xi$ and assume the rate bound $q_{ij}^\xi(x)\ge q_*>0$ of
		\textup{\ref{ass:joint-lan}} for every $x$ and $i\ne j$. Fix the drift and a position
		record on which \eqref{eq:within-group-recursion} is defined.
		Let $U$ and $\widetilde U$ solve \eqref{eq:within-group-recursion} from time
		$a$, started from nonzero nonnegative vectors supported on
		$\mathcal P_{G_a}$, and let $\Pi,\widetilde\Pi$ be their normalizations.
		For $t>a$, both are positive on $\mathcal P_{G_t}$, and
		$d_t\coloneqq d_{\mathcal P_{G_t}}(U_t,\widetilde U_t)$ satisfies
		\begin{equation}\label{hg:contraction}
			d_t\le4\operatorname{artanh}\big(e^{-2q_*(t-a)}\big),\qquad
			\max_i|\Pi_{t,i}-\widetilde\Pi_{t,i}|
			\le\frac{4e^{-2q_*(t-a)}}{(1-e^{-2q_*(t-a)})^2}.
		\end{equation}
	\end{theorem}
	The rate $2q_*$ depends only on the lower bound on the switching rates.
	It does not depend on the drift, the position record or the covariances,
	and the distance does not increase at group changes, so the bound holds
	across them. The argument adapts the projective contraction of
	\citet{CohenFausti2023}, which builds on
	\citet{AtarZeitouni1997}, to the jumps at observed group changes
	(Section~\ref{sec:proof-contraction}).

	\subsection{The stationary filter}\label{sec:stationary-filter}
	The information per unit time involves the predicted drift and group
	transition rates under stationarity, filtered from the entire past.

	Under \ref{ass:hf-process}, let $Z^\mu=(X^\mu,\Lambda^\mu)$ be the
	two-sided stationary process at $\theta_0$, with law $\Prob_\mu$,
	expectation $\E_\mu$ and marginal $Z_s^\mu\sim\mu$ for every $s\in\R$.
	Write $G_t^\mu=g$ when $\Lambda_t^\mu\in\mathcal P_g$ and let
	$\mathscr H_t^{X^\mu}\coloneqq\sigma(X_s^\mu:s\le t)$ with the usual augmentation.
	If $\varpi=\mu$, $(Z_t)_{t\ge0}$ has the same law as $(Z_t^\mu)_{t\ge0}$.

	Fix a deterministic $t\in\R$. To filter at time $t$ using the entire
	past, we start the filter at $a<t$ and let $a\to-\infty$.
	Write $\Prob_\xi^{[a]}$ for the law of $Z^\xi$ on $[a,\infty)$ started
	at $a$ from the true invariant law $\mu$. We hold both $\mu$ and the
	observed path $X^\mu$ fixed as $\xi$ varies. Whenever the limit exists,
	define the \emph{infinite-past regime probabilities} by
	\[
	\Pi_{t-,i}^{\xi,\infty}\coloneqq\lim_{a\to-\infty}
	\left.\Prob_\xi^{[a]}\!\left(\Lambda_{t-}^\xi=i
	\,\middle|\,(X_s^\xi)_{a\le s<t}=x\right)\right|_{x=(X_s^\mu)_{a\le s<t}}.
	\]
	On $\{G_{t-}^\mu=g\}$ the predicted drift and group transition rates
	based on the entire past are
	\[
	\begin{aligned}
	\bar B_t^{\xi,\infty}
	&\coloneqq\sum_{i\in\mathcal P_g}\Pi_{t-,i}^{\xi,\infty}b_i^\xi(X_t^\mu),\\
	\bar Q_{gg',t}^{\xi,\infty}
	&\coloneqq\sum_{i\in\mathcal P_g}\Pi_{t-,i}^{\xi,\infty}
	\sum_{j\in\mathcal P_{g'}}q_{ij}^\xi(X_t^\mu),\qquad g'\ne g .
	\end{aligned}
	\]
	Define the \emph{stationary predictor} by
	\[
	Y_t^{\xi,\infty}\coloneqq
	\Big((\Pi_{t-,i}^{\xi,\infty})_{i\in\mathcal S},\,
	\bar B_t^{\xi,\infty},\,(\bar Q_{gg',t}^{\xi,\infty})_{g'\ne g}\Big),
	\]
	with the transition rates in increasing order of $g'$.

	\begin{proposition}[Stationary filter]\label{hg:stationary-filter}
		Assume \ref{ass:well-posedness}--\ref{ass:hf-process}, \textup{\ref{ass:joint-lan}} and the
		covariance partition in \textup{\ref{ass:hidden-covariance-groups}} at $\eta_0$, and let
		$(\eta_0,\xi)$ lie in the ball of \textup{\ref{ass:joint-lan}}. For $2\le q<\infty$, the
		infinite-past regime probabilities $\Pi_{t-,i}^{\xi,\infty}$ exist in
		$L^q(\Prob_\mu)$ and do not depend on the starting prior on
		$\mathcal P_{G_a^\mu}$. At $\xi_0$ they are the conditional regime
		probabilities given the position history,
		$\Pi_{t-,i}^{\xi_0,\infty}=\Prob_\mu(\Lambda_t^\mu=i\mid\mathscr H_t^{X^\mu})$.
	\end{proposition}

	\subsection{Forgetting of parameter derivatives}\label{sec:derivative-forgetting}
	The score for $\xi$ involves the parameter derivatives of the predicted
	drift and group transition rates in \eqref{eq:position-likelihood}.
	Pathwise forgetting does not pass to these derivatives directly, because
	differentiating the filtering probabilities introduces the score of the
	joint record, which grows with the length of the window.

	On $\{G_{t-}=g\}$ define the \emph{predictor} by
	\[
	Y_t^\xi\coloneqq
	\Big((\Pi_{t-,i}^{\xi,\mathrm{fin}})_{i\in\mathcal S},\,
	\bar B_t^\xi,\,(\bar Q_{gg',t}^\xi)_{g'\ne g}\Big).
	\]
	The transition rates are ordered as in $Y_t^{\xi,\infty}$. The filter
	starts at time zero from the conditional law of $\Lambda_0$ given
	$(X_0,G_0)$ under $\varpi$. Let $Y_t^{\xi,[a]}$ be the same vector
	when the filter starts at time $a$ from the uniform law $\mathsf u_{G_a}$
	on $\mathcal P_{G_a}$. At the starting time, the left limit of the
	filter is its prior. We hold the position record and the starting prior
	fixed as $\xi$ varies.

	\begin{proposition}[Forgetting of the predictors and their derivatives]\label{hg:filter-derivatives}
		Assume \ref{ass:well-posedness}, \textup{\ref{ass:joint-lan}} and the covariance partition in \textup{\ref{ass:hidden-covariance-groups}} at $\eta_0$.
		Fix $2\le q<\infty$. There are a ball $\mathcal V$ about $\xi_0$
		and $C,c>0$ such that for $j=0,1,2$ and $0\le a\le a'\le t$,
		\[
		\begin{aligned}
			\sup_{\xi\in\mathcal V,\,t\ge0}\|\partial_\xi^jY_t^\xi\|_{L^q}&\le C,\\
			\sup_{\xi\in\mathcal V}\|\partial_\xi^j(Y_t^\xi-Y_t^{\xi,[a]})\|_{L^q}
			&\le Ce^{-c(t-a)},\\
			\sup_{\xi\in\mathcal V}\|\partial_\xi^j(Y_t^{\xi,[a]}-Y_t^{\xi,[a']})\|_{L^q}
			&\le Ce^{-c(t-a')} .
		\end{aligned}
		\]

		Suppose in addition that \ref{ass:hf-process} holds. The same bounds
		hold on $X^\mu_{[0,t]}$ in $L^q(\Prob_\mu)$ with prior
		$\Prob_\mu(\Lambda_0^\mu\in\cdot\mid X_0^\mu,G_0^\mu)$.
		On the two-sided record $X^\mu$, the stationary predictor
		$\xi\mapsto Y_t^{\xi,\infty}$ is twice continuously differentiable
		from $\mathcal V$ to $L^q(\Prob_\mu)$. For $a\le t$ and $j=0,1,2$,
		\[
		\sup_{\xi\in\mathcal V}
		\|\partial_\xi^j(Y_t^{\xi,\infty}-Y_t^{\xi,[a]})\|_{L^q(\Prob_\mu)}
		\le Ce^{-c(t-a)} .
		\]
	\end{proposition}

	\paragraph*{Gradient of the stationary filter}
	For continuous observation of $(X,\Lambda)$ the drift and switching score
	is a martingale. On the record $Z$ started from $\varpi$, define the
	\emph{compensated jump counts} for $i\ne j$ and $u\ge0$ by
	\[
	M_{ij}(u)\coloneqq
	\sum_{0<s\le u}\mathbf1_{\{\Lambda_{s-}=i,\,\Lambda_s=j\}}
	-\int_0^u\mathbf1_{\{\Lambda_{s-}=i\}}q_{ij}(X_s)\dd s .
	\]
	The \emph{continuous-record drift and switching score} for $(X,\Lambda)$ is
	\[
	\begin{aligned}
	S_G^{\rm full}(T)&\coloneqq
	\int_0^T\big[(\partial_\xi b_i)(X_t)^\top
	    A_i(X_t)^{-1}\sigma_i(X_t)\big]_{i=\Lambda_{t-}}\dd B_t\\
	&+\sum_{i\ne j}\int_0^T(\nabla_\xi\log q_{ij})(X_t)\dd M_{ij}(t).
	\end{aligned}
	\]
	It is the continuous-record counterpart of the drift and switching score
	\eqref{eq:joint-grid-slow-score} of the joint experiment and enters the
	projected scores of Section~\ref{sec:hidden-grid-lan}.

	Fix a deterministic $t\in\R$. For $j=0,1,\ldots$, let $S_j$ be the
	score increment obtained by
	evaluating the two integrals in the definition of $S_G^{\rm full}$
	on the stationary record $Z^\mu$ over $[t-j-1,t-j]$. In the Brownian
	integral, $\sigma_i(X_s^\mu)\dd B_s$ denotes
	$\dd X_s^\mu-b_i(X_s^\mu)\dd s$ when $\Lambda_{s-}^\mu=i$. Write $J_i\coloneqq\mathbf1_{\{\Lambda_t^\mu=i\}}$.
	At deterministic $t$, $\Lambda_t^\mu=\Lambda_{t-}^\mu$ almost surely.
	For $v\in\R^{p-p_c}$ let $\partial_v$ denote differentiation in $\xi$
	along $v$ with the position record fixed. On $\{G_{t-}^\mu=g\}$, for
	$i\in\mathcal P_g$ take
	$f_i^\xi=b_i^\xi$ for the predicted drift or
	$f_i^\xi=\sum_{j\in\mathcal P_{g'}}q_{ij}^\xi$ for the predicted rate
	of a change from $g$ to $g'\ne g$.

	\begin{theorem}[Gradient of the stationary filter]\label{hg:filter-gradient}\label{hg:gradient-representation}
		Assume \ref{ass:well-posedness}--\ref{ass:hf-process}, \textup{\ref{ass:joint-lan}} and the
		covariance partition in \textup{\ref{ass:hidden-covariance-groups}} at $\eta_0$, and let
		$2\le q<\infty$. The stationary predictor $\xi\mapsto Y_t^{\xi,\infty}$ is
		Fr\'echet differentiable at $\xi_0$ in $L^q(\Prob_\mu)$. For $i\in\mathcal S$
		the series
		\[
		\mathcal D_{t,i}\coloneqq\sum_{j\ge0}\E_\mu
		\big[(J_i-\Pi_{t-,i}^{\xi_0,\infty})S_j\mid\mathscr H_t^{X^\mu}\big]
		\]
		converges absolutely in $L^q(\Prob_\mu)$, with $j$th term of norm at most
		$C_qe^{-2q_*j}$, and
		$\mathcal D_{t,i}=\left.\partial_\xi\Pi_{t-,i}^{\xi,\infty}\right|_{\xi_0}$.
		The predictor gradients are
		\begin{equation}\label{hg:predictor-gradient}
			\begin{aligned}
				&\left.\partial_v\sum_{i\in\mathcal P_g}\Pi_{t-,i}^{\xi,\infty}f_i^\xi(X_t^\mu)\right|_{\xi_0}\\
				&\quad=\sum_{i\in\mathcal P_g}\big\{(\mathcal D_{t,i}^\top v)f_i^{\xi_0}(X_t^\mu)
				+\Pi_{t-,i}^{\xi_0,\infty}\left.\partial_v f_i^\xi(X_t^\mu)\right|_{\xi_0}\big\}.
			\end{aligned}
		\end{equation}
	\end{theorem}

	The gradient of the predictor therefore has two parts. One is the change
	in the filtering probabilities, a sum of conditional covariances between
	the filter error and past score increments, with terms that decay at the
	rate of Theorem~\ref{hg:filter-contraction}. The other is the change in the
	coefficients within each regime. For the reversal rate in run-and-tumble
	motion, only the first part contributes.

	\section{Local asymptotic normality and information}\label{sec:tuning}\label{sec:design}
	We derive LAN first for the joint experiment, which serves as the
	benchmark, and then for the position experiment, whose drift and
	switching information is expressed through the stationary filter of
	Section~\ref{sec:filter}.

	\subsection{LAN with observed regimes}\label{sec:joint-lan-bound}
	When both $X$ and $\Lambda$ are observed at the sampling times, we extend
	the LAN result of \citet{Gobet2002} to switching diffusions.
	The likelihood expansion uses a total variation approximation of the joint
	grid law (Appendix~\ref{app:joint-lan-bounds}).

	Define the information blocks by
	\begin{align}
		(\mathcal I_C)_{ab}
		&\coloneqq \frac12\sum_i\int
		\operatorname{tr}\!\left\{(A_i^{-1}\partial_{\eta_a}A_i)(x)
		(A_i^{-1}\partial_{\eta_b}A_i)(x)\right\}\mu_i(\dd x),
		\label{eq:calibration-information-bound}\\
		(\mathcal I_G)_{lk}
		&\coloneqq \sum_i\int(\partial_{\xi_l}b_i)(x)^\top A_i(x)^{-1}
		(\partial_{\xi_k}b_i)(x)\,\mu_i(\dd x)\notag\\
		&\quad+\sum_{i\ne j}\int
		\frac{(\partial_{\xi_l}q_{ij})(x)(\partial_{\xi_k}q_{ij})(x)}
		{q_{ij}(x)}\,\mu_i(\dd x),
		\label{eq:joint-grid-information}
	\end{align}
	for $1\le a,b\le p_c$ and $1\le l,k\le p-p_c$.
	The information for $(\eta,\xi)$ with observed regimes is
	$\mathcal I\coloneqq \operatorname{diag}(\mathcal I_C,\mathcal I_G)$.
	The diffusion block $\mathcal I_C$ is omitted when $p_c=0$. It is
	explicit, and it is positive definite if and only if the functions
	$(x,i)\mapsto\partial_{\eta_a}A_i(x)$, $1\le a\le p_c$, are
	linearly independent in $L^2(\mu)$.

	Define the leading score vectors for the observations of $(X,\Lambda)$ by
	\begin{align}
		(\mathsf S_{C,n})_a
		&\coloneqq \frac1{2\sqrt n}\sum_{k<n}
		\bigg[\frac{\Delta_kX^\top(A_i^{-1}(\partial_{\eta_a}A_i)A_i^{-1})(x)
		\Delta_kX}{\Delta_n}\notag\\
		&\qquad-\operatorname{tr}\!\left\{(A_i^{-1}\partial_{\eta_a}A_i)(x)\right\}
		\bigg]_{(x,i)=Z_{t_k}},
		\label{eq:joint-grid-fast-score}\\
		(\mathsf S_{G,n})_l
		&\coloneqq \frac1{\sqrt{T_n}}\sum_{k<n}
		\bigg[(\partial_{\xi_l}b_i)(x)^\top A_i(x)^{-1}
		\{\Delta_kX-b_i(x)\Delta_n\}\notag\\
		&\qquad
		+\sum_{j\ne i}(\partial_{\xi_l}\log q_{ij})(x)
		\{\mathbf1_{\{\Lambda_{t_{k+1}}=j\}}-q_{ij}(x)\Delta_n\}
		\bigg]_{(x,i)=Z_{t_k}}.
		\label{eq:joint-grid-slow-score}
	\end{align}
	Write $\mathsf S_n\coloneqq (\mathsf S_{C,n}^\top,\mathsf S_{G,n}^\top)^\top$.

	\begin{theorem}[LAN with observed regimes]\label{thm:joint-lan-bound}
		Assume \ref{ass:well-posedness}--\ref{ass:hf-process},
		\textup{\ref{ass:joint-lan}}, \eqref{eq:comparison-sampling} and
		$\mathcal I\succ0$. For every deterministic sequence $u_n\to u\in\R^p$,
		\begin{equation}\label{eq:joint-grid-lan}
			\log\frac{\dd\Prob_{\theta_{n,u_n}}^{Z,n}}
			{\dd\Prob_{\theta_0}^{Z,n}}
			=u_n^\top\mathsf S_n-\tfrac12u_n^\top\mathcal I u_n
			+o_{\Prob}(1),\qquad
			\mathsf S_n\Rightarrow\mathcal N_p(0,\mathcal I).
		\end{equation}
	\end{theorem}

	\subsection{LAN with hidden regimes}\label{sec:hidden-grid-lan}
	Proposition~\ref{prop:filter-likelihood} and Theorem~\ref{hg:filter-gradient}
	identify two contributions to the drift and switching information in
	the positions. One comes from the predicted drift and the other from
	the predicted rates of changes between covariance groups.
	The \emph{information with hidden regimes} has the block form
	$\mathcal I_X\coloneqq\operatorname{diag}(\mathcal I_C,\mathcal J_X)$.
	For $1\le l,k\le p-p_c$, with $g=G_{0-}^\mu$ inside the expectation
	and derivatives evaluated at $\xi_0$, put
	\begin{equation}\label{eq:hidden-slow-information}
		\begin{aligned}
		(\mathcal J_X)_{lk}\coloneqq \E_\mu\bigg[
		&(\partial_{\xi_l}\bar B_0^{\xi,\infty})^\top
		A^{(g)}(X_0^\mu)^{-1}(\partial_{\xi_k}\bar B_0^{\xi,\infty})\\
		&+\sum_{g'\ne g}
		\frac{(\partial_{\xi_l}\bar Q_{gg',0}^{\xi,\infty})
		      (\partial_{\xi_k}\bar Q_{gg',0}^{\xi,\infty})}
		     {\bar Q_{gg',0}^{\xi_0,\infty}}\bigg].
		\end{aligned}
	\end{equation}
	With common covariance only the drift term remains.

	Write $\mathsf S_{G,n}^Z\coloneqq T_n^{-1/2}S_G^{\rm full}(T_n)$ for the
	normalized drift and switching score of the continuous joint record.
	The \emph{projected scores} are the conditional expectations of the
	diffusion score \eqref{eq:joint-grid-fast-score} and $\mathsf S_{G,n}^Z$
	given the sampled positions,
	\begin{equation}\label{eq:hidden-projected-scores}
		\mathsf S_{C,n}^X\coloneqq\E[\mathsf S_{C,n}\mid\mathscr X_n],\qquad
		\mathsf S_{G,n}^X\coloneqq\E[\mathsf S_{G,n}^Z\mid\mathscr X_n].
	\end{equation}
	Write $\mathsf S_n^X\coloneqq((\mathsf S_{C,n}^X)^\top,(\mathsf S_{G,n}^X)^\top)^\top$.

	\begin{theorem}[LAN with hidden regimes]\label{thm:hidden-grid-lan}
		Assume \ref{ass:well-posedness}--\ref{ass:hf-process}, \textup{\ref{ass:joint-lan}},
		\textup{\ref{ass:hidden-covariance-groups}} and \eqref{eq:comparison-sampling}. Suppose
		$\mathcal I_G\succ0$ and, if $p_c>0$, $\mathcal I_C\succ0$.
		For every deterministic sequence $u_n\to u\in\R^p$,
		\begin{equation}\label{eq:hidden-grid-lan}
			\log\frac{\dd\Prob_{\theta_{n,u_n}}^{X,n}}{\dd\Prob_{\theta_0}^{X,n}}
			=u_n^\top\mathsf S_n^X-\tfrac12u_n^\top\mathcal I_Xu_n+o_{\Prob}(1),
			\qquad \mathsf S_n^X\Rightarrow\mathcal N_p(0,\mathcal I_X).
		\end{equation}
		The drift and switching information satisfies $\mathcal J_X\preceq\mathcal I_G$,
		with equality under complete separation.
	\end{theorem}
	Under these assumptions, $\mathcal I_X$ is nonsingular exactly when
	$\mathcal J_X\succ0$.
	Positions retain all diffusion information in every covariance pattern.
	With common covariance $\mathsf S_{C,n}^X=\mathsf S_{C,n}$ on every grid.
	Under complete separation $(N_{\mathrm v}=N)$, the quadratic variation
	reveals the regime itself, so $\mathcal I_X=\mathcal I$.

	\begin{corollary}[Convolution and local asymptotic minimax bound]\label{cor:minimax}
		Assume the hypotheses of Theorem~\ref{thm:hidden-grid-lan} and
		$\mathcal J_X\succ0$. Let $Y\sim\mathcal N_p(0,\mathcal I_X^{-1})$
		and let $\widehat\theta_n$ be an $\mathscr X_n$-measurable estimator of $\theta$.

		\textup{(i)} If $\mathsf R_n(\widehat\theta_n-\theta_{n,u})\Rightarrow L$ under
		$\Prob^{X,n}_{\theta_{n,u}}$ for every $u\in\R^p$, with a limit
		law $L$ independent of $u$, then $L$ is the law of $Y+W$ for a random vector
		$W$ independent of $Y$.

		\textup{(ii)} For every loss $\ell:\R^p\to[0,\infty)$ whose sublevel sets
		are convex, symmetric about the origin and closed,
		\[
		\sup_{\mathcal U}\liminf_{n\to\infty}\max_{u\in\mathcal U}
		\E^{X,n}_{\theta_{n,u}}\,\ell\bigl(\mathsf R_n(\widehat\theta_n-\theta_{n,u})\bigr)
		\ge\E\,\ell(Y),
		\]
		where the supremum is over finite subsets $\mathcal U$ of $\R^p$.
	\end{corollary}
	\begin{proof}
		By Theorem~\ref{thm:hidden-grid-lan}, on every finite set of local
		directions the experiments converge to the corresponding restriction
		of the Gaussian shift experiment
		$(\mathcal N_p(\mathcal I_Xu,\mathcal I_X))_{u\in\R^p}$, which
		is nondegenerate because $\mathcal I_X\succ0$. The convolution and local
		asymptotic minimax theorems hold for every sequence of experiments with
		this limit \citep[Chapters~8 and~9]{VanderVaart1998}. The rate matrix
		$\mathsf R_n$ enters only through the local parameter $u$.
	\end{proof}
	Under complete separation the position and joint experiments have
	the same local asymptotic minimax bound $\mathcal I^{-1}$.

	\begin{remark}[Missing information]\label{rem:missing-information}
		Assume the hypotheses of Theorem~\ref{thm:hidden-grid-lan}.
		For $\mathsf S_n^Z\coloneqq(\mathsf S_{C,n}^\top,(\mathsf S_{G,n}^Z)^\top)^\top$,
		\eqref{eq:hidden-projected-scores} gives
		$\mathsf S_n^X=\E[\mathsf S_n^Z\mid\mathscr X_n]$.
		The expected conditional covariance satisfies
		\[
		\E[\Cov(\mathsf S_n^Z\mid\mathscr X_n)]\to\mathcal I-\mathcal I_X
		=\operatorname{diag}(0,\mathcal I_G-\mathcal J_X),
		\]
		as shown at the end of Section~\ref{hg:fast-section}.
		This is the high-frequency analogue of the missing information
		principle in the form used by \citet{Louis1982}.
	\end{remark}

	\subsection{Recovery of information from discrete observations}\label{sec:grid-recovery}
	The filter in Section~\ref{sec:within-group-filter} uses the continuous position
	record. How much of its drift and switching information do the sampled
	positions retain? With $\eta=\eta_0$ fixed they retain all of it whenever
	$\Delta_n\to0$ and $T_n\to\infty$, without the restriction $n\Delta_n^2\to0$.

	The \emph{drift and switching score of the continuous position record}
	and the scaled grid score in \eqref{eq:hidden-projected-scores} are
	\[
	S_G^{\rm obs}(T)\coloneqq\E[S_G^{\rm full}(T)\mid\mathscr X_T^c],
	\qquad
	\mathsf S_{G,n}^X=T_n^{-1/2}\E[S_G^{\rm obs}(T_n)\mid\mathscr X_n].
	\]

	\begin{proposition}[Drift and switching with the diffusion parameters fixed]
		\label{prop:slow-experiment}
		Assume \ref{ass:well-posedness}--\ref{ass:hf-process}, \textup{\ref{ass:joint-lan}} and
		the covariance partition in \textup{\ref{ass:hidden-covariance-groups}} at $\eta_0$. If $\Delta_n\to0$
		and $T_n\to\infty$, then
		\[
		\big\|T_n^{-1/2}S_G^{\rm obs}(T_n)-\mathsf S_{G,n}^X\big\|_{L^2(\Prob)}\to0 .
		\]
		For every deterministic $v_n\to v\in\R^{p-p_c}$,
		\[
		\log\frac{\dd\Prob^{X,n}_{(\eta_0,\,\xi_0+v_n/\sqrt{T_n})}}{\dd\Prob^{X,n}_{\theta_0}}
		=v_n^\top\mathsf S_{G,n}^X-\tfrac12v_n^\top\mathcal J_Xv_n+o_{\Prob}(1),
		\qquad \mathsf S_{G,n}^X\Rightarrow\mathcal N(0,\mathcal J_X).
		\]
	\end{proposition}
	The expansion includes directions $v$ with $v^\top\mathcal J_Xv=0$.
	The grid recovers the information in the continuous positions, which
	can be strictly less than the information with observed regimes.
	For the particle in Section~\ref{sec:intro-background}, finer sampling
	recovers all the information about the reversal rate in the continuous
	position path. The reversals themselves remain hidden.

	Small errors in recovering the score on each unit interval can accumulate
	over a growing record. The proof in Section~\ref{hg:grid-slow} therefore
	approximates each unit-interval score increment by a function of a
	fixed observation window, using the forgetting of the filter and of its
	parameter derivatives, and then by a function of the sampled positions.
	A general projection lemma (Lemma~\ref{hg:projection-lemma}) sums the
	covariances of the centered errors, so the mesh can be sent to zero
	before the window grows and no rate of approximation on a fixed window
	is needed.
	\section{Information in three models}\label{sec:applications}
	\subsection{Models}\label{sec:application-models}
	We study complete separation in Markov-modulated Ornstein--Uhlenbeck
	(MMOU) dynamics, a common variance in run-and-tumble motion and partial
	separation in an active/passive extension of run-and-tumble motion.
	In the centered MMOU model
	\citep{GuyonIovleffYao2004,deSaportaYao2005,Huang2016} with $N\ge2$ regimes,
	\[
		b_i(x;\alpha)=-\alpha_i x,\qquad A_i(x;\beta)=c_i,\qquad
		q_{ij}(x;\gamma)=\gamma_{ij}\quad(i\ne j).
	\]
	The variances $c_i\coloneqq\beta_i^2$, mean reversion rates $\alpha_i$
	and switching rates $\gamma_{ij}$ are unknown. Ordering
	$c_1<\cdots<c_N$ fixes the regime labels.

	Thermal run-and-tumble motion in a harmonic trap is a model of persistent
	active transport
	\citep{SolonCatesTailleur2015,GarciaMillanPruessner2021,PaoluzziPuglisiAngelani2024}.
	Its two regimes have opposite propulsion velocities and a common variance,
	\[
		b_i(x;\kappa,m)=-\kappa x+(-1)^i m,\qquad
		A_i(x;\beta)=c,\qquad q_{12}(x;\lambda)=q_{21}(x;\lambda)=\lambda .
	\]
	Here $\kappa,m,\lambda$ and $c\coloneqq\beta^2$ are the trap relaxation
	rate, propulsion speed, reversal rate and twice the thermal diffusivity,
	respectively.

	The active/passive model adds a passive regime with no propulsion and
	a larger variance. Regimes $1$ and $2$ are runs in opposite directions
	and regime $3$ is passive,
	\begin{equation}\label{eq:ps-model}
		\begin{gathered}
			b_1(x)=-\kappa x-m,\quad b_2(x)=-\kappa x+m,\quad b_3(x)=-\kappa x,\\
			A_1=A_2=c_1<c_2=A_3,\\
			q_{12}=q_{21}=\lambda,\qquad q_{13}=q_{23}=r,\qquad q_{31}=q_{32}=s/2 .
		\end{gathered}
	\end{equation}
	A run reverses at rate $\lambda$ and stops at rate $r$, and a passive
	period ends at rate $s$ with either direction equally likely. The
	covariance groups are the active group $\{1,2\}$ and the passive group
	$\{3\}$. Continuous observation of the position reveals
	the changes between groups. The direction of a run must be filtered
	from the drift.

	In all three models the parameters are positive, the variances form the
	diffusion coordinates $\eta$, and $\xi$ collects the remaining
	parameters. In the active/passive model $\eta=(c_1,c_2)$ and
	$\xi=(\kappa,m,\lambda,r,s)$. The regime chain is irreducible with
	stationary law $\pi$.

	\begin{proposition}[Assumptions and information with observed regimes]
		\label{prop:model-information}
		In each of the three models, let the true parameter be interior to a
		compact box of positive parameters, with $c_1<\cdots<c_N$ on the box in
		the MMOU model and $c_1<c_2$ on the box in the active/passive model,
		and let $\E|X_0|^q<\infty$ for every $q\ge1$. Then
		\ref{ass:well-posedness}--\ref{ass:hf-process}, \textup{\ref{ass:joint-lan}}
		and \textup{\ref{ass:hidden-covariance-groups}} hold, with $N_{\mathrm v}=N$
		for MMOU, $N_{\mathrm v}=1$ for run-and-tumble motion and
		$N_{\mathrm v}=2$ for the active/passive model.
		Each $\mu_i$ has a positive continuous density.
		In the MMOU model, in the coordinates $(c,\alpha,\gamma)$,
		\[
		\mathcal I_X^{-1}=\mathcal I^{-1}
		=\diag\!\left\{\left(\frac{2c_i^2}{\pi_i}\right)_i,\
		\left(\frac{c_i}{\int x^2\,\mu_i(\dd x)}\right)_i,\
		\left(\frac{\gamma_{ij}}{\pi_i}\right)_{i\ne j}\right\}.
		\]
		In the run-and-tumble model $\mathcal I_C=1/(2c^2)$ and, in the
		coordinates $(\kappa,m,\lambda)$,
		\[
		\mathcal I_G=
		\begin{pmatrix}
		 \dfrac{1}{2\kappa}+\dfrac{m^2}{c\kappa(\kappa+2\lambda)}
		  &-\dfrac{m}{c(\kappa+2\lambda)}&0\\[4pt]
		 -\dfrac{m}{c(\kappa+2\lambda)}&1/c&0\\
		 0&0&1/\lambda
		\end{pmatrix}\succ0 .
		\]
	\end{proposition}
	See Appendix~\ref{app:model-verification} for the proof.

	In the active/passive model, let $(X,\Lambda)$ have the invariant law
	$\mu$ and put $J\coloneqq-\mathbf1_{\{\Lambda=1\}}+\mathbf1_{\{\Lambda=2\}}$,
	$H\coloneqq J^2$, $b_k\coloneqq\E[X^kH]$ and $d_k\coloneqq\E[X^k(1-H)]$.
	Write $g=1$ for the active group and $g=2$ for the passive group.

	\begin{proposition}[Information in the active/passive model]
		\label{prop:ps-information}
		Under the conditions of Proposition~\ref{prop:model-information} for
		the active/passive model, the following hold.

		\textup{(i)} The stationary moments are
		\[
		b_0=\frac s{r+s},\qquad d_0=\frac r{r+s},\qquad
		e\coloneqq\E[XJ]=\frac{m\,b_0}{\kappa+2\lambda+r},
		\]
		and $(b_2,d_2)$ solves
		$(2\kappa+r)b_2-s\,d_2=2me+c_1b_0$ and $-r\,b_2+(2\kappa+s)d_2=c_2d_0$.
		With observed regimes, $\mathcal I_C=\diag\{b_0/(2c_1^2),\,d_0/(2c_2^2)\}$
		and, in the coordinates $(\kappa,m,\lambda,r,s)$,
		\[
		\mathcal I_G=\mathcal I_G^{\rm dr}\oplus\diag\Bigl(\frac{b_0}r,\frac{d_0}s\Bigr),
		\qquad
		\mathcal I_G^{\rm dr}\coloneqq
		\begin{pmatrix}
			\dfrac{b_2}{c_1}+\dfrac{d_2}{c_2}&-\dfrac e{c_1}&0\\[6pt]
			-\dfrac e{c_1}&\dfrac{b_0}{c_1}&0\\[4pt]
			0&0&\dfrac{b_0}\lambda
		\end{pmatrix}\succ0 .
		\]

		\textup{(ii)} The filter and the predicted drift do not depend on
		$(r,s)$. On the
		active group the filter is the two-state filter of the direction
		with reversal rate $\lambda$, restarted from $(1/2,1/2)$ at each
		entry into the group. The predicted rates of change from the active
		to the passive group and back are $r$ and $s$.

		\textup{(iii)} Let $D_0\coloneqq\partial_{(\kappa,m,\lambda)}
		\bar B_0^{\xi,\infty}|_{\xi_0}$ on $\{G_0^\mu=1\}$. Then
		\[
		\mathcal J_X=\mathcal J_X^{\rm dr}\oplus\diag\Bigl(\frac{b_0}r,\frac{d_0}s\Bigr),
		\qquad
		\mathcal J_X^{\rm dr}=\frac{d_2}{c_2}\,e_1e_1^\top
		+\frac1{c_1}\E_\mu\big[\mathbf1_{\{G_0^\mu=1\}}D_0D_0^\top\big],
		\]
		with $e_1=(1,0,0)^\top$. Thus $\mathcal I_G-\mathcal J_X$ vanishes
		outside the $(\kappa,m,\lambda)$ block. If $\mathcal J_X^{\rm dr}\succ0$,
		the diagonal entries of $\mathcal I_X^{-1}$ and $\mathcal I^{-1}$ for
		$c_1,c_2,r,s$ coincide and equal $2c_1^2/b_0$, $2c_2^2/d_0$, $r/b_0$
		and $s/d_0$.
	\end{proposition}
	The two active regimes have the same exit rate $r$, so the common
	survival factor cancels when the filter is normalized. The equal entry
	rates $s/2$ reset the filter to $(1/2,1/2)$ independently of $s$.
	See Appendix~\ref{app:ps-information} for the proof.

	Under \eqref{eq:comparison-sampling}, Theorem~\ref{thm:hidden-grid-lan}
	therefore applies to all three models, and Corollary~\ref{cor:minimax}
	applies whenever $\mathcal J_X\succ0$.

	\subsection{Information with observed and hidden regimes}\label{sec:information-comparison}
	In MMOU the quadratic variation identifies the regime, so positions
	lose no information (Proposition~\ref{prop:model-information}).
	In run-and-tumble motion the common variance $c$ has bound $2c^2/n$ in
	both experiments. There is one covariance group, so $\lambda$ enters
	\eqref{eq:hidden-slow-information} only through the predicted drift,
	and $\mathcal J_X$ has no closed form.

	In Table~\ref{tab:relative-information} we take $\mathcal I_G$ from
	Proposition~\ref{prop:model-information} and approximate $\mathcal J_X$
	by $\widehat{\mathcal J}_X$ using the stationary filter
	(Appendix~\ref{app:num-information}).
	The variance ratio for coordinate $j$ is
	$(\widehat{\mathcal J}_X^{-1})_{jj}/(\mathcal I_G^{-1})_{jj}$.
	In a local direction $v\in\R^3\setminus\{0\}$ the estimated fraction
	of information retained is $v^\top\widehat{\mathcal J}_Xv/(v^\top\mathcal I_Gv)$.
	Its minimum and maximum are the extreme generalized eigenvalues of
	$(\widehat{\mathcal J}_X,\mathcal I_G)$.
	For each setting in both tables we differentiate the filter along $256$
	independent paths of length $1{,}200$ at mesh $1/400$. Monte Carlo standard
	errors for the information fractions are below $0.2$ percentage points.

	\begin{table}[!b]
		\caption{Run-and-tumble motion with $c=\kappa=1$.
			Variance ratios compare the hidden-regime bound to the observed-regime
			bound for each coordinate under joint estimation. The last three
			columns give the generalized eigenvalues as percentages.}
		\label{tab:relative-information}
		\centering\footnotesize
		\begin{tabular}{@{}rr@{\hspace{1.4em}}rrr@{\hspace{1.4em}}rrr@{}}
			\toprule
			& & \multicolumn{3}{c}{Variance ratio}
			& \multicolumn{3}{c}{Information retained (\%)}\\
			\cmidrule(lr){3-5}\cmidrule(l){6-8}
			$m$ & $\lambda$ & $\kappa$ & $m$ & $\lambda$ & Smallest & Middle & Largest\\
			\midrule
			1 & $1/4$ & 3.21 & 3.97 & 5.38 & 16.8 & 26.5 & 92.6\\
			2 & $1/4$ & 1.79 & 1.71 & 1.98 & 49.0 & 54.2 & 94.5\\
			3 & $1/4$ & 1.43 & 1.35 & 1.46 & 66.6 & 70.3 & 96.9\\
			\addlinespace[2pt]
			2 & $1/8$ & 1.54 & 1.51 & 1.51 & 62.9 & 66.4 & 97.2\\
			2 & $1/2$ & 2.22 & 1.98 & 3.05 & 30.6 & 44.7 & 89.7\\
			\bottomrule
		\end{tabular}
	\end{table}

	At $(m,\lambda)=(2,1/4)$, positions retain an estimated $49.0\%$ to
	$94.5\%$ of the drift and switching information across directions. At $\lambda=1/4$,
	increasing $m$ from $1$ to $3$ triples the drift difference $2m$,
	raises the minimum fraction retained from $16.8\%$ to $66.6\%$ and
	reduces the variance ratio for $\lambda$ from $5.38$ to $1.46$.
	At $m=2$, increasing $\lambda$ from $1/8$ to $1/2$ shortens the mean
	time between reversals from $8$ to $2$ and raises this ratio from
	$1.51$ to $3.05$.

	In the active/passive model, positions retain all information about
	$c_1,c_2,r,s$ even under joint estimation of all seven parameters
	(Proposition~\ref{prop:ps-information}). The loss is confined to
	$(\kappa,m,\lambda)$ and arises only during active periods.
	Table~\ref{tab:ps-information} gives the bounds at
	$\theta_*\coloneqq(c_1,c_2,\kappa,m,\lambda,r,s)=(1,2,1,1,1,1,1)$, with
	$\mathcal J_X^{\rm dr}$ approximated as in Appendix~\ref{app:num-ps}.
	In the $(\kappa,m,\lambda)$ block, positions retain an estimated
	$1.8\%$ to $87.2\%$ of the information across directions.
	For the reversal rate $\lambda$, the estimated variance bound is
	$55.07$ times the bound with observed regimes. A reversal leaves the
	covariance unchanged, and each entry into the active group restarts
	the filter from $(1/2,1/2)$.

	\begin{table}[!t]
		\caption{Active/passive model at $\theta_*$. Asymptotic variance bounds
			for joint estimation of all seven parameters, multiplied by $n$ for
			$c_1,c_2$ and by $T_n$ for the other parameters. Entries for
			$c_1,c_2,r,s$ are exact (Proposition~\ref{prop:ps-information}).
			Hidden-regime entries for $\kappa,m,\lambda$ use
			$\widehat{\mathcal J}_X^{\rm dr}$.}
		\label{tab:ps-information}
		\centering\footnotesize
		\begin{tabular}{@{}lrrr@{}}
			\toprule
			Parameter & Observed regimes & Hidden regimes & Variance ratio\\
			\midrule
			$c_1$ & $4$ & $4$ & $1$\\
			$c_2$ & $16$ & $16$ & $1$\\
			\addlinespace[2pt]
			$\kappa$ & $1.641$ & $2.719$ & $1.66$\\
			$m$ & $2.103$ & $8.782$ & $4.18$\\
			$\lambda$ & $2.000$ & $110.148$ & $55.07$\\
			\addlinespace[2pt]
			$r$ & $2$ & $2$ & $1$\\
			$s$ & $2$ & $2$ & $1$\\
			\bottomrule
		\end{tabular}
	\end{table}
	\section{Discussion}\label{sec:scope}
	The comparison between observed and hidden regimes assumes a known
	covariance partition with uniform separation between groups. We also
	assume uniformly positive switching rates, uniform ellipticity, smooth
	coefficients and uniform bounds on moments of the position process of
	every order. The number of regimes and the partition are part of the
	model specification. Selecting them from data is a separate question.

	Under the assumptions of Theorem~\ref{thm:hidden-grid-lan}, the
	information bound is nondegenerate when $\mathcal J_X\succ0$.
	Under complete separation this follows from $\mathcal J_X=\mathcal I_G$.
	For a common covariance or partial separation, the stationary filter
	gives a way to assess the eigenvalues of $\mathcal J_X$ numerically,
	as in Section~\ref{sec:information-comparison}.

	Several questions remain open. When two covariances approach each other
	as $n$ grows, how quickly must their difference vanish for the
	positions to lose information about the regimes? The filter forgets at a rate set by the lower
	bound on the switching rates, so rates that vanish in parts of the state
	space, measurement error and weaker recurrence require further analysis.

	\section{Proofs for the filter}\label{sec:filter-proofs}
	This section proves Theorem~\ref{hg:filter-contraction},
	Proposition~\ref{hg:filter-derivatives}, Proposition~\ref{hg:stationary-filter}
	and Theorem~\ref{hg:filter-gradient}.

	\subsection{Proof of Theorem~\ref{hg:filter-contraction}}\label{sec:proof-contraction}
	\begin{proof}
		Positive rates make all active components positive at $t>a$. Put
		$\ell_i(t)\coloneqq\log(U_{t,i}/\widetilde U_{t,i})$. Between group
		changes, the stochastic terms of $\log U_{t,i}$ and $\log\widetilde U_{t,i}$
		coincide, so
		\[
		\dot\ell_i=\sum_{j\in\mathcal P_g\setminus\{i\}}
		q_{ji}^\xi(X_t)\frac{\widetilde U_{t,j}}{\widetilde U_{t,i}}
		(e^{\ell_j-\ell_i}-1).
		\]
		Each summand is nonpositive at a maximizer $i^+$ and nonnegative at a
		minimizer $i^-$. Following \citet{CohenFausti2023}, keep the two terms
		joining the extrema. With $r\coloneqq\widetilde U_{t,i^-}/\widetilde U_{t,i^+}$,
		$\omega\coloneqq d_t>0$ and the arithmetic--geometric mean inequality,
		\[
		\begin{aligned}
			\dot\omega&\le-q_*\{r(1-e^{-\omega})+r^{-1}(e^\omega-1)\}
			\le-4q_*\sinh(\omega/2),\\
			\tfrac{\dd}{\dd t}\tanh(\omega/4)
			&\le-q_*\operatorname{sech}^2(\omega/4)\sinh(\omega/2)
			=-2q_*\tanh(\omega/4)
		\end{aligned}
		\]
		at differentiability times. At a group change each new ratio
		$U_{t,j}/\widetilde U_{t,j}$ is an average of the ratios just before the jump with
		weights proportional to $q_{ij}^\xi(X_t)\widetilde U_{t-,i}$, so
		$d_t$ does not increase. Since $\tanh(d_s/4)\le1$ for $s>a$, integrating
		and letting $s\downarrow a$ gives the first bound in \eqref{hg:contraction}.
		The ratio $(\sum_i U_{t,i})/(\sum_i\widetilde U_{t,i})$ is an average of the ratios
		$U_{t,i}/\widetilde U_{t,i}$ over $i\in\mathcal P_{G_t}$, so
		$\Pi_{t,i}/\widetilde\Pi_{t,i}\in[e^{-d_t},e^{d_t}]$ on that group
		and $|\Pi_{t,i}-\widetilde\Pi_{t,i}|\le e^{d_t}-1$. With
		$y\coloneqq e^{-2q_*(t-a)}$, the first bound gives
		$e^{d_t}-1\le\{(1+y)/(1-y)\}^2-1=4y/(1-y)^2$.
	\end{proof}

	\subsection{Proof of Proposition~\ref{hg:filter-derivatives}}\label{sec:proof-derivative-forgetting}
	By Theorem~\ref{hg:filter-contraction}, the effect of the initial
	distribution on the filtering probabilities decays at rate $2q_*$.
	Lemma~\ref{hg:window-bounds} justifies differentiation at a fixed finite cutoff.
	Conditioning on the positions then bounds the third derivatives of the
	filtering probabilities in $L^q$ by $C_q(1+l)^3$ on a window of length
	$l$, uniformly in the cutoff. A central difference with step of order
	$e^{-q_*l/2}$ transfers the forgetting to the first two derivatives.

	\paragraph*{Cutoff predictors}
	The joint likelihood ratio for $\xi+w$ relative to $\xi$ involves
	$b_i^{\xi+w}-b_i^\xi$, which \textup{\ref{ass:joint-lan}} bounds only by
	$C|w|(1+|x|)^{m_b}$. To justify differentiation on a finite window
	we first truncate the drift perturbation.
	For an integer $R_\chi\ge1$, choose smooth $0\le\chi_{R_\chi}\le1$ equal
	to one on $|x|\le R_\chi$ and zero on $|x|\ge2R_\chi$, and put
	\[
	b_i^{R_\chi,\xi}(x)\coloneqq b_i^{\xi_0}(x)
	+\chi_{R_\chi}(x)(b_i^\xi-b_i^{\xi_0})(x).
	\]
	We include the original drift by setting $\chi_\infty\equiv1$, so that
	$b_i^{\infty,\xi}=b_i^\xi$. Since only the drift perturbation is
	truncated, $b_i^{R_\chi,\xi_0}=b_i^{\xi_0}$ for every $R_\chi$.
	By \textup{\ref{ass:joint-lan}}, $|b_i^{R_\chi,\xi}(x)|\lesssim1+|x|$ and
	$|\partial_\xi^\varsigma b_i^{R_\chi,\xi}(x)|\lesssim(1+|x|)^{m_b}$
	for $1\le|\varsigma|\le3$, uniformly in $R_\chi$. For finite $R_\chi$
	these derivatives are also bounded by $C(1+R_\chi)^{m_b}$.

	Write $Y_{t,R_\chi}^\xi$ and $Y_{t,R_\chi}^{\xi,[a]}$ for the
	\emph{cutoff predictors} obtained from $Y_t^\xi$ and $Y_t^{\xi,[a]}$
	of Section~\ref{sec:derivative-forgetting} by replacing $b^\xi$ with
	$b^{R_\chi,\xi}$ in the filter and in the predicted drift.
	On the two-sided record $X^\mu$, write
	$Y_{t,R_\chi}^{\xi,\infty}\coloneqq\lim_{a\to-\infty}Y_{t,R_\chi}^{\xi,[a]}$
	whenever the limit exists. We prove the bounds of
	Proposition~\ref{hg:filter-derivatives} for these predictors with the
	same $\mathcal V$, $C$ and $c$ for all $R_\chi\in\{1,2,\ldots\}\cup\{\infty\}$.

	\paragraph*{Window bounds}
	Fix $R_\chi<\infty$. On $[0,l]$, fix $x\in\R^d$, a group $g$ and a prior $\pi$ on
	$\mathcal P_g$. Write $\Prob_\xi^{x,\pi}$ for the cutoff law on this
	window started from $\delta_x\otimes\pi$. Let $L_t(w)$ be the likelihood
	ratio of $\Prob_{\xi+w}^{x,\pi}$ relative to $\Prob_\xi^{x,\pi}$ for
	the joint window record through $t$, $0\le t\le l$. For a prior
	$\pi'$ on $\mathcal P_g$, write $\Pi_l^\xi(\pi')$ for the regime
	probabilities at time $l$ of the cutoff filter with parameter $\xi$ and
	prior $\pi'$.

	\begin{lemma}[Window bounds]\label{hg:window-bounds}
		Assume \ref{ass:well-posedness}, the covariance partition in \textup{\ref{ass:hidden-covariance-groups}} at $\eta_0$ and the coefficient
		conditions in \textup{\ref{ass:joint-lan}}.
		For $2\le s<\infty$ there is $C_s$ such that, uniformly in $x$, $g$,
		$\pi$, $l>0$ and $(\eta_0,\xi),(\eta_0,\xi+w)\in B(\theta_0,\varepsilon)$,
		\begin{equation}\label{hg:finite-window}
			\|L_l(w)\|_{L^s(\Prob_\xi^{x,\pi})}\le e^{C_s|w|^2(1+R_\chi)^{2m_b}l},\qquad
			\|\partial_w^\varsigma L_l(0)\|_{L^s(\Prob_\xi^{x,\pi})}
			\le C_s(1+l)^{C_s}(1+R_\chi)^{C_s},
		\end{equation}
		for $1\le|\varsigma|\le3$. For $\pi'\in\{\pi,\mathsf u_g\}$ and $1\le|\varsigma|\le3$,
		\begin{equation}\label{hg:window-filter-derivatives}
			\|\partial_\xi^\varsigma\Pi_l^\xi(\pi')\|_{L^s(\Prob_{\xi_0}^{x,\pi})}
			\le C_s(1+l)^{C_s}(1+R_\chi)^{C_s}
			e^{C_s|\xi-\xi_0|^2(1+R_\chi)^{2m_b}l}.
		\end{equation}
	\end{lemma}
	\begin{proof}
		In state $i$, write $\delta b_i\coloneqq b_i^{R_\chi,\xi+w}-b_i^{R_\chi,\xi}$
		and $r_{ij}\coloneqq q_{ij}^{\xi+w}/q_{ij}^\xi$. The cutoff gives
		$|\delta b_i|\lesssim(1+R_\chi)^{m_b}|w|$. For $s\ge2$, the drift of
		$L_t(w)^s$ is $L_{t-}(w)^s$ times
		\[
		\tfrac{s(s-1)}2|A_i^{-1/2}\delta b_i|^2
		+\sum_{j\ne i}q_{ij}^\xi\{r_{ij}^s-1-s(r_{ij}-1)\}
		\lesssim_s (1+R_\chi)^{2m_b}|w|^2 .
		\]
		Integration gives the first bound in \eqref{hg:finite-window}.
		Differentiating the log likelihood at zero and applying the
		Burkholder--Davis--Gundy inequality to its martingale terms gives the
		second. Continuity in \textup{\ref{ass:joint-lan}} and the higher moments in the first
		bound justify these $L^s$ derivatives.

		For $\pi'=\pi$, let $(X^{R_\chi,\xi},\Lambda^{R_\chi,\xi})$ have the cutoff
		law $\Prob_\xi^{x,\pi}$ and write $\mathscr X_l^{R_\chi,\xi}\coloneqq
		\sigma(X_s^{R_\chi,\xi}:0\le s\le l)$. Evaluating both filters on
		$X^{R_\chi,\xi}$, Bayes' formula and differentiation in a unit direction
		$v$ give
		\[
		\begin{aligned}
		\Pi_{l,i}^{\xi+w}(\pi)
		&=\frac{\E_\xi^{x,\pi}[\mathbf1_{\{\Lambda_l^{R_\chi,\xi}=i\}}L_l(w)\mid\mathscr X_l^{R_\chi,\xi}]}
		{\E_\xi^{x,\pi}[L_l(w)\mid\mathscr X_l^{R_\chi,\xi}]},\\
		\partial_v\Pi_{l,i}^\xi(\pi)
		&=\E_\xi^{x,\pi}\!\left[
		(\mathbf1_{\{\Lambda_l^{R_\chi,\xi}=i\}}-\Pi_{l,i}^\xi(\pi))\,\partial_vL_l(0)
		\mid\mathscr X_l^{R_\chi,\xi}\right].
		\end{aligned}
		\]
		Conditional Jensen's inequality and \eqref{hg:finite-window} with the
		laws interchanged bound every inverse moment of the denominator locally in $w$.
		The denominator equals one at $w=0$, so the quotient rule expresses
		$\partial_\xi^\varsigma\Pi_l^\xi(\pi)$, $|\varsigma|\le3$, through conditional
		expectations of the derivatives $\partial_w^{\varsigma'}L_l(0)$, $|\varsigma'|\le3$.
		Conditional Jensen's inequality and \eqref{hg:finite-window} give the
		bound \eqref{hg:window-filter-derivatives} under $\Prob_\xi^{x,\pi}$
		without the exponential factor. H\"older's inequality gives
		\[
		\|\partial_\xi^\varsigma\Pi_l^\xi(\pi)\|_{L^s(\Prob_{\xi_0}^{x,\pi})}
		\le\|\partial_\xi^\varsigma\Pi_l^\xi(\pi)\|_{L^{2s}(\Prob_\xi^{x,\pi})}
		\|\dd\Prob_{\xi_0}^{x,\pi}/\dd\Prob_\xi^{x,\pi}\|_{L^2(\Prob_\xi^{x,\pi})}^{1/s},
		\]
		and \eqref{hg:finite-window} gives \eqref{hg:window-filter-derivatives}.
		For $\pi'=\mathsf u_g$, apply this bound with $\pi=\mathsf u_g$ and use
		$\Prob_{\xi_0}^{x,\pi}\le|\mathcal P_g|\Prob_{\xi_0}^{x,\mathsf u_g}$.
	\end{proof}

	\begin{proof}[Proof of Proposition~\ref{hg:filter-derivatives}]
		Fix $\rho>0$ with $(\eta_0,\xi)\in B(\theta_0,\varepsilon)$ for
		$|\xi-\xi_0|\le2\rho$. First take $R_\chi<\infty$. On $[s,s+l]$, $l>0$,
		let $P$ be the true joint law and $P'$ the cutoff law at $\xi$ with
		the same distribution of $(X_s,G_s)$. Under $P'$ use the true prior
		given $(X_s,G_s)$ or $\mathsf u_{G_s}$, held fixed in $\xi$. Let
		$\mathscr H$ be the position $\sigma$-field on the window. Under
		stationarity we can include the observed past through $s$ in
		$\mathscr H$, with its true law under both measures, and use the true
		prior conditional on that past.

		For a unit vector $v$, take the joint likelihood ratio $L_l(zv)$ of
		Lemma~\ref{hg:window-bounds} under $P'$ and put
		\[
		K\coloneqq\int_s^{s+l}(1+|X_u|)^{2m_b}\dd u,\qquad
		U\coloneqq\sum_{k=1}^3\left|\bigl[\partial_z^k\log L_l(zv)\bigr]_{z=0}\right|.
		\]
		We bound the filter derivatives uniformly in $s,R_\chi,v$ and $\xi$ in this ball.

		\emph{An exponential bound under the candidate law.}
		Let $N_l$ count the regime changes on the window. For $k=1,2,3$ let $M_k$ be the
		continuous $P'$-martingale starting at zero with Brownian integrand
		$(\partial_v^k b_i^{R_\chi,\xi})^\top A_i^{-1}\sigma_i$ in regime $i$.
		Differentiating the joint log likelihood gives
		\[
		U\le\sum_{k=1}^3 |M_k(s+l)|+C_0(K+N_l),\qquad
		\langle M_k\rangle_{s+l}\le C_0K .
		\]
		Indeed, $|\partial_v^k b_i^{R_\chi,\xi}(x)|\lesssim(1+|x|)^{m_b}$ by
		\textup{\ref{ass:joint-lan}}. The continuous part of the $k$th derivative
		minus $M_k(s+l)$ equals
		\[
		-\frac12\sum_{j=1}^{k-1}\binom{k}{j}\int_s^{s+l}
		\big[(\partial_v^j b_i^{R_\chi,\xi}(x))^\top A_i(x)^{-1}
		 (\partial_v^{k-j} b_i^{R_\chi,\xi}(x))\big]_{(x,i)=(X_u,\Lambda_{u-})}\dd u .
		\]
		This is bounded in absolute value by $CK$. The jump contribution is bounded by
		$C(N_l+l)$ since the derivatives of $q_{ij}^\xi$ and $\log q_{ij}^\xi$ are bounded for $i\ne j$.
		The exponential supermartingale inequality and the jump intensity bound give
		\[
		\E_{P'}\exp(\pm4 M_k(s+l)-8\langle M_k\rangle_{s+l})\le1,\qquad
		\E_{P'}e^{4 C_0N_l}\le e^{C_1l}.
		\]
		Since $K\ge l$, summing over signs and applying H\"older's inequality
		with four factors gives $\E_{P'}e^{U-CK}\le C$ for sufficiently large $C$.

		\emph{Changing the law after conditioning.}
		Write $D\coloneqq\dd P/\dd P'$ and $D_X\coloneqq\E_{P'}[D\mid\mathscr H]$.
		The initial density ratio is at most $N$ for both priors. Absolute continuity follows
		from the bounded drift difference at each finite cutoff and the positive, bounded rates.
		Under $P$ the Brownian part of $\log D$ has bracket bounded by $CK$ and the other
		terms are bounded above by $C(1+K+N_l)$. For $2\le r<\infty$, \textup{\ref{ass:joint-lan}} gives
		$\|K\|_{L^r(P)}\lesssim_r l$. The jump intensity bound and the
		Burkholder--Davis--Gundy inequality therefore give
		\[
		\|\log^+D_X\|_{L^r(P)}\le\|\log^+D\|_{L^r(P)}\lesssim_r 1+l .
		\]
		The first inequality follows from conditional Jensen's inequality under $P'$ for
		$x\mapsto x(\log^+x)^r$, extended by zero at $x=0$.
		Since $K$ is $\mathscr H$-measurable, the exponential bound implies that $H\coloneqq\log\E_{P'}[e^U\mid\mathscr H]$ is finite and
		\[
		\E_{P} e^{H-CK-\log D_X}
		=\E_{P'}[\mathbf 1_{\{D_X>0\}} e^{U-CK}]\le C .
		\]
		Thus the positive part of $H-CK-\log D_X$ has an exponential tail under $P$.
		Since $0\le H\le CK+\log^+D_X+(H-CK-\log D_X)^+$, $\|H\|_{L^r(P)}\lesssim_r 1+l$.

		\emph{Derivatives on a finite window.}
		Write $\Pi^\xi$ for the terminal filter under $P'$. At each finite cutoff
		Lemma~\ref{hg:window-bounds} justifies differentiation of Bayes' formula. In particular, for a terminal regime $i$,
		\[
		\Pi_i^{\xi+zv}=
		\frac{\E_{P'}[\mathbf1_{\{\Lambda_{s+l}=i\}}L_l(zv)\mid\mathscr H]}
		     {\E_{P'}[L_l(zv)\mid\mathscr H]} .
		\]
		For fixed $l,R_\chi<\infty$, the initial density bound and
		\eqref{hg:finite-window} with the reverse parameter shift give
		$D\in L^r(P')$ for all finite $r\ge2$. H\"older's inequality transfers
		differentiability to $L^r(P)$. Continuity follows from coefficient
		continuity and uniform integrability by
		\eqref{hg:finite-window}--\eqref{hg:window-filter-derivatives}
		with larger exponents.
		The denominator equals one at
		$z=0$ and $\big|[\partial_z^k L_l(zv)]_{z=0}\big|\lesssim (1+U)^k$ for $k\le3$.
		The quotient rule and conditional H\"older's inequality give, for $j=1,2,3$,
		\[
		|\partial_v^j\Pi^\xi|
		\lesssim \E_{P'}[(1+U)^j\mid\mathscr H]\le (j+H)^j,\qquad
		\|\partial_v^j\Pi^\xi\|_{L^r(P)}\lesssim_r(1+l)^j .
		\]
		For the conditional moment use the concavity of $x\mapsto(j+\log x)^j$
		on $[1,\infty)$ at $x=e^U$. For the norm estimate use the bound for $H$
		with exponent $jr$.

		On $\mathcal A_R\coloneqq\{\sup_{s\le u\le s+l}|X_u|\le R\}$ the filter recursion agrees with
		the original one for all $R_\chi\ge R$. Multiplication by $\mathbf1_{\mathcal A_R}$ commutes with
		parameter differentiation. Thus two such filters have equal derivatives there.
		By H\"older's inequality and the preceding bound with exponent $2r$,
		their derivatives of order $j$ differ in $L^r(P)$ by at most
		$C_r(1+l)^jP(\mathcal A_R^c)^{1/(2r)}$, uniformly in $\xi$. This tends to
		zero for fixed $l$ by continuity of the position paths. Polarization
		gives the mixed derivatives. Integration along parameter segments
		identifies the limits as the derivatives of the original filter. The
		product rule, H\"older's inequality and \textup{\ref{ass:joint-lan}} give
		the same convergence for the predicted drift and group transition rates.

		\emph{Exponential forgetting.}
		For $l\ge1$, take two filters with the same $\xi$ ending
		at $t$, started at $t-l''$ and $t-l'$ with $l\le l'\le l''\le l+1$. Each
		starts from the uniform law on the observed group, or from the
		prescribed prior if it starts at zero. Let $F(\xi)$ be the difference of
		their terminal regime probabilities. Theorem~\ref{hg:filter-contraction}
		from time $t-l'$ gives $|F(\xi)|\le Ce^{-2q_*l}$ pathwise.
		The polynomial bound above applies to both filters under the true law
		by the Markov property at their starting times. In particular,
		$\|\partial_v^3 F(\xi)\|_{L^{2q}}\lesssim_q(2+l)^3$
		for $|\xi-\xi_0|\le2\rho$, including $R_\chi=\infty$.

		Let $\mathcal V\coloneqq B(\xi_0,\rho)$.
		For $\xi\in\mathcal V$ and a unit vector $v$, put
		$z\coloneqq(\rho/2)e^{-q_*l/2}$. Taylor's formula at $\xi\pm zv$ gives,
		for $j=1,2$ and suprema over $[\xi-zv,\xi+zv]$,
		\begin{equation}\label{hg:central-difference-estimate}
			\begin{aligned}
				\|\partial_v^j F(\xi)\|_{L^{2q}}
				&\lesssim z^{-j}\sup\|F\|_{L^{2q}}+z^{3-j}\sup\|\partial_v^3 F\|_{L^{2q}}\\
				&\lesssim z^{-j}e^{-2q_*l}
				+z^{3-j}(2+l)^3\lesssim (2+l)^3e^{-q_*l/2} .
			\end{aligned}
		\end{equation}
		Polarization gives the mixed derivatives. For $j=0$ use
		Theorem~\ref{hg:filter-contraction} directly.

		Comparing windows of lengths $t-a,t-a+1,\ldots$ up to
		the full record $[0,t)$, and summing the bounds
		\eqref{hg:central-difference-estimate} over the lengths, gives the
		restart bound for $t-a\ge1$. The same sum from $t-a'$ to $t-a$ gives the
		bound for two restarts. For any record of length at least one, telescope
		from its final unit window to bound the derivatives of its terminal regime
		probabilities uniformly in $L^{2q}$. For shorter records use
		the polynomial bound on a finite window directly. These uniform bounds
		also give the restart estimates when the shorter window has length below one.

		The product rule and H\"older's inequality transfer the $L^{2q}$ bounds
		for the regime probabilities to $L^q$ bounds for $\bar B_t^\xi$ and
		$\bar Q_{gg',t}^\xi$. The drift has at most linear growth, its
		$\xi$-derivatives at $x$ are bounded by $C(1+|x|)^{m_b}$, and \textup{\ref{ass:joint-lan}}
		gives $\sup_{s\ge0}\E|X_s|^m<\infty$ for every $m\ge1$.

		Under \ref{ass:hf-process}, truncation as in Appendix~\ref{app:grid-frozen-tv}
		gives $\E_\mu|X_0^\mu|^m\le\sup_{s\ge0}\E|X_s|^m$.
		Thus the bounds hold under $\Prob_\mu$, also for restarts at
		negative times by stationarity. The bound for two restarts makes
		$(Y_{t,R_\chi}^{\xi,[a]})_{a\to-\infty}$ and its first two derivatives
		Cauchy in $L^q(\Prob_\mu)$ uniformly in $\xi\in\mathcal V$. Integrating along
		parameter segments identifies the limits of the derivatives with those
		of $Y_{t,R_\chi}^{\xi,\infty}$. By Theorem~\ref{hg:filter-contraction}, the limit of
		the regime probabilities does not depend on the starting priors.
		For $R_\chi=\infty$, Proposition~\ref{hg:stationary-filter} identifies
		the limit with $Y_t^{\xi,\infty}$.
	\end{proof}
	\subsection{Proofs of Proposition~\ref{hg:stationary-filter} and Theorem~\ref{hg:filter-gradient}}\label{sec:proof-filter-gradient}
	\begin{proof}[Proof of Proposition~\ref{hg:stationary-filter}]
		The candidate law $\Prob_\xi^{[a]}$ uses the prior
		$\Prob_\mu(\Lambda_a^\mu\in\cdot\mid X_a^\mu,G_a^\mu)$ at $a$.
		For $a'<a<t$, the filter started at $a'$ supplies another prior at $a$.
		Theorem~\ref{hg:filter-contraction} therefore makes the probabilities Cauchy
		in $L^q(\Prob_\mu)$ as $a\to-\infty$, independently of the starting priors.
		At $\xi_0$, the martingale convergence theorem applied to the increasing
		position histories gives
		$\Pi_{t-,i}^{\xi_0,\infty}=\Prob_\mu(\Lambda_t^\mu=i\mid\mathscr H_t^{X^\mu})$.
	\end{proof}

	\paragraph*{Differentiation on a finite interval}
	We use the following estimate both for the stationary filter gradient
	and for the score of the continuous position record in Section~\ref{hg:grid-slow}.
	Under the assumptions of Theorem~\ref{hg:filter-gradient}, fix $T>0$ and
	let $R_T(w)$ be the likelihood ratio of the continuous joint record on
	$[0,T]$ at $(\eta_0,\xi_0+w)$ relative to $\theta_0$, with the same
	initial law $\varpi$. For $w$ sufficiently small put
	\[
	\delta b_i\coloneqq b_i^{\xi_0+w}-b_i,\qquad
	u_{ij}\coloneqq\log(q_{ij}^{\xi_0+w}/q_{ij}),\quad i\ne j .
	\]
	By the joint likelihood formula in Appendix~\ref{hg:filter},
	$\E R_T(w)=1$ and, with coefficients evaluated at $X_t$,
	\[
	\begin{aligned}
	\log R_T(w)
	&=\int_0^T[\delta b_i^\top A_i^{-1}\sigma_i]_{i=\Lambda_{t-}}\dd B_t
	-\tfrac12\int_0^T|A_t^{-1/2}\delta b_{\Lambda_{t-}}|^2\dd t\\
	&\quad+\sum_{i\ne j}\int_0^T u_{ij}\dd M_{ij}(t)\\
	&\quad+\sum_{i\ne j}\int_0^T\mathbf1_{\{\Lambda_{t-}=i\}}q_{ij}
	\{u_{ij}-e^{u_{ij}}+1\}\dd t .
	\end{aligned}
	\]
	By Taylor's formula and \textup{\ref{ass:joint-lan}}, the remainders
	after linearizing $\delta b_i(X_t)$ and $u_{ij}(X_t)$ in $w$ are
	$O_{L^2}(|w|^2)$ uniformly in $t$. The martingale isometry bounds the
	resulting error in the two martingale terms by $C\sqrt T|w|^2$ in $L^2$.
	Since $\|\delta b_i(X_t)\|_{L^2}\lesssim |w|$ and $|u_{ij}(X_t)|\lesssim |w|$,
	the finite variation terms are $O_{L^1}(T|w|^2)$. Thus
	\[
	\|\log R_T(w)-w^\top S_G^{\rm full}(T)\|_{L^1}
	\lesssim(\sqrt T+T)|w|^2 .
	\]
	Since $x-1-\log x\ge0$ for $x>0$ and $\E S_G^{\rm full}(T)=0$,
	\[
	\|R_T(w)-1-\log R_T(w)\|_{L^1}=-\E\log R_T(w)
	\le\|\log R_T(w)-w^\top S_G^{\rm full}(T)\|_{L^1}.
	\]
	It follows that
	\begin{equation}\label{hg:joint-ratio-derivative}
		\|R_T(w)-1-w^\top S_G^{\rm full}(T)\|_{L^1}
		\lesssim(\sqrt T+T)|w|^2 .
	\end{equation}
	The same estimate holds in $L^1(\Prob_\mu)$ on any interval of length
	$T$ of the stationary record, with the law of the past through the left
	endpoint held fixed. Indeed, the Markov property gives the same likelihood
	ratio conditional on the starting state, and $\mu$ has moments of every
	order by the proof of Proposition~\ref{hg:filter-derivatives}.

	\begin{proof}[Proof of Theorem~\ref{hg:filter-gradient}]
		Take all $L^q$ norms under $\Prob_\mu$.
		The filter agrees almost surely with its left limit at deterministic times.
		Let $\mathscr F_s^\mu\coloneqq\sigma(Z_u^\mu:u\le s)$ with the usual
		augmentation. Write $\Pi_s\coloneqq\Pi_{s-}^{\xi_0,\infty}$
		at deterministic $s\in\R$. We first show that the series in the theorem
		converges, then identify its sum $\mathcal D_{t,i}$ as the gradient
		of the filtering probability.
		By the Markov property, $\E_\mu[J_i\mid\mathscr H_t^{X^\mu}\vee\mathscr F_{t-j}^\mu]$
		is the $i$th entry of the filter on $X^\mu_{[t-j,t]}$ started at
		$\Lambda_{t-j}^\mu$, while $\Pi_{t,i}$ uses the prior $\Pi_{t-j}$.
		Theorem~\ref{hg:filter-contraction} for $j\ge1$ and $|J_i-\Pi_{t,i}|\le1$
		for $j=0$ give, for $V\in L^q(\mathscr F_{t-j}^\mu,\Prob_\mu)$,
		\[
		\big\|\E_\mu[(J_i-\Pi_{t,i})V\mid\mathscr H_t^{X^\mu}]\big\|_{L^q}
		\lesssim e^{-2q_*j}\|V\|_{L^q} .
		\]
		Stationarity, the Burkholder--Davis--Gundy inequality and
		\textup{\ref{ass:joint-lan}} give $\sup_j\|S_j\|_{L^{2q}}<\infty$.
		Taking $V=S_j$ proves the asserted absolute convergence.

		For an integer $l\ge1$, start the filter on $X^\mu_{[t-l,t]}$
		from $\Pi_{t-l}$, held fixed as $\xi$ varies. Write $\Pi_{t,l;i}^\xi$
		for its $i$th regime probability at $t$. Then
		$\Pi_{t,l;i}^{\xi_0}=\Pi_{t,i}$.
		With $R_l(w)$ evaluated on $[t-l,t]$, Bayes' formula gives
		\[
		\Pi_{t,l;i}^{\xi_0+w}
		=\frac{\E_\mu[J_i R_l(w)\mid\mathscr H_t^{X^\mu}]}
		{\E_\mu[R_l(w)\mid\mathscr H_t^{X^\mu}]} .
		\]
		The joint score on this window is $\sum_{j=0}^{l-1}S_j$.
		By \eqref{hg:joint-ratio-derivative} and conditional Jensen's inequality,
		the numerator and denominator are differentiable in $L^1$ at zero.
		Since the denominator equals one there, the difference quotients
		of the ratio converge in probability. Their limit agrees with the
		$L^q$ derivative obtained in the proof of Proposition~\ref{hg:filter-derivatives}
		with the observed past $\mathscr H_{t-l}^{X^\mu}$ included. Thus
		\begin{equation}\label{hg:window-gradient}
			\left.\nabla_\xi\Pi_{t,l;i}^\xi\right|_{\xi_0}
			=\sum_{j=0}^{l-1}\E_\mu[(J_i-\Pi_{t,i})S_j\mid\mathscr H_t^{X^\mu}].
		\end{equation}

		Compare the two filters started at $t-l$ from $\Pi_{t-l}$ and
		$\mathsf u_{G_{t-l}^\mu}$. The estimate \eqref{hg:central-difference-estimate}
		applies to these priors. Combining it with the stationary restart
		bound of Proposition~\ref{hg:filter-derivatives} gives
		\[
		\left\|\left.\nabla_\xi
		(\Pi_{t-,i}^{\xi,\infty}-\Pi_{t,l;i}^\xi)\right|_{\xi_0}
		\right\|_{L^q}\le Ce^{-cl}.
		\]
		Letting $l\to\infty$ in \eqref{hg:window-gradient} identifies
		$\left.\nabla_\xi\Pi_{t-,i}^{\xi,\infty}\right|_{\xi_0}=\mathcal D_{t,i}$.
		The product rule and H\"older's inequality give \eqref{hg:predictor-gradient}.
	\end{proof}

	\section{Proofs for local asymptotic normality}\label{sec:lan-proofs}
	This section proves Proposition~\ref{prop:slow-experiment} and
	Theorem~\ref{thm:hidden-grid-lan}.
	We use the observed grid $\sigma$-field $\mathscr X_n$ and covariance group
	index $G_t$ of Section~\ref{sec:setting}. Write the local direction in
	Theorem~\ref{thm:hidden-grid-lan} in blocks $u\in\R^{p_c}$ and
	$v\in\R^{p-p_c}$. Let $\Prob_{n,u,v}^Z$ be the law of the sampled pairs
	at $(\eta_0+u/\sqrt n,\xi_0+v/\sqrt{T_n})$ and $\Prob_{n,u,v}^X$ its
	position marginal. Write $L_n^Y(u,v)\coloneqq\dd\Prob_{n,u,v}^Y/\dd\Prob_{n,0,0}^Y$
	for $Y\in\{X,Z\}$. To isolate the diffusion likelihood at the perturbed
	drift and switching parameter, split
	\[
	\log L_n^X(u,v)=
	\underbrace{\log\frac{L_n^X(u,v)}{L_n^X(0,v)}}_{\text{diffusion}}
	+\underbrace{\log L_n^X(0,v)}_{\text{drift and switching at }\eta_0}.
	\]
	The diffusion part is obtained by conditioning the joint expansion of
	Theorem~\ref{thm:joint-lan-bound} on the positions. This works because the
	projected diffusion score recovers the diffusion score of the joint
	experiment in $L^2$ (Lemma~\ref{hg:score-projection}). For the drift and
	switching part at $\eta_0$, the sampled positions retain the information
	$\mathcal J_X$ of the continuous position record
	(Proposition~\ref{prop:slow-experiment}). Its proof combines the forgetting of
	the filter and of its parameter derivatives (Section~\ref{sec:filter}) with a
	general projection lemma.

	Section~\ref{sec:general-lemmas} gives two general lemmas.
	Sections~\ref{hg:grid-slow} and~\ref{hg:slow-claims} prove
	Proposition~\ref{prop:slow-experiment}. Section~\ref{hg:fast-tools} recovers
	the diffusion score, and Section~\ref{hg:fast-section} proves
	Theorem~\ref{thm:hidden-grid-lan}.

	\subsection{Two general lemmas}\label{sec:general-lemmas}\label{sec:proof-projection}
	The first lemma transfers a likelihood expansion to a sub-$\sigma$-field.
	The second bounds the error of projecting an additive score onto a sampling grid.

	\begin{lemma}[Conditioning a likelihood expansion]\label{hg:conditional-transfer}
		Let $P_n,Q_n$ be equivalent, mutually contiguous laws with
		$L_n\coloneqq\dd Q_n/\dd P_n$. Let $B_n>0$ be measurable with respect
		to a sub-$\sigma$-field $\mathscr D_n$. If $\log B_n=O_{P_n}(1)$ and
		$\log(L_n/B_n)=o_{P_n}(1)$, then
		\[
		\log\frac{\E_{P_n}[L_n\mid\mathscr D_n]}{B_n}=o_{P_n}(1),
		\]
		where $\E_{P_n}[L_n\mid\mathscr D_n]$ is the likelihood ratio of the
		restrictions of $Q_n$ and $P_n$ to $\mathscr D_n$.
	\end{lemma}
	\begin{proof}
		Following \citet[Proposition~4]{GloterGobet2008}, put
		$V_n\coloneqq1\wedge|\log(L_n/B_n)|$. By contiguity and boundedness,
		$\E_{P_n}V_n+\E_{Q_n}V_n\to0$. Since $|L_n-B_n|\le(L_n+B_n)V_n$,
		\begin{equation}\label{hg:conditional-transfer-equation}
			\left|\frac{\E_{P_n}[L_n\mid\mathscr D_n]}{B_n}-1\right|
			\le B_n^{-1}\E_{P_n}[L_nV_n\mid\mathscr D_n]+\E_{P_n}[V_n\mid\mathscr D_n]
			=o_{P_n}(1).
		\end{equation}
		The two conditional expectations have means $\E_{Q_n}V_n$ and
		$\E_{P_n}V_n$, respectively, and $B_n^{-1}=O_{P_n}(1)$. Taking logarithms
		gives the claim.
	\end{proof}

	Let $O=(O_t)_{t\ge0}$ and $O^\star=(O_t^\star)_{t\in\R}$ have càdlàg
	paths in a Polish space, with $O^\star$ stationary. For the switching
	diffusion these records are $O=X$ and $O^\star=X^\mu$. Write
	$\mathscr H_t^\star\coloneqq\sigma(O_s^\star:s\le t)$ and let
	$\alpha_\star(a)$ be the strong mixing coefficient between
	$\mathscr H_0^\star$ and $\sigma(O_s^\star:s\ge a)$.
	For integers $j\ge\ell\ge1$ put
	$O^{j,\ell}\coloneqq(O_{j+s})_{-\ell\le s\le1}$ and define
	$O^{\star,j,\ell}$ analogously for all integer $j$.
	Write $\mathscr D_n\coloneqq\sigma(O_{k\Delta_n}:0\le k\le n)$,
	$\mathcal L$ for law and $\E_\star$ for expectation on the stationary
	record. Norms use the law of the indicated record.

	\begin{lemma}[Projection of score increments onto a grid]\label{hg:projection-lemma}
		Suppose $C,c>0$ satisfy
		\[
		\alpha_\star(a)+
		\big\|\mathcal L((O_{a+s})_{s\ge0})-\mathcal L((O^\star_{a+s})_{s\ge0})\big\|_{\rm TV}
		\le Ce^{-ca},\qquad a\ge0 .
		\]
		Let $S_t$ be a vector measurable with respect to $\sigma(O_s:0\le s\le t)$,
		with $S_0=0$, and put $U_j\coloneqq S_{j+1}-S_j$.
		For some $q>2$ suppose $\|S_{j+h}-S_j\|_{L^q}$ is bounded uniformly
		over integers $j\ge0$ and $0\le h\le1$. Let $U_j^\star$ be centered,
		$\mathscr H_{j+1}^\star$-measurable and jointly stationary with $O^\star$
		under integer shifts, with $\|U_0^\star\|_{L^q}<\infty$.
		Suppose that for each integer $\ell\ge1$ a common Borel function
		$f_\ell$ of the observation window satisfies
		\begin{equation}\label{hg:window-forget}
		 \|U_j-f_\ell(O^{j,\ell})\|_{L^q}+
		 \|U_j^\star-f_\ell(O^{\star,j,\ell})\|_{L^q}\le Ce^{-c\ell},
		 \qquad j\ge\ell .
		\end{equation}
		Then, whenever $\Delta_n\to0$ and $T_n=n\Delta_n\to\infty$,
		\[
		 T_n^{-1/2}\big\|S_{T_n}-\E[S_{T_n}\mid\mathscr D_n]\big\|_{L^2}\to0 .
		\]
	\end{lemma}

	\begin{proof}[Proof of Lemma~\ref{hg:projection-lemma}]
		\emph{Step 1. Approximation on a fixed window.}
		Work coordinatewise and fix $\ell$. By stationarity the bound in
		\eqref{hg:window-forget} for $U_j^\star$ holds at every integer $j$.
		Coordinates on a countable dense set together with the right endpoint
		generate the path $\sigma$-field by right continuity.
		The martingale convergence theorem followed by density of bounded
		continuous functions in $L^q$ of the finite-dimensional law gives
		$s_1,\ldots,s_m\in[-\ell,1]$ and a bounded continuous $g$ such that
		\[
		 \|f_\ell(O^{\star,0,\ell})-g(O^\star_{s_1},\ldots,O^\star_{s_m})\|_{L^q}
		 \le e^{-c\ell}.
		\]
		Round each time $t$ up to $r_n(t)\coloneqq\Delta_n\lceil t/\Delta_n\rceil$.
		For a path $o$ put
		\[
		 g_{n,j}(o)\coloneqq g(o_{r_n(j+s_1)},\ldots,o_{r_n(j+s_m)}),\qquad
		 \widehat u_{n,j}(o)\coloneqq g_{n,j}(o)-\E_\star g_{n,j}(O^\star).
		\]
		By stationarity the rounding error on $O^\star$ reduces to shifts
		of the fixed $s_i$ by amounts in $[0,\Delta_n]$. Right continuity,
		continuity of $g$ and the dominated convergence theorem give convergence
		to zero in $L^q$, uniformly in $j$. Since $U_j^\star$ is centered,
		subtracting the stationary mean at most doubles the approximation error.
		Thus
		\[
		 H_{n,j}\coloneqq U_j^\star-\widehat u_{n,j}(O^\star),\qquad
		 \E_\star H_{n,j}=0,\qquad
		 \limsup_n\sup_j\|H_{n,j}\|_{L^q}\le Ce^{-c\ell}.
		\]
		For $n$ sufficiently large depending on $\ell$, the $L^q$ norms of
		$H_{n,j}$ and $\widehat u_{n,j}(O^\star)$ are bounded independently
		of $\ell,j$.

		\emph{Step 2. Summation of covariances.}
		For $r>2\ell+6$ put $m_r\coloneqq\lfloor r/2\rfloor$.
		Replace $U_{j+r}^\star$ in $H_{n,j+r}$ by $f_{m_r}(O^{\star,j+r,m_r})$.
		By \eqref{hg:window-forget} and H\"older's inequality, the change
		in its covariance with $H_{n,j}$ is at most $Ce^{-cm_r}$.
		For $\Delta_n\le1$, $H_{n,j}$ is $\mathscr H_{j+2}^\star$-measurable.
		Both the replacement and $\widehat u_{n,j+r}(O^\star)$ depend only
		on observations from $j+r-m_r$ onward. Their $L^q$ norms are uniformly
		bounded by Step~1 and \eqref{hg:window-forget}. Davydov's covariance
		inequality \citep{Davydov1968} therefore gives
		\[
		|\Cov(H_{n,j},H_{n,j+r})|
		\le C\big\{e^{-cm_r}+\alpha_\star(r-m_r-2)^{1-2/q}\big\}
		\le Ce^{-c'r}.
		\]
		At smaller lags use the Cauchy--Schwarz inequality and Step~1.
		Summing over the lags, for any consecutive set $\mathcal A_n$ of at
		most $T_n$ integers we obtain
		\begin{equation}\label{hg:proxy-variance}
		 \limsup_n T_n^{-1}\Big\|\sum_{j\in\mathcal A_n}H_{n,j}\Big\|_{L^2}^2
		 \le C\big\{(1+\ell)e^{-2c\ell}+e^{-c'\ell}\big\}.
		\end{equation}

		\emph{Step 3. Passage to the prescribed start.}
		Set $a_n\coloneqq\lceil\log^2(2+T_n)\rceil$.
		Under a maximal coupling $\Prob_{\rm cpl}$ of the two future paths
		from $a_n$, the event $\mathcal C_n$ that they agree has probability
		at least $1-Ce^{-ca_n}$.
		Complete both records using the conditional laws of their pasts
		given their futures, which exist on the respective path spaces.
		Take $\mathcal A_n\coloneqq\{a_n+\ell,\ldots,\lfloor T_n\rfloor-1\}$.
		For $j\in\mathcal A_n$ each rounded time is in the sample because
		$j+1\le T_n$ and $T_n$ is a grid point. Hence
		$\sum_{j\in\mathcal A_n}\widehat u_{n,j}(O)$ is $\mathscr D_n$-measurable.
		The omitted increments, including the last fractional one, have
		total $L^2$ norm at most $C(a_n+\ell+1)$.

		On $\mathcal C_n$ the two grid statistics agree and the two windows
		starting at $a_n$ coincide. Applying \eqref{hg:window-forget} to
		$f_{j-a_n}$ on both records gives
		$\|\mathbf1_{\mathcal C_n}(U_j-U_j^\star)\|_{L^2}\le Ce^{-c(j-a_n)}$.
		On $\mathcal C_n^c$, H\"older's inequality, the uniform $q$th moments
		of the increments and boundedness of $g$ give, under the coupling law,
		\[
		 \|\mathbf1_{\mathcal C_n^c}\{U_j-\widehat u_{n,j}(O)-H_{n,j}\}\|_{L^2}
		 \le C_\ell\Prob_{\rm cpl}(\mathcal C_n^c)^{1/2-1/q}.
		\]
		After summation and division by $\sqrt{T_n}$, these bounds give
		\[
		 \frac1{\sqrt{T_n}}
		 \Big\|S_{T_n}-\sum_{j\in\mathcal A_n}\{\widehat u_{n,j}(O)+H_{n,j}\}\Big\|_{L^2}
		 \le \frac{C(a_n+\ell+1)}{\sqrt{T_n}}+
		 C_\ell\sqrt{T_n}e^{-ca_n(1/2-1/q)}\to0 .
		\]
		By the minimizing property of conditional expectation in $L^2$,
		\eqref{hg:proxy-variance} now bounds the limit superior of the
		normalized mean square projection error. Let $\ell\to\infty$ to conclude.
	\end{proof}
	\subsection{Proof of Proposition~\ref{prop:slow-experiment}}\label{hg:grid-slow}
	\begin{proof}
		\emph{Step 1. Continuous observation.}
		For fixed $T>0$, condition the joint likelihood ratio $R_T(w)$ of
		Section~\ref{sec:proof-filter-gradient} on the position record.
		By Lemma~\ref{hg:group-filter}(a) and \eqref{hg:joint-ratio-derivative},
		\[
		\frac{L_T^{\xi_0+w}}{L_T^{\xi_0}}
		=\E[R_T(w)\mid\mathscr X_T^c]
		=1+w^\top S_G^{\rm obs}(T)+O_{L^1}(|w|^2).
		\]
		Thus the log likelihood ratio is differentiable in probability at
		zero with gradient $S_G^{\rm obs}(T)=\E[S_G^{\rm full}(T)\mid\mathscr X_T^c]$.

		Omit $\xi$ at $\xi_0$. Starting from zero, define
		\[
		\dd W_t^X\coloneqq A_t^{-1/2}(\dd X_t-\bar B_t\dd t),\qquad
		\dd M_{gg'}^G(t)\coloneqq\dd N_{gg'}^G(t)
		-\mathbf1_{\{G_{t-}=g\}}\bar Q_{gg',t}\dd t .
		\]
		Under $\Prob$, in the position filtration $(\mathscr X_t^c)$,
		$W^X$ is a Brownian motion and the $M_{gg'}^G$ are martingales
		(Lemma~\ref{hg:group-filter}(c)).

		At $\xi_0$ put $\Phi_t\coloneqq(\partial_\xi\bar B_t^\xi)^\top A_t^{-1}$
		and $E_{gg',t}\coloneqq\nabla_\xi\log\bar Q_{gg',t}^\xi$ on $G_{t-}=g$,
		with $E_{gg',t}=0$ elsewhere. We take predictable versions of the
		predictor derivatives. By Proposition~\ref{hg:filter-derivatives}
		and the dominated convergence theorem, the predictable difference
		quotients converge in $L^2(\dd t\otimes\Prob)$ on bounded intervals,
		and likewise under $\Prob_\mu$. The active intensities are bounded
		away from zero, so the same holds for their logarithms.
		In \eqref{hg:continuous-ratio} the finite variation terms are
		$O_{L^1}(|w|^2)$ for fixed $T$. Differentiating the martingale terms
		at $\xi_0$ by the martingale isometry gives
		\begin{align*}
			S_G^{\rm obs}(T)&=\int_0^T\Phi_t A_t^{1/2}\dd W_t^X
			+\sum_{g\ne g'}\int_0^T E_{gg',t}\dd M_{gg'}^G(t),\\
			\langle S_G^{\rm obs}\rangle_T&=\int_0^T\Gamma_t\dd t,\qquad
			\Gamma_t\coloneqq\Phi_t A_t\Phi_t^\top+
			\sum_{g'\ne G_{t-}}\bar Q_{G_{t-}g',t}E_{G_{t-}g',t}E_{G_{t-}g',t}^\top .
		\end{align*}
		Let $\Gamma_t^\infty$ denote the bracket density on $X^\mu$ with
		$G_{t-}^\mu$, $A^{(G_{t-}^\mu)}(X_t^\mu)$ and the infinite-past
		predictors and their derivatives. By \eqref{eq:hidden-slow-information},
		$\E_\mu\Gamma_0^\infty=\mathcal J_X$.

		Take $T=T_n$ and set $w\coloneqq v_n/\sqrt T$. Under $\Prob$,
		the auxiliary estimates (Section~\ref{hg:slow-claims}) give
		\begin{gather}
			T^{-1}\langle S_G^{\rm obs}\rangle_T\xrightarrow{L^1}\mathcal J_X,
			\label{hg:bracket-limit}\\
			\begin{aligned}
				\log\frac{L_T^{\xi_0+w}}{L_T^{\xi_0}}
				&=w^\top S_G^{\rm obs}(T)-\tfrac12w^\top\langle S_G^{\rm obs}\rangle_Tw+o_\Prob(1),\\
				T^{-1/2}S_G^{\rm obs}(T)&\Rightarrow\mathcal N(0,\mathcal J_X).
			\end{aligned}\label{hg:continuous-lan}
		\end{gather}
		The same limits hold under $\Prob_\mu$ on $X^\mu_{[0,T]}$ when the
		candidates and the reference law of
		Proposition~\ref{prop:filter-likelihood} use initial distribution $\mu$
		and the filter is initialized at time zero.

		\emph{Step 2. Projection onto the sampled positions.}
		Apply Lemma~\ref{hg:projection-lemma} with $O=X$, $O^\star=X^\mu$,
		$S_t=S_G^{\rm obs}(t)$ and $q=4$. Condition~\ref{ass:hf-process}
		gives both the mixing and the total variation bounds.
		For the score increment on $[j,j+1]$, restart the filter at $j-\ell$
		from the uniform law on the observed covariance group. This gives the
		same window function $f_\ell$ on both records. Forgetting bounds the
		$L^4$ error by $Ce^{-c\ell}$, as required in \eqref{hg:window-forget}
		(Section~\ref{hg:slow-claims}). This gives
		\begin{equation}\label{hg:slow-score-projection}
			T^{-1/2}\|S_G^{\rm obs}(T)-\E[S_G^{\rm obs}(T)\mid\mathscr X_n]\|_{L^2}=o(1).
		\end{equation}

		\emph{Step 3. Transfer of the likelihood to the grid.}
		By the tower property and \eqref{eq:hidden-projected-scores},
		\[
		\mathsf S_{G,n}^X
		=T^{-1/2}\E[S_G^{\rm obs}(T)\mid\mathscr X_n]
		=T^{-1/2}\E[S_G^{\rm full}(T)\mid\mathscr X_n].
		\]
		By Steps~1 and~2, the continuous log likelihood ratio differs by
		$o_\Prob(1)$ from $v_n^\top\mathsf S_{G,n}^X-v_n^\top\mathcal J_Xv_n/2$,
		and $\mathsf S_{G,n}^X\Rightarrow\mathcal N(0,\mathcal J_X)$.
		The likelihood ratio has a positive limit of mean one, so Le Cam's
		first lemma gives mutual contiguity. Apply Lemma~\ref{hg:conditional-transfer}
		to the restrictions of $\Prob_{\xi_0}$ and $\Prob_{\xi_0+w}$
		to $\mathscr X_T^c$, with $\mathscr D_n=\mathscr X_n$ and $B_n$ the
		exponential of the tight $\mathscr X_n$-measurable term above.
		This gives
		\[
		\log L_n^X(0,v_n)=v_n^\top\mathsf S_{G,n}^X
		-\tfrac12 v_n^\top\mathcal J_Xv_n+o_\Prob(1).
		\]
	\end{proof}

	\subsection{Auxiliary claims for Proposition~\ref{prop:slow-experiment}}\label{hg:slow-claims}
	We prove \eqref{hg:bracket-limit}--\eqref{hg:slow-score-projection}
	with the notation of Step~1 of the proof of Proposition~\ref{prop:slow-experiment},
	$T=T_n$ and $w=v_n/\sqrt T$.

	\begin{proof}[Proof of (\ref{hg:bracket-limit}) and (\ref{hg:continuous-lan})]
		Write $\Gamma_t^{[a]}(x)$ for the bracket density
		computed on position record $x$ with a uniform restart at $a$. Since
		the active intensities are bounded below, Proposition~\ref{hg:filter-derivatives}
		and H\"older's inequality bound the bracket densities in $L^q$ for every
		$1\le q<\infty$. For $0\le a\le t$ they give
		\[
		\begin{aligned}
		\|\Gamma_t-\Gamma_t^{[a]}(X)\|_{L^1(\Prob)}
		&\le Ce^{-c(t-a)},\\
		\|\Gamma_t^{[a]}(X^\mu)-\Gamma_t^\infty\|_{L^1(\Prob_\mu)}
		&\le Ce^{-c(t-a)} .
		\end{aligned}
		\]
		As $\mu$ is the unique invariant law, the
		two-sided stationary record $Z^\mu$ is ergodic, and Birkhoff's ergodic theorem gives
		$T^{-1}\int_0^T\Gamma_t^\infty\dd t\to\mathcal J_X$ in $L^1(\Prob_\mu)$.
		For $a>0$, maximally couple $Z_a\sim\varpi P_a$ with $Z_a^\mu\sim\mu$ and
		let them move together after $a$ when they agree. For
		$D_a\coloneqq\{Z_{a+\cdot}\ne Z_{a+\cdot}^\mu\}$, \ref{ass:hf-process}
		gives under the coupling law $\Prob_{\rm cpl}$
		\begin{equation}\label{hg:future-coupling}
			\Prob_{\rm cpl}(D_a)\le\|\varpi P_a-\mu\|_{\rm TV}\le
			\varepsilon_a\coloneqq C_{\rm erg}\varpi(V_{\rm L})e^{-\kappa_{\rm erg}a}.
		\end{equation}
		Off $D_a$, $\Gamma_t^{[a]}(X)=\Gamma_t^{[a]}(X^\mu)$ for $t\ge a$.
		Taking $a=\lfloor\sqrt T\rfloor$, the restart bounds and the Cauchy--Schwarz
		inequality on $D_a$ give
		\[
		T^{-1}\Big\|\langle S_G^{\rm obs}\rangle_T-\int_0^T\Gamma_t^\infty\dd t\Big\|_{L^1(\Prob_{\rm cpl})}
		\lesssim(a+1)/T+\varepsilon_a^{1/2}\to0,
		\]
		hence \eqref{hg:bracket-limit}. With initial law $\mu$, the same
		limit follows by comparing the time-zero and infinite-past predictors on $X^\mu$.

		Use $V_t^\xi$ and $\varrho_{gg',t}^\xi$ from Appendix~\ref{hg:filter}.
		By Proposition~\ref{hg:filter-derivatives} with $j=1,2$ and the lower
		bound on the active intensities, Taylor's formula gives, uniformly in $t$,
		\[
		V_t^{\xi_0+w}=A_t^{1/2}\Phi_t^\top w+O_{L^4}(|w|^2),\qquad
		\log\varrho_{gg',t}^{\xi_0+w}=E_{gg',t}^\top w+O_{L^4}(|w|^2).
		\]
		Since $u=\log\varrho_{gg',t}^{\xi_0+w}$ is bounded,
		$u-e^u+1=-u^2/2+O(|u|^3)$.
		Substitution in \eqref{hg:continuous-ratio} and the martingale isometry give
		the expansion in (\ref{hg:continuous-lan}) with remainder
		$O_{L^2}(\sqrt T|w|^2)+O_{L^1}(T|w|^3)=O_{L^1}(T^{-1/2})$. For each $T$, the martingale
		$M_t^{(T)}\coloneqq T^{-1/2}S_G^{\rm obs}(t)$, $0\le t\le T$, has terminal
		bracket converging by (\ref{hg:bracket-limit}). Its jumps satisfy
		\[
		\begin{aligned}
		&\E\sum_{0<t\le T}|\Delta M_t^{(T)}|^2\mathbf1_{\{|\Delta M_t^{(T)}|>\epsilon\}}\\
		&\quad\le\epsilon^{-2}T^{-2}\,\E\sum_{g\ne g'}\int_0^T\mathbf1_{\{G_{t-}=g\}}
		\bar Q_{gg',t}|E_{gg',t}|^4\dd t\lesssim\epsilon^{-2}T^{-1}.
		\end{aligned}
		\]
		The martingale central limit theorem gives (\ref{hg:continuous-lan}).
		The moment and jump bounds also hold under $\Prob_\mu$ for the filter
		initialized at zero on $X^\mu$ by Proposition~\ref{hg:filter-derivatives}.
	\end{proof}

	\begin{proof}[Proof of (\ref{hg:slow-score-projection})]
		Apply Lemma~\ref{hg:projection-lemma} with $O=X$, $O^\star=X^\mu$,
		$S_t=S_G^{\rm obs}(t)$ and $q=4$, so $\mathscr D_n=\mathscr X_n$.
		The Markov property of $Z^\mu$ and \ref{ass:hf-process} give
		\[
		\alpha_\star(a)\le\int\|P_a(z,\cdot)-\mu\|_{\rm TV}\,\mu(\dd z)
		\le C\mu(V_{\rm L})e^{-\kappa_{\rm erg}a}.
		\]
		The bound for the two future laws follows from \eqref{hg:future-coupling}.

		On either record write $\bar B_t^h,\bar Q_{gg',t}^h,\Phi_t^h,E_{gg',t}^h$
		for the coefficients of Step~1 of the proof of Proposition~\ref{prop:slow-experiment}
		with the indicated predictor $h$ at $\xi_0$.
		Use $h=\mathrm{fin}$ for the prescribed start on $X$, $h=\infty$
		for the infinite past on $X^\mu$, and $h=[a]$ for a uniform restart
		at $a$ on either record. Suppressing the superscript $\mu$ on the
		stationary record, write the corresponding increment as
		\[
		\begin{aligned}
			U_j^h&\coloneqq\int_j^{j+1}\Phi_t^h(\dd X_t-\bar B_t^h\dd t)\\
			&\quad+\sum_{g\ne g'}\int_j^{j+1}E_{gg',t}^h
			\bigl(\dd N_{gg'}^G(t)-\mathbf1_{\{G_{t-}=g\}}\bar Q_{gg',t}^h\dd t\bigr).
		\end{aligned}
		\]
		Here $\dd N_{gg'}^G$ counts group changes on the interval of integration.
		Then $U_j=U_j^{\mathrm{fin}}$. Take $U_j^\star\coloneqq U_j^\infty$.
		The infinite-past predictors and their derivatives are limits of
		shifted restarts by Proposition~\ref{hg:filter-derivatives}, so these
		increments are jointly stationary with $X^\mu$. At $\xi_0$ the
		infinite-past probabilities are the conditional regime probabilities
		given the stationary position history by Proposition~\ref{hg:stationary-filter}. Hence the two integrators for $h=\infty$ are the martingale
		parts in that history, just as for $h=\mathrm{fin}$ in
		Lemma~\ref{hg:group-filter}(c).

		For $a=j-\ell$, $U_j^{[a]}$ depends only on the position window
		$[a,j+1]$. Indeed, quadratic variation on this window determines
		the group path almost surely, and the initial law of the restarted
		filter is uniform on $\mathcal P_{G_a}$. On the canonical window
		space take a mixture assigning positive weight to every window law
		for both records. Approximate the stochastic integrals by Borel sums
		with predictable integrands. A subsequence converging almost surely
		under the mixture converges under every window law, giving a common
		Borel function $f_\ell$.

		To check (\ref{hg:window-forget}), take $h=\mathrm{fin}$ or $\infty$
		on the corresponding record. Rewrite $U_j^{[a]}-U_j^h$ using the
		true martingale parts for $h$. The martingale integrands are the
		differences $\Phi_t^{[a]}-\Phi_t^h$ and $E_{gg',t}^{[a]}-E_{gg',t}^h$.
		The remaining term is the integral over $[j,j+1]$ of
		\[
		\Phi_t^{[a]}(\bar B_t^h-\bar B_t^{[a]})
		+\sum_{g\ne g'}\mathbf1_{\{G_{t-}=g\}}E_{gg',t}^{[a]}
		(\bar Q_{gg',t}^h-\bar Q_{gg',t}^{[a]}).
		\]
		The covariance and its inverse are bounded, and the active rates
		are bounded above and away from zero. Proposition~\ref{hg:filter-derivatives}
		and H\"older's inequality give uniform $L^8$ bounds for $\Phi,E$.
		For $t\in[j,j+1]$ they bound the $L^8$ norms of the differences of
		these integrands and of the predicted drifts and rates by $Ce^{-c\ell}$.
		H\"older's inequality
		bounds the displayed integral in $L^4$ by $Ce^{-c\ell}$.
		The Burkholder--Davis--Gundy and Burkholder--Rosenthal inequalities
		give the same bound for the martingale terms. Applied to the original
		integrands on intervals of length at most one, they also give uniform
		fourth moments. The stationary increments are centered since they are
		increments of square-integrable martingales.
		This verifies (\ref{hg:window-forget}) and all the moment conditions
		of Lemma~\ref{hg:projection-lemma}, proving (\ref{hg:slow-score-projection}).
	\end{proof}

	\subsection{Recovery of the diffusion score}\label{hg:fast-tools}

	\begin{lemma}[Projection of the diffusion score]\label{hg:score-projection}
		Assume \ref{ass:well-posedness}, \textup{\ref{ass:joint-lan}}, \textup{\ref{ass:hidden-covariance-groups}} and
		\eqref{eq:comparison-sampling}. For $p_c>0$,
		\[
		\big\|\mathsf S_{C,n}-\E[\mathsf S_{C,n}\mid\mathscr X_n]\big\|_{L^2(\Prob)}\to0 .
		\]
		The assertion holds for each fixed initial law satisfying the moment
		bounds of \textup{\ref{ass:joint-lan}}. When $N_{\rm v}=1$ the scores coincide on every grid.
	\end{lemma}
	\begin{proof}
		Fix a coordinate $a$ and put $Y_r\coloneqq\Delta_rX/\sqrt{\Delta_n}$.
		For $i=j_g$ define
		\[
		\phi_g(x,y)\coloneqq\tfrac12\{y^\top A_i^{-1}(\partial_{\eta_a}A_i)A_i^{-1}y
		-\operatorname{tr}(A_i^{-1}\partial_{\eta_a}A_i)\},
		\]
		with coefficients evaluated at $x$.
		By \textup{\ref{ass:hidden-covariance-groups}}, this expression is the same for all $i\in\mathcal P_g$, so
		\eqref{eq:joint-grid-fast-score} is
		\[
		(\mathsf S_{C,n})_a=n^{-1/2}\sum_{r<n}\phi_{G_{t_r}}(X_{t_r},Y_r).
		\]
		For $N_{\rm v}=1$ this sum is $\mathscr X_n$-measurable. For $N_{\rm v}>1$
		we approximate each block of $k$ summands by a function of the positions
		in the block.
		Fix a block length $k$, put $m\coloneqq\lfloor n/k\rfloor$ and
		$\E_b[\cdot]\coloneqq\E[\cdot\mid\mathscr F_{t_{bk}}]$. For $b<m$ set
		\[
		U_b\coloneqq k^{-1/2}\sum_{r=bk}^{bk+k-1}\phi_{G_{t_r}}(X_{t_r},Y_r),\qquad
		F_b\coloneqq f_k(X_{t_{bk}},Y_{bk},\ldots,Y_{bk+k-1}),
		\]
		with $f_k$ constructed below, and write $D_b\coloneqq U_b-F_b$ and
		$H_{n,k}\coloneqq\sqrt{k/n}\sum_{b<m}F_b$, which is $\mathscr X_n$-measurable. Then
		\begin{equation}\label{hg:block-decomposition}
			\begin{aligned}
				(\mathsf S_{C,n})_a-H_{n,k}
				&=\sqrt{k/n}\sum_{b<m}(D_b-\E_bD_b)+\sqrt{k/n}\sum_{b<m}\E_bD_b\\
				&\quad+n^{-1/2}\sum_{mk\le r<n}\phi_{G_{t_r}}(X_{t_r},Y_r).
			\end{aligned}
		\end{equation}
		The first sum is controlled by $\sup_b\|D_b\|_{L^2}$ and the second by the
		block means, which must be $O(\Delta_n)$. For the latter, $f_k$ is
		centered under the frozen Gaussian law of every group.

		\emph{Centering under the frozen Gaussian laws.}
		For $P_{g,x}^k\coloneqq\mathcal N_d(0,A^{(g)}(x))^{\otimes k}$ and
		$y=(y_1,\ldots,y_k)$, put
		\[
		c_k(y)\coloneqq k^{-1}\sum_{r=1}^k y_ry_r^\top,\qquad
		\bar\phi_{g,k}(x,y)\coloneqq k^{-1/2}\sum_{r=1}^k\phi_g(x,y_r).
		\]
		Choose $0\le\mathsf w_l(x,y)\le1$ as a smooth function of
		$\|c_k(y)-A^{(l)}(x)\|_{\rm F}^2$, equal to one where
		$\|c_k(y)-A^{(l)}(x)\|_{\rm F}\le\delta_A/5$ and zero where
		$\|c_k(y)-A^{(l)}(x)\|_{\rm F}\ge\delta_A/3$.
		The supports are disjoint by \textup{\ref{ass:hidden-covariance-groups}}. The Gaussian quadratic-form
		formula and Chernoff's inequality applied to each entry of $c_k$ give
		\[
		p_{g,k}(x)\coloneqq P_{g,x}^k\{\|c_k-A^{(g)}(x)\|_{\rm F}>\delta_A/5\}
		\le Ce^{-ck}
		\]
		uniformly in $x,g$, since $A^{(g)}(x)\preceq a^*I_d$.
		Gaussian moments and independence give $P_{g,x}^k\bar\phi_{g,k}=0$ and
		$\sup_{x,g,k}\|\bar\phi_{g,k}\|_{L^4(P_{g,x}^k)}<\infty$.
		On $\{\mathsf w_l>0\}$, $\sum_r|y_r|^2=k\operatorname{tr}(c_k)\le Ck$.
		Hence $\widetilde\phi_k\coloneqq\sum_l \mathsf w_l\bar\phi_{l,k}$ satisfies $|\widetilde\phi_k|\le C\sqrt k$
		and agrees with $\bar\phi_{g,k}$ on $\{\|c_k-A^{(g)}\|_{\rm F}\le\delta_A/5\}$. Thus
		\[
		\|\widetilde\phi_k-\bar\phi_{g,k}\|_{L^2(P_{g,x}^k)}
		\le C\big(\sqrt{k}\,p_{g,k}(x)^{1/2}+p_{g,k}(x)^{1/4}\big).
		\]
		Set $\mathsf M_{gl}(x)\coloneqq P_{g,x}^k\mathsf w_l$ and $\mathsf d_g(x)\coloneqq P_{g,x}^k\widetilde\phi_k$.
		Since $|\mathsf M_{gl}(x)-\mathbf1_{\{g=l\}}|\le p_{g,k}(x)$ and
		$|\mathsf d_g(x)|\le\|\widetilde\phi_k-\bar\phi_{g,k}\|_{L^2(P_{g,x}^k)}$, for all sufficiently large $k$
		the vector $\mathsf e(x)\coloneqq \mathsf M(x)^{-1}\mathsf d(x)$ satisfies $\sup_x|\mathsf e(x)|\to0$.
		For $f_k(x,y)\coloneqq \widetilde\phi_k(x,y)-\sum_l \mathsf w_l(x,y)\mathsf e_l(x)$ this gives
		\begin{equation}\label{hg:frozen-score-proxy}
			P_{g,x}^kf_k=\mathsf d_g-(\mathsf M\mathsf e)_g=0,\qquad
			\varepsilon_k\coloneqq\sup_{x,g}\|f_k-\bar\phi_{g,k}\|_{L^2(P_{g,x}^k)}\to0 .
		\end{equation}
		Gaussian integration gives measurability in $x$. By the support of
		the weights $\mathsf w_l$ and the quadratic form of $\phi_l$, $f_k(x,-y)=f_k(x,y)$ and
		$\sup_x\|f_k(x,\cdot)\|_{C^2}\le C_k$.

		\emph{Transfer to a block of the switching diffusion.}
		Fix such a $k$. Write $\Prob_{x,i},\E_{x,i}$ for probability and expectation
		at $\theta_0$ starting from $(x,i)$ and $w_{\rm pol}(x)$ for a polynomial
		bound $C(1+|x|)^r$, where $C,r$ can change from line to line.
		Two applications of Dynkin's formula to $y\mapsto(y_u-x_u)(y_v-x_v)$,
		$1\le u,v\le d$, at $x=X_{t_r}$, with the moment bounds in
		\textup{\ref{ass:joint-lan}}, give
		\[
		\E[Y_rY_r^\top\mid\mathscr F_{t_r}]
		=A^{(G_{t_r})}(X_{t_r})+O(\Delta_n\,w_{\rm pol}(X_{t_r})).
		\]
		The coefficients of $\phi_g$ are bounded by \textup{\ref{ass:joint-lan}}. Conditioning each
		summand and using the finite-time moment bound gives
		$|\E_{x,i}U_0|\le C_k\Delta_n\,w_{\rm pol}(x)$.

		For $i\in\mathcal P_g$, couple the process started at $(x,i)$ to the diffusion
		$X^i$ in regime $i$ up to the first switch $\tau$. Take expectations
		and $L^q$ norms for this block under the coupling from $(x,i)$.
		Put $V_u\coloneqq(X^i_{u\Delta_n}-x)/\sqrt{\Delta_n}$. With the symmetric
		square root $\widetilde\sigma_i\coloneqq A_i^{1/2}$,
		Brownian scaling gives, for a standard Brownian motion $W$,
		\[
		\dd V_u=\sqrt{\Delta_n}\,b_i(x+\sqrt{\Delta_n}\,V_u)\dd u+
		\widetilde\sigma_i(x+\sqrt{\Delta_n}\,V_u)\dd W_u,\qquad V_0=0,\quad 0\le u\le k.
		\]
		The freezing estimate \eqref{eq:grid-V} in the proof of Lemma~\ref{lem:grid-density},
		applied up to $k\Delta_n$ with the Burkholder--Davis--Gundy inequality, gives for $q\ge2$
		$\|\sup_{u\le k}|V_u|\|_{L^q}\le C_{k,q}w_{\rm pol}(x)$ and
		$\|\sup_{u\le k}|V_u-\widetilde\sigma_i(x)W_u|\|_{L^q}\le C_{k,q}\sqrt{\Delta_n}\,w_{\rm pol}(x)$.
		Taylor's formula for $\widetilde\sigma_i$, with bounded first and second derivatives, then gives
		\[
		\begin{aligned}
			\mathcal J_u&\coloneqq u b_i(x)+\int_0^u D\widetilde\sigma_i(x)[\widetilde\sigma_i(x)W_v]\dd W_v,\\
			\Big\|\sup_{u\le k}|V_u-\widetilde\sigma_i(x)W_u-\sqrt{\Delta_n}\,\mathcal J_u|\Big\|_{L^q}
			&\le C_{k,q}\Delta_n\,w_{\rm pol}(x).
		\end{aligned}
		\]
		The remainder in the drift is bounded by $C\Delta_n|V_u|$ and
		the remainder in the diffusion coefficient by $C\Delta_n|V_u|^2+C\sqrt{\Delta_n}\,|V_u-\widetilde\sigma_i(x)W_u|$.

		Let $Y^i,Y^\circ,\mathcal J^\circ$ be the vectors of unit-time increments of
		$V,\widetilde\sigma_i(x)W,\mathcal J$, respectively. Since $\mathcal J$ is even in $W$,
		$(Y^\circ,\mathcal J^\circ)\stackrel{d}{=}(-Y^\circ,\mathcal J^\circ)$ with
		$Y^\circ\sim P_{g,x}^k$. Since $\nabla_y f_k(x,\cdot)$ is odd and
		$\Prob_{x,i}(\tau\le k\Delta_n)\le Ck\Delta_n$, Taylor's formula and
		\eqref{hg:frozen-score-proxy} give
		\[
		\begin{aligned}
			\E f_k(x,Y^i)
			&=P_{g,x}^kf_k+\sqrt{\Delta_n}\,\E[\nabla_y f_k(x,Y^\circ)^\top\mathcal J^\circ]
			+O_k(\Delta_n\,w_{\rm pol}(x))\\
			&=O_k(\Delta_n\,w_{\rm pol}(x)),\\
			|\E_{x,i}F_0-\E f_k(x,Y^i)|
			&\le 2\|f_k\|_\infty\Prob_{x,i}(\tau\le k\Delta_n)\le C_k\Delta_n .
		\end{aligned}
		\]
		Together with the bound for $U_0$, this proves
		\begin{equation}\label{hg:block-score-means}
			|\E_{x,i}U_0|+|\E_{x,i}F_0|\le C_k\Delta_n\,w_{\rm pol}(x).
		\end{equation}

		For the $L^2$ approximation put
		$D^\circ\coloneqq \bar\phi_{g,k}(x,Y^\circ)-f_k(x,Y^\circ)$.
		On $\{\tau>k\Delta_n\}$ the increments agree with $Y^i$. The preceding $L^q$ bounds,
		the Lipschitz coefficients of $\phi_g$ and $\|f_k(x,\cdot)\|_{C^1}\le C_k$ give
		\[
		\|\mathbf1_{\{\tau>k\Delta_n\}}(D_0-D^\circ)\|_{L^2}\le C_k\sqrt{\Delta_n}\,w_{\rm pol}(x).
		\]
		On the switch event, H\"older's inequality and the bounded eighth moments
		of the normalized increments up to a polynomial weight give
		$\|\mathbf1_{\{\tau\le k\Delta_n\}}(D_0-D^\circ)\|_{L^2}
		\le(Ck\Delta_n)^{1/4}\|D_0-D^\circ\|_{L^4}\le C_k\Delta_n^{1/4}w_{\rm pol}(x)$.
		Since $Y^\circ\sim P_{g,x}^k$, $\|D^\circ\|_{L^2}\le\varepsilon_k$.
		Restarting at $Z_{t_{bk}}$ and averaging under $\Prob$ using the uniform
		moments in \textup{\ref{ass:joint-lan}} gives
		\begin{equation}\label{hg:block-score-approx}
			\limsup_{n\to\infty}\sup_{b<m}\|U_b-F_b\|_{L^2}\le\varepsilon_k .
		\end{equation}

		\emph{Projection onto the position grid.}
		We bound the three terms in \eqref{hg:block-decomposition}.
		Orthogonality and \eqref{hg:block-score-means} give
		\[
		\begin{aligned}
			\Big\|\sqrt{k/n}\sum_{b<m}(D_b-\E_bD_b)\Big\|_{L^2}^2
			&=\frac{k}{n}\sum_{b<m}\|D_b-\E_bD_b\|_{L^2}^2
			\le\sup_{b<m}\|D_b\|_{L^2}^2,\\
			\sqrt{k/n}\sum_{b<m}\|\E_bD_b\|_{L^2}&\le C_k\sqrt n\,\Delta_n\to0 .
		\end{aligned}
		\]
		The remaining $n-mk<k$ score terms contribute at most $Ck/\sqrt n$
		in $L^2$. The projection
		inequality and \eqref{hg:block-score-approx} yield, for each fixed sufficiently large $k$,
		\[
		\limsup_{n\to\infty}\|(\mathsf S_{C,n})_a-
		\E[(\mathsf S_{C,n})_a\mid\mathscr X_n]\|_{L^2}
		\le\limsup_{n\to\infty}\|(\mathsf S_{C,n})_a-H_{n,k}\|_{L^2}\le\varepsilon_k .
		\]
		By \eqref{hg:frozen-score-proxy}, $\varepsilon_k\to0$ as $k\to\infty$.
	\end{proof}

	\subsection{Proof of Theorem~\ref{thm:hidden-grid-lan}}\label{hg:fast-section}
	\begin{proof}
		\emph{Step 1. The diffusion likelihood ratio.}
		Fix deterministic $(u_n,v_n)\to(u,v)$ and put $P_n\coloneqq\Prob_{n,0,v_n}^Z$,
		$Q_n\coloneqq\Prob_{n,u_n,v_n}^Z$. By Lemma~\ref{lem:grid-tv}(ii),
		these laws are equivalent for sufficiently large $n$.
		Under the null $\Prob_{n,0,0}^Z$,
		Theorem~\ref{thm:joint-lan-bound} and its block-diagonal information give
		\[
		\log\frac{\dd Q_n}{\dd P_n}
		=\log L_n^Z(u_n,v_n)-\log L_n^Z(0,v_n)
		=u_n^\top\mathsf S_{C,n}-\tfrac12u_n^\top\mathcal I_Cu_n+o_{\Prob}(1).
		\]
		By Lemma~\ref{hg:score-projection} and \eqref{eq:hidden-projected-scores},
		$u_n^\top(\mathsf S_{C,n}-\mathsf S_{C,n}^X)=o_\Prob(1)$.
		Le Cam's first lemma gives mutual
		contiguity of $P_n,Q_n$ and the null, so the remainder is also $o_{P_n}(1)$.
		Put $B_n\coloneqq\exp\{u_n^\top\mathsf S_{C,n}^X-u_n^\top\mathcal I_Cu_n/2\}$.
		Since $\log B_n=O_{P_n}(1)$, Lemma~\ref{hg:conditional-transfer} with
		$\mathscr D_n=\mathscr X_n$, followed by contiguity back to the null, gives
		\[
		\log\frac{L_n^X(u_n,v_n)}{L_n^X(0,v_n)}
		=\log\E_{P_n}\!\left[\frac{\dd Q_n}{\dd P_n}\,\middle|\,\mathscr X_n\right]
		=u_n^\top\mathsf S_{C,n}^X-\tfrac12u_n^\top\mathcal I_Cu_n+o_{\Prob}(1).
		\]
		When $p_c=0$ this log ratio is zero.

		\emph{Step 2. The drift and switching likelihood ratio.}
		At fixed $\eta_0$, Proposition~\ref{prop:slow-experiment},
		proved in Section~\ref{hg:grid-slow}, requires only $\Delta_n\to0$
		and $T_n\to\infty$ for the sampling scheme. Under the null it gives
		\begin{equation}\label{hg:slow-expansion}
			\log L_n^X(0,v_n)=v_n^\top\mathsf S_{G,n}^X-\tfrac12 v_n^\top\mathcal J_Xv_n
			+o_{\Prob}(1),\qquad \mathsf S_{G,n}^X\Rightarrow\mathcal N(0,\mathcal J_X).
		\end{equation}

		\emph{Step 3. Joint limit.}
		Adding the log ratios from Steps~1 and~2 gives the expansion in
		\eqref{eq:hidden-grid-lan}, and contiguity of the position marginals gives
		uniform integrability of $L_n^X(u,v)$ under the null by Le Cam's first lemma.
		The diffusion score is tight by Theorem~\ref{thm:joint-lan-bound} and
		Lemma~\ref{hg:score-projection}, and the slow score is tight by
		\eqref{hg:slow-expansion}. For any subsequential limit $(F,H)$ of the
		projected score pair, passing to the
		limit in $\E L_n^X(u,v)=1$ yields the Gaussian moment generating function
		\[
		\E e^{u^\top F+v^\top H}
		=\exp\{(u^\top\mathcal I_Cu+v^\top\mathcal J_Xv)/2\},\qquad\text{for all }u,v .
		\]

		This identifies every subsequential limit as $\mathcal N_p(0,\mathcal I_X)$.

		\emph{Step 4. Information with hidden regimes.}
		Conditional Jensen's inequality and the martingale isometry give, for each $v$,
		\[
		\E|v^\top\mathsf S_{G,n}^X|^2
		\le T_n^{-1}\E|v^\top S_G^{\rm full}(T_n)|^2
		=T_n^{-1}\int_0^{T_n}\E[v^\top J_G(Z_t)v]\dd t
		\to v^\top\mathcal I_Gv .
		\]
		Here $J_G$ is the integrand in \eqref{eq:joint-grid-information},
		with the sum over $j\ne i$ included. The limit follows from
		Lemma~\ref{lem:slow-score-moments}(ii).
		By Step~2 and lower semicontinuity of second moments,
		$v^\top\mathcal J_Xv\le\liminf_n\E|v^\top\mathsf S_{G,n}^X|^2$.
		Thus $\mathcal J_X\preceq\mathcal I_G$. For singleton groups the stationary position
		path identifies the regime, so $\Pi_{t-,i}^{\xi,\infty}=\mathbf1_{\{\Lambda_{t-}^\mu=i\}}$
		for every candidate $\xi$. On $\{\Lambda_{t-}^\mu=i\}$ the predictor derivatives
		are $\partial_\xi b_i^\xi(X_t^\mu)$ and $\partial_\xi q_{ij}^\xi(X_t^\mu)$ for the
		group $\{j\}\ne\{i\}$. Substitution in \eqref{eq:hidden-slow-information}
		gives $\mathcal J_X=\mathcal I_G$.
	\end{proof}

	\paragraph*{Missing information}
	We prove the limit in Remark~\ref{rem:missing-information}. By
	\eqref{eq:hidden-projected-scores}, $\mathsf S_n^X=\E[\mathsf S_n^Z\mid\mathscr X_n]$, so
	\[
	\E[\Cov(\mathsf S_n^Z\mid\mathscr X_n)]
	=\E[\mathsf S_n^Z(\mathsf S_n^Z)^\top]-\E[\mathsf S_n^X(\mathsf S_n^X)^\top].
	\]
	In the diffusion
	block the difference equals
	$\E[(\mathsf S_{C,n}-\mathsf S_{C,n}^X)(\mathsf S_{C,n}-\mathsf S_{C,n}^X)^\top]\to0$ by
	Lemma~\ref{hg:score-projection}. In the cross block,
	$\E[\mathsf S_{C,n}^X(\mathsf S_{G,n}^Z-\mathsf S_{G,n}^X)^\top]=0$ because
	$\mathsf S_{C,n}^X$ is $\mathscr X_n$-measurable, so the difference equals
	$\E[(\mathsf S_{C,n}-\mathsf S_{C,n}^X)(\mathsf S_{G,n}^Z)^\top]$. It tends to zero
	by Lemma~\ref{hg:score-projection}, the Cauchy--Schwarz inequality and the
	moment bound in Lemma~\ref{lem:slow-score-moments}(i). In the drift and
	switching block Lemma~\ref{lem:slow-score-moments}(ii)--(iii) gives the
	limit $\mathcal I_G-\mathcal J_X$.

\appendix
	\section{Proof of Theorem~\ref{thm:joint-lan-bound}}\label{app:joint-lan-bounds}
	The data are the pairs $(X_{t_k},\Lambda_{t_k})_{k=0}^n$. Between observations,
	switch times are unobserved and switching rates depend on the position path.
	At the true parameter and its local alternatives, we approximate the sampled
	law in total variation by the law of the chain with transition density
	\eqref{eq:grid-auxiliary-kernels}. Its normalized score at $\theta_0$ agrees
	up to $o_{\Prob}(1)$ with (\ref{eq:joint-grid-fast-score})--(\ref{eq:joint-grid-slow-score})
	evaluated on the chain. Contiguity and total variation transfer its LAN
	expansion to the observed pairs.

	\subsection{Auxiliary chains and total variation}\label{app:auxiliary-chains}
	Take $\theta$ in a compact convex neighborhood $\mathcal N_\theta$ of $\theta_0$
	inside the ball in \textup{\ref{ass:joint-lan}}, and denote its physical
	coordinates by $(\alpha,\beta,\gamma)$.
		For $i\in\mathcal S$, let $p_i^\theta(t,x,\cdot)$ be the
		Lebesgue density at time $t>0$ of the diffusion with regime fixed at $i$,
		\[
		\dd X_t^{\theta,i}=b_i(X_t^{\theta,i};\alpha)\dd t+
		\sigma_i(X_t^{\theta,i};\beta)\dd B_t,\qquad X_0^{\theta,i}=x .
		\]
		To treat the unobserved switch times, first freeze the rates at the
		beginning of each observation interval. Let $Z^{\theta,\mathrm f}
		\coloneqq(X^{\theta,\mathrm f},\Lambda^{\theta,\mathrm f})$ start from
		$\varpi$. On $t_k<t\le t_{k+1}$ its dynamics and the intensity
		$\lambda_{ij}^{\theta,\mathrm f}(t)$ of a transition $i\to j$ are
		\[
		\begin{aligned}
			\dd X_t^{\theta,\mathrm f}
			&=b_{\Lambda_{t-}^{\theta,\mathrm f}}(X_t^{\theta,\mathrm f};\alpha)\dd t
			+\sigma_{\Lambda_{t-}^{\theta,\mathrm f}}(X_t^{\theta,\mathrm f};\beta)\dd B_t,\\
			\lambda_{ij}^{\theta,\mathrm f}(t)
			&\coloneqq \mathbf1_{\{\Lambda_{t-}^{\theta,\mathrm f}=i\}}
			q_{ij}(X_{t_k}^{\theta,\mathrm f};\gamma),\qquad j\ne i .
		\end{aligned}
		\]
		Given $Z_{t_k}^{\theta,\mathrm f}=(x,i)$, the regime evolves with
		generator $Q(x;\gamma)$ independently of
		the Brownian increments on $(t_k,t_{k+1}]$.
		For $i\ne j$ and $0<s<\Delta_n$, prescribe a single switch from $i$ to $j$
		at elapsed time $s$. Starting from $x$, the density $p_{ij,s}^\theta(\Delta_n,x,y)$
		of the final position $y$ and its uniform average over $s$ are
		\[
		\begin{aligned}
			p_{ij,s}^\theta(\Delta_n,x,y)
			&\coloneqq\int_{\R^d} p_i^\theta(s,x,z)p_j^\theta(\Delta_n-s,z,y)\dd z,\\
			\bar p_{ij}^\theta(\Delta_n,x,y)
			&\coloneqq\Delta_n^{-1}\int_0^{\Delta_n}p_{ij,s}^\theta(\Delta_n,x,y)\dd s .
		\end{aligned}
		\]
		Define the transition density with respect to Lebesgue measure in $y$
		and counting measure in $j$ by
		\begin{equation}\label{eq:grid-auxiliary-kernels}
			\widetilde k_\theta^{\Delta_n}(x,i;y,j)\coloneqq
			\begin{cases}
				(1+\Delta_n q_{ii}(x;\gamma))p_i^\theta(\Delta_n,x,y),& j=i,\\
				\Delta_n q_{ij}(x;\gamma)\bar p_{ij}^{\theta_0}(\Delta_n,x,y),&j\ne i .
			\end{cases}
		\end{equation}
		Define $k_\theta^{\Delta_n}$ by the same formula with $\bar p_{ij}^{\theta}$
		in the second line. For each starting state $(x,i)$, integrating over $y$
		and summing over $j$ gives total mass
		$1+\Delta_n q_{ii}(x;\gamma)+\Delta_n\sum_{j\ne i}q_{ij}(x;\gamma)=1$
		for each density. By \textup{\ref{ass:joint-lan}}, the weights are positive for all
		sufficiently large $n$.

		On path space, write $\mathsf Z_t\coloneqq(U_t,I_t)$ for the position and
		regime at time $t\in[0,T_n]$. On the grid space $(\R^d\times\mathcal S)^{n+1}$,
		write $\mathsf Z_{t_k}=(U_{t_k},I_{t_k})$ for the coordinate at $t_k$.
		We also use $\Prob_\theta$ for the law of $Z^\theta$ on path space.
		All six laws below have initial distribution $\varpi$.
		\begin{itemize}[nosep]
			\item Under $\mathbb P_\theta$, $\mathsf Z$ has the law of the switching
			diffusion $Z^\theta$. For $i\ne j$, the $i\to j$ intensity at $s$ is
			$\mathbf1_{\{I_{s-}=i\}}a_{ij}(s)$, with $a_{ij}(s)\coloneqq q_{ij}(U_s;\gamma)$.
			\item Under $\mathbb P_\theta^{\mathrm f}$, $\mathsf Z$ has the law of
			$Z^{\theta,\mathrm f}$. The drift and diffusion coefficients of $U$ are the
			same as under $\mathbb P_\theta$. On $t_k<s\le t_{k+1}$, the $i\to j$ intensity is
			$\mathbf1_{\{I_{s-}=i\}}a_{ij}^{\mathrm f}(s)$, with
			$a_{ij}^{\mathrm f}(s)\coloneqq q_{ij}(U_{t_k};\gamma)$.
			\item Under $\Prob_\theta^{Z,n}$, $(\mathsf Z_{t_k})_{k=0}^n$ has the joint
			law of the sampled switching diffusion $(Z^\theta_{t_k})_{k=0}^n$.
			\item Under $\Prob_\theta^{\mathrm f,n}$, $(\mathsf Z_{t_k})_{k=0}^n$ has the
			joint law of the sampled frozen-rate process $(Z^{\theta,\mathrm f}_{t_k})_{k=0}^n$.
			\item Under $\Prob_\theta^{k,n}$, $(\mathsf Z_{t_k})_{k=0}^n$ is the
			auxiliary Markov chain with transition density $k_\theta^{\Delta_n}$.
			\item Under $\Prob_\theta^{\widetilde k,n}$, $(\mathsf Z_{t_k})_{k=0}^n$ is the
			auxiliary Markov chain with transition density $\widetilde k_\theta^{\Delta_n}$
			in \eqref{eq:grid-auxiliary-kernels}.
		\end{itemize}

	\begin{lemma}[Total variation approximation of the joint grid law]\label{lem:grid-tv}
		Assume \ref{ass:well-posedness}--\ref{ass:hf-process}, \textup{\ref{ass:joint-lan}}
		and \eqref{eq:comparison-sampling}.

		\textup{(i)} Uniformly in $\theta\in\mathcal N_\theta$,
		\begin{equation}\label{eq:grid-frozen-tv}
			\begin{aligned}
				\|\Prob_\theta^{Z,n}-\Prob_\theta^{k,n}\|_{\rm TV}
				&\le\|\Prob_\theta^{Z,n}-\Prob_\theta^{\mathrm f,n}\|_{\rm TV}
				+\|\Prob_\theta^{\mathrm f,n}-\Prob_\theta^{k,n}\|_{\rm TV}\\
				&\lesssim\sqrt n\,\Delta_n+n\Delta_n^2=o(1).
			\end{aligned}
		\end{equation}
		Write $\E_\theta^{\varpi'}$ for expectation at parameter $\theta$
		with initial law $\varpi'$. The same bound holds with $\varpi$
		replaced by $\varpi'$ if
		\[
		\sup_{\theta\in\mathcal N_\theta}\sup_{t\ge0}\E_\theta^{\varpi'}|X_t^\theta|^2<\infty.
		\]

		\textup{(ii)} For every $\theta\in\mathcal N_\theta$ and all sufficiently
		large $n$, the laws $\Prob_\theta^{Z,n}$, $\Prob_\theta^{\mathrm f,n}$,
		$\Prob_\theta^{k,n}$ and $\Prob_\theta^{\widetilde k,n}$ are equivalent.

		\textup{(iii)} For every deterministic sequence $u_n\to u\in\R^p$,
		\begin{equation}\label{eq:grid-local-tv}
			\max_{\theta\in\{\theta_0,\theta_{n,u_n}\}}
			\|\Prob_\theta^{Z,n}-\Prob_\theta^{\widetilde k,n}\|_{\rm TV}=o(1).
		\end{equation}
	\end{lemma}
	\begin{proof}
		Appendix~\ref{app:grid-frozen-tv} proves \textup{(i)} from the zero- and
		one-switch contributions.

		\textup{(ii)} To form the likelihood ratios, observe that $p_i^\theta(t,x,y)>0$
		for $t>0$ by uniform ellipticity and the regularity in \textup{\ref{ass:joint-lan}}.
		Under $\mathbb P_\theta^{\mathrm f}$, conditional
		on the regimes and switch times in one interval, successive composition
		of these kernels gives a density in $y$. Paths with no switch or one
		switch give strict positivity for each terminal regime $j$.
		By the equivalence of the two path laws in the proof of \textup{(i)},
		with $\#_{\mathcal S}$ denoting
		counting measure on $\mathcal S$, it follows that
		\[
		\Prob_\theta^{Z,n}\sim\Prob_\theta^{\mathrm f,n}
		\sim\varpi\otimes(\mathrm{Leb}_d\otimes\#_{\mathcal S})^{\otimes n}
		\sim\Prob_\theta^{k,n}\sim\Prob_\theta^{\widetilde k,n}.
		\]

		\textup{(iii)} To compare $k_\theta^{\Delta_n}$ with $\widetilde k_\theta^{\Delta_n}$,
		fix $\theta\in\{\theta_0,\theta_{n,u_n}\}$. For laws $P,Q$ with densities
		$f,g$ relative to a common measure $\nu$, write
		$H^2(P,Q)\coloneqq\int(\sqrt f-\sqrt g)^2\dd\nu$, also denoted by $H^2(f,g)$.
		Write $w_{\rm pol}(x)\coloneqq C(1+|x|)^m$ for a polynomial bound, with
		$C,m$ chosen sufficiently large for the estimates in use. By
		\eqref{eq:grid-density-hellinger}, for $0<t\le\Delta_n$,
		\[
		H^2\bigl(p_i^\theta(t,x,\cdot),p_i^{\theta_0}(t,x,\cdot)\bigr)
		\lesssim w_{\rm pol}(x)(n^{-1}+t/T_n).
		\]
		For $0<s<\Delta_n$, integrating out the intermediate value $z$ and
		expanding the squared Hellinger distance between the two joint
		densities in $(z,y)$ gives
		\[
		\begin{aligned}
			&H^2\bigl(p_{ij,s}^\theta(\Delta_n,x,\cdot),
			p_{ij,s}^{\theta_0}(\Delta_n,x,\cdot)\bigr)
			\le H^2\bigl(p_i^\theta(s,x,\cdot),p_i^{\theta_0}(s,x,\cdot)\bigr)\\
			&\quad+\int\sqrt{p_i^\theta(s,x,z)p_i^{\theta_0}(s,x,z)}
			H^2\bigl(p_j^\theta(\Delta_n-s,z,\cdot),
			p_j^{\theta_0}(\Delta_n-s,z,\cdot)\bigr)\dd z .
		\end{aligned}
		\]
		Linear growth of $b_i$ and boundedness of $A_i$ give
		$\int w_{\rm pol}(z)p_i^\vartheta(s,x,z)\dd z\lesssim w_{\rm pol}(x)$
		for $\vartheta=\theta,\theta_0$. Applying $\sqrt{ab}\le(a+b)/2$ in
		the integral and averaging over $s$ gives, at $(\Delta_n,x,\cdot)$,
		\[
		H^2(\bar p_{ij}^\theta,\bar p_{ij}^{\theta_0})
		\le\frac1{\Delta_n}\int_0^{\Delta_n}
		H^2(p_{ij,s}^\theta,p_{ij,s}^{\theta_0})\dd s
		\lesssim w_{\rm pol}(x)(n^{-1}+\Delta_n/T_n).
		\]
		Since the densities coincide for $j=i$, it follows that
		\[
		H^2\bigl(k_\theta^{\Delta_n}(x,i;\cdot),\widetilde k_\theta^{\Delta_n}(x,i;\cdot)\bigr)
		=\Delta_n\sum_{j\ne i}q_{ij}(x;\gamma)
		H^2(\bar p_{ij}^\theta,\bar p_{ij}^{\theta_0})
		\lesssim\frac{\Delta_n}{n}\,w_{\rm pol}(x).
		\]

		On the common grid space set
		$\tau_n^{\rm H}\coloneqq\min\bigl(\{0\le k<n:w_{\rm pol}(U_{t_k})>\sqrt n\}
		\cup\{n\}\bigr)$. Denote by $\mathbb Q_{\theta,n}^\tau$ the
		distribution with transition density $\widetilde k_\theta^{\Delta_n}$
		for $k<\tau_n^{\rm H}$ and $k_\theta^{\Delta_n}$ for $k\ge\tau_n^{\rm H}$, starting from
		$\varpi$. The squared Hellinger distance of its conditional transition
		density from $k_\theta^{\Delta_n}$ is at most $C\Delta_n/\sqrt n$
		before $\tau_n^{\rm H}$ and is zero afterwards. Iterating the conditional
		affinities $\int\sqrt{fg}=1-H^2(f,g)/2$ yields
		\[
		H^2(\Prob_\theta^{k,n},\mathbb Q_{\theta,n}^\tau)
		\le 2\{1-(1-C\Delta_n/\sqrt n)^n\}
		\lesssim\sqrt n\,\Delta_n=o(1).
		\]
		By \textup{\ref{ass:joint-lan}} and the total variation estimate for $\Prob_\theta^{k,n}$,
		\[
		\Prob_\theta^{k,n}(\tau_n^{\rm H}<n)
		\le\|\Prob_\theta^{k,n}-\Prob_\theta^{Z,n}\|_{\rm TV}
		+n^{-2}\sum_{k<n}\E_\theta[w_{\rm pol}(X_{t_k}^\theta)^4]
		=o(1).
		\]
		The transitions of $\mathbb Q_{\theta,n}^\tau$ and
		$\Prob_\theta^{\widetilde k,n}$ agree until $\tau_n^{\rm H}$. Hence
		\[
		\begin{aligned}
			\|\Prob_\theta^{\widetilde k,n}-\Prob_\theta^{k,n}\|_{\rm TV}
			&\le \mathbb Q_{\theta,n}^\tau(\tau_n^{\rm H}<n)+
			H(\mathbb Q_{\theta,n}^\tau,\Prob_\theta^{k,n})\\
			&\le \Prob_\theta^{k,n}(\tau_n^{\rm H}<n)+2H(\mathbb Q_{\theta,n}^\tau,\Prob_\theta^{k,n})
			=o(1).
		\end{aligned}
		\]
		Combining this with \textup{(i)} proves \eqref{eq:grid-local-tv}.
	\end{proof}

	\subsection{Expansion of the joint log likelihood}\label{app:joint-lan-proof}
	\begin{proof}
		\emph{Step 1. Approximation of the transition density.}
		Fix a deterministic sequence $u_n\to u\in\R^p$ and put
		$\theta_{n,u_n}=\theta_0+\mathsf R_n^{-1}u_n$ as in
		Section~\ref{sec:setting}. By
		Lemma~\ref{lem:grid-tv}, the four laws are equivalent at
		$\theta\in\{\theta_0,\theta_{n,u_n}\}$ and \eqref{eq:grid-local-tv} holds.
		It remains to expand the likelihood of the chain with transition
		density $\widetilde k_\theta^{\Delta_n}$ and to identify its score.

		\emph{Step 2. The score and information for the transition density
			$\widetilde k_\theta^{\Delta_n}$.}
		Write $\mathscr H_{n,k}\coloneqq\sigma(\mathsf Z_{t_0},\ldots,\mathsf Z_{t_k})$ and
		$\E_k[\cdot]\coloneqq
		\E_{\Prob_{\theta_0}^{\widetilde k,n}}[\cdot\mid\mathscr H_{n,k}]$.
		Until the final change of measure, stochastic orders and limits are
		taken under $\Prob_{\theta_0}^{\widetilde k,n}$ unless otherwise specified.
		For $\mathsf Z_{t_k}=(x,i)$, the conditional probability of $I_{t_{k+1}}=j$
		in \eqref{eq:grid-auxiliary-kernels} is
		$\pi_{ij,n}^{\theta}(x)\coloneqq\mathbf1_{\{j=i\}}+\Delta_n q_{ij}(x;\gamma)$
		at parameter $\theta$. Its score is
		\[
		\ell_{ij,n}(x)\coloneqq
		\left.\nabla_\theta\log\pi_{ij,n}^{\theta}(x)\right|_{\theta_0}
		=\begin{cases}
			\Delta_n\nabla_\theta q_{ii}(x)/(1+\Delta_n q_{ii}(x)),&j=i,\\
			\nabla_\theta\log q_{ij}(x),&j\ne i .
		\end{cases}
		\]
		At $\mathsf Z_{t_{k+1}}=(y,j)$ the score of the observation is therefore
		\[
		\mathsf L_{n,k}\coloneqq
		\left.\nabla_\theta\log\widetilde k_\theta^{\Delta_n}(x,i;y,j)\right|_{\theta_0}
		=\ell_{ij,n}(x)+\mathbf1_{\{j=i\}}
		\left.\nabla_\theta\log p_i^\theta(\Delta_n,x,y)\right|_{\theta_0}.
		\]
		Since $\sum_j\nabla_\theta\pi_{ij,n}^{\theta}(x)=0$ and
		$\int\nabla_\theta p_i^\theta(\Delta_n,x,y)\dd y=0$, we have
		$\E_k\mathsf L_{n,k}=0$, and the two terms on the right have zero
		conditional covariance. Write $\ell_{ij,n}^C,\ell_{ij,n}^G$ for the
		$\eta,\xi$ components, respectively, and use the same superscripts for
		$\mathsf L_{n,k}$. At $x$,
		\[
		\begin{aligned}
			\sum_j\pi_{ij,n}^{\theta_0}\ell_{ij,n}^G(\ell_{ij,n}^G)^\top
			&=\Delta_n\sum_{j\ne i}\frac{\nabla_\xi q_{ij}\nabla_\xi q_{ij}^\top}{q_{ij}}
			+\frac{\Delta_n^2\nabla_\xi q_{ii}\nabla_\xi q_{ii}^\top}{1+\Delta_n q_{ii}},\\
			\sum_j\pi_{ij,n}^{\theta_0}|\ell_{ij,n}|^4
			&\lesssim \Delta_n^4+\Delta_n\sum_{j\ne i}q_{ij}\lesssim\Delta_n .
		\end{aligned}
		\]

		For $v\in\R^d$ write the two functions of the increment in
		(\ref{eq:joint-grid-fast-score})--(\ref{eq:joint-grid-slow-score}) as
		\[
		\begin{aligned}
			[\psi_i^C(x,v)]_a &\coloneqq
			\tfrac12\{v^\top A_i^{-1}(\partial_{\eta_a}A_i)A_i^{-1}v
			-\operatorname{tr}(A_i^{-1}\partial_{\eta_a}A_i)\},\\
			[\psi_i^G(x,v)]_l &\coloneqq (\partial_{\xi_l}b_i)^\top A_i^{-1}v ,
		\end{aligned}
		\]
		with coefficients evaluated at $x$. Let $\Prob_{\theta_0,x}^i$
		denote the joint law of the fixed-regime diffusion $X^{\theta_0,i}$ started
		at $x$ and its driving Brownian motion $B$ in the square-root representation
		of Lemma~\ref{lem:grid-density}.
		Freezing its coefficients at $x$ gives the centered, normalized increment
		$Y_{n,i}(x)\coloneqq A_i(x)^{1/2}B_{\Delta_n}/\sqrt{\Delta_n}
		\sim\mathcal N_d(0,A_i(x))$. The estimate in its proof is
		\[
		\left\|\frac{X_{\Delta_n}^{\theta_0,i}-x-b_i(x)\Delta_n}{\sqrt{\Delta_n}}
		-Y_{n,i}(x)\right\|_{L^q(\Prob_{\theta_0,x}^i)}\lesssim_q \sqrt{\Delta_n}\,w_{\rm pol}(x)
		\qquad(q\ge2).
		\]
		At $(\theta,t,y)=(\theta_0,\Delta_n,X_{\Delta_n}^{\theta_0,i})$,
		\eqref{eq:grid-density-scores} therefore gives
		\[
		\begin{aligned}
			\big\|\nabla_\eta\log p_i^\theta(t,x,y)-\psi_i^C(x,Y_{n,i}(x))\big\|_{L^4(\Prob_{\theta_0,x}^i)}
			&\lesssim\sqrt{\Delta_n}\,w_{\rm pol}(x),\\
			\big\|\nabla_\xi\log p_i^\theta(t,x,y)-\sqrt{\Delta_n}\,\psi_i^G(x,Y_{n,i}(x))\big\|_{L^4(\Prob_{\theta_0,x}^i)}
			&\lesssim\Delta_n w_{\rm pol}(x).
		\end{aligned}
		\]
		Under this Gaussian law,
		$\E[\psi_i^C(x,Y_{n,i}(x))\psi_i^G(x,Y_{n,i}(x))^\top]=0$
		by symmetry.
		Let $J_C(x,i)$ and $J_G(x,i)$ be the integrands with respect to $\mu_i$
		in (\ref{eq:calibration-information-bound}) and
		(\ref{eq:joint-grid-information}), respectively, summing over $j\ne i$
		in the latter. The Gaussian second- and fourth-moment formulas and the
		preceding calculation of the rate contribution give
		\[
		\begin{aligned}
			\E_k[\mathsf L_{n,k}^C(\mathsf L_{n,k}^C)^\top]
			&=J_C(x,i)+O(\sqrt{\Delta_n}\,w_{\rm pol}(x)),\\
			\E_k[\mathsf L_{n,k}^G(\mathsf L_{n,k}^G)^\top]
			&=\Delta_n J_G(x,i)+O(\Delta_n^{3/2}w_{\rm pol}(x)),\\
			\E_k[\mathsf L_{n,k}^C(\mathsf L_{n,k}^G)^\top]
			&=O(\Delta_n w_{\rm pol}(x)),\\
			\E_k|\mathsf L_{n,k}^C|^4&\lesssim w_{\rm pol}(x),\qquad
			\E_k|\mathsf L_{n,k}^G|^4\lesssim\Delta_n w_{\rm pol}(x).
		\end{aligned}
		\]

		To average these conditional moments, we use the occupation estimates
		of Appendix~\ref{app:grid-frozen-tv}. For $J\in\{J_C,J_G\}$,
		\begin{equation}\label{eq:grid-occupation-averages}
			n^{-1}\sum_{k<n}J(\mathsf Z_{t_k})\xrightarrow{\Prob_{\theta_0}^{\widetilde k,n}}\mu(J),
			\qquad
			n^{-1}\sum_{k<n}w_{\rm pol}(U_{t_k})=O_{\Prob_{\theta_0}^{\widetilde k,n}}(1).
		\end{equation}
		For $\mathsf V_{n,k}\coloneqq\mathsf R_n^{-1}\mathsf L_{n,k}$ we obtain
		\begin{equation}\label{eq:grid-score-array}
			\sum_{k<n}\E_k[\mathsf V_{n,k}\mathsf V_{n,k}^{\top}]
			\xrightarrow{\Prob}\mathcal I,\qquad
			\sum_{k<n}\E_k|\mathsf V_{n,k}|^4=O_{\Prob}(n^{-1}+T_n^{-1}).
		\end{equation}
		The off-diagonal block of the first sum is $O_{\Prob}(\sqrt{\Delta_n})$.
		On independent copies of the rows the nested filtrations
		$\mathscr H_{n,k}\vee\bigvee_{m<n}\mathscr H_{m,m}$ preserve these moments.
		The martingale array central limit theorem of \citet[Corollary~3.1]{HallHeyde1980}
		gives $\sum_{k<n}\mathsf V_{n,k}\Rightarrow\mathcal N_p(0,\mathcal I)$.

		\emph{Step 3. The likelihood expansion with the observable score.}
		Let
		\[
		\mathsf E_{n,k}\coloneqq
		\sqrt{\frac{\widetilde k_{\theta_{n,u_n}}^{\Delta_n}(\mathsf Z_{t_k};\mathsf Z_{t_{k+1}})}
			{\widetilde k_{\theta_0}^{\Delta_n}(\mathsf Z_{t_k};\mathsf Z_{t_{k+1}})}}
		-1-\tfrac12 u_n^\top\mathsf V_{n,k}.
		\]
		By \textup{\ref{ass:joint-lan}}, for $r=1,2$, uniformly in $(x,\theta)$,
		\[
		\|\partial_\theta^r\sqrt{1+\Delta_n q_{ii}(x;\gamma(\eta,\xi))}\|\lesssim\Delta_n,
		\qquad
		\|\partial_\theta^r\sqrt{\Delta_n q_{ij}(x;\gamma(\eta,\xi))}\|
		\lesssim\sqrt{\Delta_n}\quad(j\ne i).
		\]
		Apply the product rule in \eqref{eq:grid-auxiliary-kernels} and use
		\eqref{eq:grid-root-density-bounds} for the term with $j=i$. With Lebesgue
		measure in $y$ and counting measure in $j$, the $L^2$ bounds are
		\[
		\begin{aligned}
			\|\partial_{\eta\eta}^2\sqrt{\widetilde k_\theta^{\Delta_n}(x,i;\cdot)}\|_{L^2}
			&\lesssim w_{\rm pol}(x),\\
			\|\partial_{\eta\xi}^2\sqrt{\widetilde k_\theta^{\Delta_n}(x,i;\cdot)}\|_{L^2}+
			\|\partial_{\xi\xi}^2\sqrt{\widetilde k_\theta^{\Delta_n}(x,i;\cdot)}\|_{L^2}
			&\lesssim\sqrt{\Delta_n}\,w_{\rm pol}(x).
		\end{aligned}
		\]
		Taylor's formula along the segment from $\theta_0$ to $\theta_{n,u_n}$,
		as in \eqref{eq:grid-density-qmd}, gives
		\begin{equation}\label{eq:grid-qmd-remainder}
			\sum_{k<n}\E_k|\mathsf E_{n,k}|^2
			\lesssim \left(\frac1{n^2}+\frac{\Delta_n}{nT_n}+
			\frac{\Delta_n}{T_n^2}\right)\sum_{k<n}w_{\rm pol}(U_{t_k})
			=O_{\Prob}(n^{-1}+T_n^{-1}).
		\end{equation}
		Since $\E_k\mathsf V_{n,k}=0$, \eqref{eq:grid-score-array},
		\eqref{eq:grid-qmd-remainder} and the preceding central limit theorem
		give the hypotheses of \citet[Theorem~3.1]{OgiharaUehara2023}.
		Apply that theorem to
		$a\mapsto\Prob_{\theta_0+a\sqrt{T_n}\,\mathsf R_n^{-1}u_n}^{\widetilde k,n}$
		at $a=0$ with local scale $T_n^{-1/2}$. The estimates hold for every
		fixed multiple of $u_n$, so
		\[
		\log\frac{\dd\Prob_{\theta_{n,u_n}}^{\widetilde k,n}}{\dd\Prob_{\theta_0}^{\widetilde k,n}}
		=u_n^\top\sum_{k<n}\mathsf V_{n,k}
		-\tfrac12u_n^\top\mathcal Iu_n+o_{\Prob}(1).
		\]

		Write $\mathsf S_n(\mathsf Z)$ for the statistic given by the score formulas
		(\ref{eq:joint-grid-fast-score})--(\ref{eq:joint-grid-slow-score})
		evaluated on $(\mathsf Z_{t_k})_{k=0}^n$. For $(x,i)=\mathsf Z_{t_k}$,
		set $\mathcal E_{n,k}\coloneqq\{I_{t_{k+1}}=I_{t_k}\}$ and
		$\Delta_k U\coloneqq U_{t_{k+1}}-U_{t_k}$. The two terms of $\mathsf S_n(\mathsf Z)$
		involving the position increment before normalization are
		\[
		Q_{n,k}\coloneqq\psi_i^C(x,\Delta_k U/\sqrt{\Delta_n}),\qquad
		B_{n,k}\coloneqq\psi_i^G(x,\Delta_k U-b_i(x)\Delta_n).
		\]
		Define the error on $\mathcal E_{n,k}$ by
		\[
		D_{n,k}\coloneqq\binom{D_{n,k}^C}{D_{n,k}^G}
		=\mathbf1_{\mathcal E_{n,k}}
		\left\{\left.\nabla_\theta\log p_i^\theta(\Delta_n,x,U_{t_{k+1}})
		\right|_{\theta=\theta_0}-\binom{Q_{n,k}}{B_{n,k}}\right\}.
		\]
		By \eqref{eq:grid-density-scores} and the first two increment moments
		in the proof of Lemma~\ref{lem:grid-density}, expanding the quadratic
		form in $\Delta_k U-b_i(x)\Delta_n$ gives
		\[
		\begin{aligned}
			|\E_k D_{n,k}^C|+\E_k|D_{n,k}^C|^2&\lesssim w_{\rm pol}(x)\Delta_n,\\
			|\E_k D_{n,k}^G|+\E_k|D_{n,k}^G|^2&\lesssim w_{\rm pol}(x)\Delta_n^2 .
		\end{aligned}
		\]
		In particular,
		\[
		\sum_{k<n}\E_k|\mathsf R_n^{-1}(D_{n,k}-\E_kD_{n,k})|^2
		\lesssim \frac{\Delta_n}{n}\sum_{k<n}w_{\rm pol}(U_{t_k})
		=O_{\Prob}(\Delta_n).
		\]
		Apply the martingale isometry up to the first $k$ for which
		$\sum_{\ell\le k}w_{\rm pol}(U_{t_\ell})>Kn$, omitting this transition,
		and let $K\to\infty$. The preceding bounds give
		\[
		\mathsf R_n^{-1}\sum_{k<n}(D_{n,k}-\E_kD_{n,k})
		=O_{\Prob}(\sqrt{\Delta_n}),\qquad
		\mathsf R_n^{-1}\sum_{k<n}\E_k D_{n,k}
		=\binom{O_{\Prob}(\sqrt n\,\Delta_n)}
		{O_{\Prob}(\sqrt{T_n}\,\Delta_n)} .
		\]

		For $j\ne i$ and $r=1,2$, the increment moments on the two
		fixed-regime intervals give
		$\int |y-x|^r\bar p_{ij}^{\theta_0}(\Delta_n,x,y)\dd y
		\lesssim w_{\rm pol}(x)\Delta_n^{r/2}$.
		Using \eqref{eq:grid-auxiliary-kernels} and the same stopping argument gives
		\[
		\begin{aligned}
			\E_k\!\left[\mathbf1_{\mathcal E_{n,k}^c}
			\bigl(|Q_{n,k}|+\Delta_n^{-1/2}|B_{n,k}|\bigr)\right]
			&\lesssim w_{\rm pol}(x)\sum_{j\ne i}\Delta_n q_{ij}(x),\\
			\mathsf R_n^{-1}\sum_{k<n}\mathbf1_{\mathcal E_{n,k}^c}\binom{Q_{n,k}}{B_{n,k}}
			&=\binom{O_{\Prob}(n\Delta_n/\sqrt n)}
			{O_{\Prob}(n\Delta_n^{3/2}/\sqrt{T_n})}
			=O_{\Prob}(\sqrt n\,\Delta_n).
		\end{aligned}
		\]

		For $j=I_{t_{k+1}}$, the difference between the $\xi$ derivative
		of the log transition probability and the rate term of
		(\ref{eq:joint-grid-slow-score}) before normalization is
		\[
		\begin{aligned}
			D_{n,k}^{\rm J}
			&\coloneqq\ell_{ij,n}^G(x)
			-\sum_{m\ne i}\nabla_\xi\log q_{im}
			(\mathbf1_{\{j=m\}}-\Delta_n q_{im})\\
			&=\begin{cases}
				-\Delta_n^2q_{ii}\nabla_\xi q_{ii}/(1+\Delta_n q_{ii}),&j=i,\\
				-\Delta_n\nabla_\xi q_{ii},&j\ne i ,
			\end{cases}
		\end{aligned}
		\]
		with the rates and their derivatives evaluated at $x$. Since
		$\Prob_{\theta_0}^{\widetilde k,n}(\mathcal E_{n,k}^c\mid\mathscr H_{n,k})
		=-\Delta_n q_{ii}$ and $\E_k\ell_{ij,n}^C(x)=0$,
		\[
		\begin{aligned}
			\E_k|D_{n,k}^{\rm J}|\lesssim\Delta_n^2
			&\quad\Longrightarrow\quad
			T_n^{-1/2}\sum_{k<n}D_{n,k}^{\rm J}=O_{\Prob}(\sqrt{T_n}\,\Delta_n),\\
			\E_k|\ell_{ij,n}^C(x)|^2\lesssim\Delta_n
			&\quad\Longrightarrow\quad
			n^{-1/2}\sum_{k<n}\ell_{I_{t_k}I_{t_{k+1}},n}^C(U_{t_k})
			=O_{\Prob}(\sqrt{\Delta_n}).
		\end{aligned}
		\]
		Thus $n\Delta_n^2\to0$ gives
		$\sum_{k<n}\mathsf V_{n,k}=\mathsf S_n(\mathsf Z)+o_{\Prob}(1)$.

		By \eqref{eq:grid-local-tv},
		$\dd\Prob_\theta^{Z,n}/\dd\Prob_\theta^{\widetilde k,n}\to1$
		in $L^1(\Prob_\theta^{\widetilde k,n})$ at
		$\theta=\theta_0,\theta_{n,u_n}$. Le Cam's first lemma gives mutual
		contiguity of $\Prob_{\theta_{n,u_n}}^{\widetilde k,n}$ and
		$\Prob_{\theta_0}^{\widetilde k,n}$, so under the latter
		\[
		\log\frac{\dd\Prob_{\theta_{n,u_n}}^{Z,n}}{\dd\Prob_{\theta_0}^{Z,n}}
		-\log\frac{\dd\Prob_{\theta_{n,u_n}}^{\widetilde k,n}}
		{\dd\Prob_{\theta_0}^{\widetilde k,n}}=o_{\Prob}(1).
		\]
		By \eqref{eq:grid-local-tv} at $\theta_0$, the expansion and the Gaussian
		limit of $\mathsf S_n(\mathsf Z)$ hold under $\Prob_{\theta_0}^{Z,n}$.
		On the true observations the statistic is $\mathsf S_n$, which proves
		(\ref{eq:joint-grid-lan}).
	\end{proof}

	\subsection{Total variation and occupation estimates for the auxiliary chains}\label{app:grid-frozen-tv}
	\begin{proof}[Proof of Lemma~\ref{lem:grid-tv}\textup{(i)}]
		Let $N_{ij}(s)$ count the transitions $i\to j$ of $I$ up to $s$.
		The counting-process likelihood formula and
		$q_*\le a_{ij},a_{ij}^{\mathrm f}\le q^*$ give
		\[
		\frac{\dd\mathbb P_\theta}{\dd\mathbb P_\theta^{\mathrm f}}
		=\exp\!\left\{\sum_{i\ne j}\left[
		\int_0^{T_n}\log\frac{a_{ij}(s)}{a_{ij}^{\mathrm f}(s)}\dd N_{ij}(s)
		-\int_0^{T_n}\mathbf1_{\{I_{s-}=i\}}
		(a_{ij}(s)-a_{ij}^{\mathrm f}(s))\dd s\right]\right\}>0 .
		\]
		Thus $\mathbb P_\theta\sim\mathbb P_\theta^{\mathrm f}$.
		For $P\ll Q$ write $\operatorname{Ent}(P\mid Q)
		\coloneqq\int\log(\dd P/\dd Q)\dd P$ for the \emph{relative entropy}.
		Taking the expectation of the log likelihood and using
		$a\log(a/b)-a+b\lesssim(a-b)^2$ on $[q_*,q^*]^2$, the Lipschitz
		bound on $q_{ij}$ and the It\^o isometry, we obtain
		\[
		\begin{aligned}
			\operatorname{Ent}(\mathbb P_\theta\mid\mathbb P_\theta^{\mathrm f})
			&\lesssim\sum_{k<n}\int_0^{\Delta_n}
			\E_\theta|X_{t_k+s}^\theta-X_{t_k}^\theta|^2\dd s
			\lesssim n\int_0^{\Delta_n}s\dd s\lesssim n\Delta_n^2,\\
			\|\Prob_\theta^{Z,n}-\Prob_\theta^{\mathrm f,n}\|_{\rm TV}
			&\le\|\mathbb P_\theta-\mathbb P_\theta^{\mathrm f}\|_{\rm TV}
			\le\sqrt{\operatorname{Ent}(\mathbb P_\theta\mid\mathbb P_\theta^{\mathrm f})/2}
			\lesssim\sqrt n\,\Delta_n .
		\end{aligned}
		\]
		The second line uses restriction to the sampling times and Pinsker's inequality.

		Let $N_{n,k}$ count the switches of $I$ on $(t_k,t_{k+1}]$. Under the frozen rates,
		a single switch at $s$ contributes its jump rate and the two holding-time
		factors. Thus for $m=0,1$,
		\[
		\begin{aligned}
			&\frac{\mathbb P_\theta^{\mathrm f}(U_{t_{k+1}}\in\dd y,\,
				I_{t_{k+1}}=j,\, N_{n,k}=m\mid \mathsf Z_{t_k}=(x,i))}{\dd y}\\
			&\quad=\begin{cases}
				e^{\Delta_n q_{ii}}p_i^\theta(\Delta_n,x,y),
				& m=0,\ j=i,\\[2pt]
				q_{ij}\displaystyle\int_0^{\Delta_n}
				e^{s q_{ii}+(\Delta_n-s)q_{jj}}
				p_{ij,s}^\theta(\Delta_n,x,y)\dd s,
				& m=1,\ j\ne i,\\[2pt]
				0,&\text{otherwise},
			\end{cases}
		\end{aligned}
		\]
		where $q_{ab}=q_{ab}(x;\gamma)$.
		Poisson domination with rate $(N-1)q^*$ and Taylor's formula give,
		uniformly in $x,i,j,\theta$,
		\[
		\begin{aligned}
			\mathbb P_\theta^{\mathrm f}(N_{n,k}\ge2\mid \mathsf Z_{t_k}=(x,i))
			&\le\tfrac12((N-1)q^*\Delta_n)^2,\\
			|e^{\Delta_n q_{ii}}-1-\Delta_n q_{ii}|&\lesssim\Delta_n^2,\\
			\int_0^{\Delta_n}q_{ij}
			|e^{s q_{ii}+(\Delta_n-s)q_{jj}}-1|\dd s&\lesssim\Delta_n^2 .
		\end{aligned}
		\]
		For the transition kernel $K^{\mathrm f}_{\theta,n}$ of
		$(Z_{t_k}^{\theta,\mathrm f})_{k=0}^n$, these bounds give
		\[
		\sup_{x,i}\left\|K^{\mathrm f}_{\theta,n}(x,i;\cdot)
		-\sum_{j\in\mathcal S}\int_{\{y:(y,j)\in\,\cdot\}}
		k_\theta^{\Delta_n}(x,i;y,j)\dd y\right\|_{\rm TV}
		\lesssim\Delta_n^2,
		\]
		where the sum and integral give the auxiliary transition kernel associated
		with $k_\theta^{\Delta_n}$. Summing over $k$ and applying the triangle inequality gives \eqref{eq:grid-frozen-tv}.
		The initial law entered only through $\sup_{t\ge0}\E_\theta|X_t^\theta|^2<\infty$.
		Hence \eqref{eq:grid-frozen-tv} holds for every initial law $\varpi'$ with
		$\sup_{\theta\in\mathcal N_\theta}\sup_{t\ge0}\E_\theta^{\varpi'}|X_t^\theta|^2<\infty$.
	\end{proof}

	\begin{proof}[Proof of \eqref{eq:grid-occupation-averages}]
		For the occupation averages, use the true process $Z=Z^{\theta_0}$
		with initial distribution $\varpi$. For $J\in\{J_C,J_G\}$ and $M>0$, put
		$J^{(M)}\coloneqq J\mathbf1_{\{\|J\|\le M\}}$.
		Applying Lemma~\ref{lem:time-grid-bounds}(ii) to $J^{(M)}-\mu(J^{(M)})$ gives
		\[
		\left\|n^{-1}\sum_{k<n}J^{(M)}(Z_{t_k})-\mu(J^{(M)})\right\|_{L^2(\Prob)}
		\lesssim M T_n^{-1/2}.
		\]
		Under \textup{\ref{ass:joint-lan}}, $\sup_{t\ge0}\E\|J(Z_t)\|^2<\infty$.
		Applying \ref{ass:hf-process} to $\|J\|^2\wedge M$ and then taking
		$M\to\infty$ gives $\mu(\|J\|^2)\le\sup_t\E\|J(Z_t)\|^2$. Hence
		\[
		\begin{gathered}
		\sup_{t\ge0}\E\bigl\|J(Z_t)-J^{(M)}(Z_t)\bigr\|+\mu(\|J-J^{(M)}\|)\lesssim M^{-1},\\
		n^{-1}\sum_{k<n}J(\mathsf Z_{t_k})\xrightarrow{\Prob_{\theta_0}^{Z,n}}\mu(J).
		\end{gathered}
		\]
		Condition \textup{\ref{ass:joint-lan}} also gives $\sup_{t\ge0}\E w_{\rm pol}(X_t)<\infty$.
		By Markov's inequality, the averages of $w_{\rm pol}(X_{t_k})$ over
		$k<n$ are tight under the true law.
		By \eqref{eq:grid-local-tv} at $\theta_0$, the probabilities of grid events
		under $\Prob_{\theta_0}^{Z,n}$ and $\Prob_{\theta_0}^{\widetilde k,n}$
		differ by $o(1)$. Thus both occupation estimates hold under
		$\Prob_{\theta_0}^{\widetilde k,n}$.
	\end{proof}

	\subsection{Density estimates for a fixed regime}\label{app:grid-density}
	Fix $i\in\mathcal S$ and $x\in\R^d$. In this subsection evaluate coefficients
	and their derivatives at the current $\theta=(\eta,\xi)$, and at $x$ when
	the state argument is omitted. With
	$\widetilde\sigma_i(x;\eta)\coloneqq A_i(x;\beta(\eta))^{1/2}$, consider the diffusion
	\[
	\dd X_s^{\theta,i}=b_i(X_s^{\theta,i};\alpha)\dd s
	+\widetilde\sigma_i(X_s^{\theta,i};\eta)\dd B_s,\qquad X_0^{\theta,i}=x.
	\]
	Its drift and covariance agree with those of the fixed-regime diffusion
	in Appendix~\ref{app:auxiliary-chains}, so it has the same transition density
	$p_i^\theta(t,x,y)$. The matrix square root is smooth on
	$\{A\succeq\lambda I_d\}$ for $\lambda>0$, so uniform ellipticity in \textup{\ref{ass:joint-lan}} gives
	$\widetilde\sigma_i$ the derivative bounds of $A_i$.
	Write $\Prob_{\theta,x}^i$ for the joint law of this solution and its driving
	Brownian motion, and $\E_{\theta,x}^i$ for its expectation. Set
	\[
	\mathsf V_t^{\theta,i}\coloneqq
	\frac{X_t^{\theta,i}-x-tb_i(x)}{\sqrt t}.
	\]

	\begin{lemma}[Fixed-regime density scores]\label{lem:grid-density}
		Under \textup{\ref{ass:joint-lan}}, $\E_{\theta,x}^{i}[(\nabla_\theta\log p_i^\theta)(t,x,X_t^{\theta,i})]=0$
		for $0<t\le1$. The coordinates of the $\eta$ block are $\eta_a=\theta_a$
		$(1\le a\le p_c)$ and those of the $\xi$ block are $\xi_l=\theta_{p_c+l}$
		$(1\le l\le p-p_c)$. Their scores satisfy
		\begin{align}
			(\partial_{\eta_a}\log p_i^\theta)(t,x,X_t^{\theta,i})
			&=\tfrac12(\mathsf V_t^{\theta,i})^\top
			A_i^{-1}(\partial_{\eta_a}A_i)A_i^{-1}\mathsf V_t^{\theta,i}\notag\\
			&\quad-\tfrac12\operatorname{tr}(A_i^{-1}\partial_{\eta_a}A_i)
			+\mathsf R_{\eta,a}^{\theta,i},\nonumber\\
			(\partial_{\xi_l}\log p_i^\theta)(t,x,X_t^{\theta,i})
			&=\sqrt t\,(\partial_{\xi_l}b_i)^\top A_i^{-1}
			\mathsf V_t^{\theta,i}+\mathsf R_{\xi,l}^{\theta,i}.\label{eq:grid-density-scores}
		\end{align}
		Here and in the proof, the $L^q$ norms of random variables are under the
		fixed-regime law $\Prob_{\theta,x}^{i}$, so
		$\|Y\|_{L^q}\coloneqq(\E_{\theta,x}^{i}|Y|^q)^{1/q}$ for $2\le q<\infty$.
		Uniformly for $i\in\mathcal S$, $0<t\le1$ and $\theta$ in the fixed
		neighborhood of $\theta_0$,
		\[
		\begin{aligned}
			\|\mathsf R_{\eta,a}^{\theta,i}\|_{L^q}&\le w_{\rm pol}(x)\sqrt t,&
			|\E_{\theta,x}^{i}\mathsf R_{\eta,a}^{\theta,i}|&\le w_{\rm pol}(x)t,\\
			\|\mathsf R_{\xi,l}^{\theta,i}\|_{L^q}&\le w_{\rm pol}(x)t,&
			|\E_{\theta,x}^{i}\mathsf R_{\xi,l}^{\theta,i}|&\le w_{\rm pol}(x)t^2.
		\end{aligned}
		\]
		For $1\le r,m\le p$, the square-root derivatives at $(t,x,y)$ satisfy
		\begin{equation}\label{eq:grid-root-derivatives}
			\begin{aligned}
				\partial_{\theta_r}\sqrt{p_i^\theta}
				&=\tfrac12(\partial_{\theta_r}\log p_i^\theta)\sqrt{p_i^\theta},\\
				\partial_{\theta_r}\partial_{\theta_m}\sqrt{p_i^\theta}
				&=\sqrt{p_i^\theta}\left\{
				\frac{\partial_{\theta_r}\partial_{\theta_m}p_i^\theta}{2p_i^\theta}
				-\tfrac14(\partial_{\theta_r}\log p_i^\theta)(\partial_{\theta_m}\log p_i^\theta)
				\right\}.
			\end{aligned}
		\end{equation}
		Their norms in $L^2(\dd y)$ satisfy
		\begin{align}
			\|\partial_\eta\sqrt{p_i^\theta}\|_{L^2}+
			\|\partial^2_{\eta\eta}\sqrt{p_i^\theta}\|_{L^2}
			&\le w_{\rm pol}(x),\nonumber\\
			\|\partial_\xi\sqrt{p_i^\theta}\|_{L^2}+
			\|\partial^2_{\eta\xi}\sqrt{p_i^\theta}\|_{L^2}+
			\|\partial^2_{\xi\xi}\sqrt{p_i^\theta}\|_{L^2}
			&\le w_{\rm pol}(x)\sqrt t.\label{eq:grid-root-density-bounds}
		\end{align}
	\end{lemma}

	\begin{proof}
		At the endpoint $X_t^{\theta,i}$, write the score and the normalized
		second derivative of the density as
		\[
		\begin{aligned}
			S_r&\coloneqq(\partial_{\theta_r}\log p_i^\theta)(t,x,X_t^{\theta,i}),\\
			S_{rm}&\coloneqq
			\frac{(\partial_{\theta_r}\partial_{\theta_m}p_i^\theta)(t,x,X_t^{\theta,i})}
			{p_i^\theta(t,x,X_t^{\theta,i})}.
		\end{aligned}
		\]
		Let $\alpha_r\coloneqq\frac12$ for $r\le p_c$ and $\alpha_r\coloneqq1$ for $r>p_c$.

		\emph{Representation.}
		By \textup{\ref{ass:joint-lan}}, $b_i$ and $\widetilde\sigma_i$ have bounded first
		derivatives in $x$ and polynomially bounded higher derivatives.
		Thus $X_t^{\theta,i}$ is Malliavin differentiable
		\citep[Theorem~2.2.1]{Nualart2006}. Differentiating the linear variation
		equations gives the same property for its parameter variations.
		We use the first-order weight
		$\Pi_r$ of \citet[Proposition~2.2]{Gobet2002}. For $\Pi_{rm}$ we follow
		the integration-by-parts argument in the proof of Proposition~A.2
		in the supplement to \citet{OgiharaUehara2023}.
		For $f\in C_c^\infty(\R^d)$ the two weights satisfy
		\[
		\begin{aligned}
			\partial_{\theta_r}\E_{\theta,x}^i[f(X_t^{\theta,i})]
			&=\E_{\theta,x}^i[f(X_t^{\theta,i})\Pi_r],\\
			\partial_{\theta_r}\partial_{\theta_m}\E_{\theta,x}^i[f(X_t^{\theta,i})]
			&=\E_{\theta,x}^i[f(X_t^{\theta,i})\Pi_{rm}].
		\end{aligned}
		\]
		Conditioning on $X_t^{\theta,i}$ gives $S_r=\E_{\theta,x}^i[\Pi_r\mid X_t^{\theta,i}]$
		and $S_{rm}=\E_{\theta,x}^i[\Pi_{rm}\mid X_t^{\theta,i}]$.
		The weight $\Pi_r$ is a centered Skorokhod integral linear in
		$\partial_{\theta_r}X_t^{\theta,i}$, so $\E_{\theta,x}^i S_r=0$.
		Since $\mathsf V_t^{\theta,i}$ is a function of $X_t^{\theta,i}$,
		conditional Jensen's inequality gives, for measurable $h$ with
		$h(\mathsf V_t^{\theta,i})\in L^q$,
		\begin{equation}\label{eq:grid-jensen}
			\|S_r-h(\mathsf V_t^{\theta,i})\|_{L^q}\le\|\Pi_r-h(\mathsf V_t^{\theta,i})\|_{L^q},\qquad
			\|S_{rm}\|_{L^2}\le\|\Pi_{rm}\|_{L^2} .
		\end{equation}

		\emph{The diffusion block $\eta$.}
		Gobet's expansions treat drift and diffusion parameters separately.
		We therefore give $b_i(\cdot;\alpha(\eta^b,\xi))$ and $\widetilde\sigma_i(\cdot;\eta^A)$
		separate arguments. On the diagonal $\eta^b=\eta^A=\eta$,
		the chain rule expresses $\partial_{\eta_a}X_t^{\theta,i}$ as the sum of
		the variations in $\eta_a^b$ and $\eta_a^A$ of the solution with separate
		arguments. By linearity, $\Pi_a=\Pi_a^b+\Pi_a^A$ for $a\le p_c$, where
		$\Pi_a^b$ is the drift weight and $\Pi_a^A$ the diffusion weight.
		Define the \emph{normalized Gaussian increment} with diffusion
		coefficient frozen at $x$ by
		$\widetilde{\mathsf V}_t\coloneqq\widetilde\sigma_i(x)B_t/\sqrt t$.
		Applying \citet[equations (3.23)--(3.32)]{Gobet2002} and differentiating
		$A_i=\widetilde\sigma_i\widetilde\sigma_i^\top$ gives
		\begin{equation}\label{eq:grid-weights}
			\begin{aligned}
				&\big\|\Pi_a^A-\tfrac12\widetilde{\mathsf V}_t^\top
				A_i^{-1}(\partial_{\eta_a}A_i)A_i^{-1}\widetilde{\mathsf V}_t
				+\tfrac12\operatorname{tr}(A_i^{-1}\partial_{\eta_a}A_i)\big\|_{L^q}
				+\|\Pi_a^b\|_{L^q}\\
				&\hspace{2em}\le w_{\rm pol}(x)\sqrt t,\\
				&\big\|\Pi_{p_c+l}-\sqrt t\,(\partial_{\xi_l}b_i)^\top A_i^{-1}
				\widetilde{\mathsf V}_t\big\|_{L^q}\le w_{\rm pol}(x)t .
			\end{aligned}
		\end{equation}

		\emph{Approximation by the observed increment.}
		To apply \eqref{eq:grid-jensen}, we express the leading terms in
		\eqref{eq:grid-weights} in terms of $\mathsf V_t^{\theta,i}$.
		The Lipschitz bounds on the coefficients and
		$\|X_s^{\theta,i}-x\|_{L^q}\le w_{\rm pol}(x)\sqrt s$ give
		\[
		\left\|\int_0^t\{b_i(X_s^{\theta,i})-b_i(x)\}\dd s
		\right\|_{L^q}\le w_{\rm pol}(x)t^{3/2}.
		\]
		The Burkholder--Davis--Gundy inequality gives the bound $w_{\rm pol}(x)t$
		for the $L^q$ norm of the stochastic integral of
		$\widetilde\sigma_i(X_s^{\theta,i})-\widetilde\sigma_i(x)$
		over $[0,t]$. Dividing by $\sqrt t$ gives the first bound below. Applying It\^o's
		formula twice to the coordinate functions and to the entries of
		$(y-x)(y-x)^\top$ gives the two moment bounds.
		\begin{equation}\label{eq:grid-V}
			\begin{aligned}
				\|\mathsf V_t^{\theta,i}-\widetilde{\mathsf V}_t\|_{L^q}
				&\le w_{\rm pol}(x)\sqrt t,\\
				|\E_{\theta,x}^i\mathsf V_t^{\theta,i}|
				&\le w_{\rm pol}(x)t^{3/2},\\
				\big|\E_{\theta,x}^i[\mathsf V_t^{\theta,i}(\mathsf V_t^{\theta,i})^\top]-A_i\big|
				&\le w_{\rm pol}(x)t .
			\end{aligned}
		\end{equation}
		We apply \eqref{eq:grid-jensen} with $h$ equal to the leading terms in
		\eqref{eq:grid-density-scores}. Combined with \eqref{eq:grid-weights}, the
		first bound in \eqref{eq:grid-V} and H\"older's inequality, this gives the
		$L^q$ bounds on $\mathsf R^{\theta,i}_{\eta,a}$ and $\mathsf R^{\theta,i}_{\xi,l}$.
		Taking expectations in \eqref{eq:grid-density-scores} and using
		$\E_{\theta,x}^i S_r=0$ gives
		\[
		\begin{aligned}
			\E_{\theta,x}^i\mathsf R_{\eta,a}^{\theta,i}
			&=-\tfrac12\operatorname{tr}\!\left[
			A_i^{-1}(\partial_{\eta_a}A_i)A_i^{-1}
			\big\{\E_{\theta,x}^i[\mathsf V_t^{\theta,i}(\mathsf V_t^{\theta,i})^\top]-A_i\big\}\right],\\
			\E_{\theta,x}^i\mathsf R_{\xi,l}^{\theta,i}
			&=-\sqrt t\,(\partial_{\xi_l}b_i)^\top A_i^{-1}\E_{\theta,x}^i\mathsf V_t^{\theta,i},
		\end{aligned}
		\]
		so the last two bounds in \eqref{eq:grid-V} give the asserted mean bounds.
		The expansions
		also give $\|S_r\|_{L^4}\le w_{\rm pol}(x)t^{\alpha_r-1/2}$.

		\emph{Second-order ratios.}
		On $[0,1]$ put $Y_s\coloneqq X_{ts}^{\theta,i}$, $F\coloneqq Y_1$ and
		$J_s\coloneqq\partial_xY_s$. Let $D$ and $\delta$ denote the Malliavin
		derivative and divergence with respect to $t^{-1/2}B_{t\cdot}$.
		Since $D_sF=\sqrt t\,J_1J_s^{-1}\widetilde\sigma_i(Y_s)$, we have
		\[
		U_j(s)\coloneqq t^{-1/2}\widetilde\sigma_i(Y_s)^{-1}J_sJ_1^{-1}e_j,
		\qquad \langle DF^k,U_j\rangle_{L^2([0,1];\R^d)}=\mathbf1_{\{k=j\}} .
		\]
		Write $\|\cdot\|_{a,q}$ for the Malliavin Sobolev norm of order $a$
		in $L^q$ and $\partial_r\coloneqq\partial_{\theta_r}$. For $2\le q<\infty$,
		\[
		\|U_j\|_{2,q}\le w_{\rm pol}(x)t^{-1/2},\quad
		\|\partial_rF\|_{2,q}\le w_{\rm pol}(x)t^{\alpha_r},\quad
		\|\partial_r\partial_mF\|_{1,q}\le w_{\rm pol}(x)t^{\max(\alpha_r,\alpha_m)}.
		\]
		Indeed, $Y$ has coefficients $tb_i$ and $\sqrt t\,\widetilde\sigma_i$.
		Under \textup{\ref{ass:joint-lan}}, the Burkholder--Davis--Gundy
		and Gronwall inequalities applied to the differentiated variation equations
		give polynomial bounds for $J_s^{\pm1}$ through two Malliavin derivatives.
		The factors $t$ and $\sqrt t$ persist under Malliavin differentiation.
		Since $\partial_\xi\widetilde\sigma_i=0$, a first variation in $\xi$
		has only drift forcing, and each stochastic forcing term in a second
		variation involving $\xi$ contains a first variation in $\xi$.
		For $a=0,1$, Meyer's inequality for the divergence and H\"older's inequality give
		\[
		\|\delta(GU_j)\|_{a,q}
		\le w_{\rm pol}(x)t^{-1/2}\|G\|_{a+1,2q}.
		\]
		Integrating by parts twice for $\partial_rF^j\,\partial_mF^k$ and
		once for $\partial_r\partial_mF^j$, we obtain from \eqref{eq:grid-jensen}
		\[
		\|S_{rm}\|_{L^2}
		\le w_{\rm pol}(x)\big(t^{\alpha_r+\alpha_m-1}+t^{\max(\alpha_r,\alpha_m)-1/2}\big)
		\le w_{\rm pol}(x)
		\begin{cases}
			1,&r,m\le p_c,\\
			\sqrt t,&\max(r,m)>p_c .
		\end{cases}
		\]

		\emph{Square roots of densities and Hellinger bounds.}
		With Lebesgue measure on the left and $\Prob_{\theta,x}^i$ on the right,
		\eqref{eq:grid-root-derivatives} and the Cauchy--Schwarz inequality give
		\[
		\begin{aligned}
			\|\partial_{\theta_r}\sqrt{p_i^\theta}\|_{L^2(\dd y)}
			&=\tfrac12\|S_r\|_{L^2},\\
			\|\partial_{\theta_r}\partial_{\theta_m}\sqrt{p_i^\theta}\|_{L^2(\dd y)}
			&\le\tfrac12\|S_{rm}\|_{L^2}+\tfrac14\|S_r\|_{L^4}\|S_m\|_{L^4}.
		\end{aligned}
		\]
		The bounds on $S_r$ and $S_{rm}$ now yield \eqref{eq:grid-root-density-bounds}.
		For the Hellinger bounds, fix $(t,x)$ and write $p_i^\theta$ for
		$p_i^\theta(t,x,\cdot)$. Consider the smoothed density
		$p_\varepsilon^\theta(y)\coloneqq\E_{\theta,x}^i\phi_\varepsilon(y-X_t^{\theta,i})$, with
		$\phi_\varepsilon$ the $\mathcal N_d(0,\varepsilon I_d)$ density. This
		function is $C^2$ in $\theta$ for every $y$. Integration by parts with
		$f=\phi_\varepsilon(y-\cdot)$ shows that, for
		$\partial\in\{\partial_{\theta_r},\partial_{\theta_r}\partial_{\theta_m}\}$,
		$\partial p^\theta_\varepsilon/p^\theta_\varepsilon$ is the average of
		$\partial p_i^\theta/p_i^\theta$ under the probability measure
		$\phi_\varepsilon(y-z)p_i^\theta(t,x,z)\dd z/p_\varepsilon^\theta(y)$.
		Jensen's inequality then gives, for $k\in\{2,4\}$,
		\[
		\int\frac{|\partial_{\theta_r}p_\varepsilon^\theta|^k}{(p_\varepsilon^\theta)^{k-1}}\dd y
		\le\|S_r\|_{L^k}^k,\qquad
		\int\frac{|\partial_{\theta_r}\partial_{\theta_m}p_\varepsilon^\theta|^2}{p_\varepsilon^\theta}\dd y
		\le\|S_{rm}\|_{L^2}^2 .
		\]
		So $\sqrt{p_\varepsilon^\theta}$ satisfies \eqref{eq:grid-root-density-bounds}
		uniformly in $\varepsilon$ and in $\theta$ in the coefficient neighborhood.
		Fix a parameter increment $h=(h_\eta^\top,h_\xi^\top)^\top\in\R^p$ with
		$[\theta,\theta+h]$ in this neighborhood. Taylor's formula along the segment,
		pointwise in $y$, and Minkowski's inequality give the bounds
		below for $p_\varepsilon$.
		As $\varepsilon\downarrow0$, $p_\varepsilon^\theta\to p_i^\theta$ and
		$\partial_\theta p_\varepsilon^\theta\to(\partial_\theta\log p_i^\theta)p_i^\theta$
		at Lebesgue points. Since $p_i^\theta(t,x,y)>0$, Fatou's lemma gives
		\begin{align}
			H^2(p_i^{\theta+h},p_i^\theta)
			&\le w_{\rm pol}(x)(|h_\eta|^2+t|h_\xi|^2),\label{eq:grid-density-hellinger}\\
			\left\|\sqrt{p_i^{\theta+h}}-\sqrt{p_i^\theta}
			-\tfrac12 h^\top(\partial_\theta\log p_i^\theta)\sqrt{p_i^\theta}
			\right\|_{L^2(\dd y)}^2
			&\le w_{\rm pol}(x)(|h_\eta|^4+
			t|h_\eta|^2|h_\xi|^2+t|h_\xi|^4).\label{eq:grid-density-qmd}
		\end{align}
	\end{proof}
	\subsection{Additive functionals}\label{app:additive}
	The occupation estimates in Appendix~\ref{app:grid-frozen-tv} use the following bounds.

	\begin{lemma}[Additive functionals]\label{lem:time-grid-bounds}
		Assume \ref{ass:well-posedness}--\ref{ass:hf-process}, and let $U$ be
		a bounded measurable vector-valued function with $\mu(U)=0$.
		\begin{enumerate}[label=(\roman*)]
			\item For $q\ge1$ and $t\ge0$,
			\begin{equation}\label{eq:semigroup-decay-initial-law}
				\sup_{s\ge0}\|(P_tU)(Z_s)\|_{L^q}
				\lesssim_q\|U\|_\infty e^{-\kappa_{\rm erg}t/(2q)} .
			\end{equation}
			\item For $q\ge2$, $0<\delta\le1$ and integers $m$ with $m\delta\ge1$,
			\begin{equation}\label{eq:additive-grid-bound}
				\Bigl\|\delta\sum_{k=0}^{m-1}U(Z_{k\delta})\Bigr\|_{L^q}
				\lesssim_q\|U\|_\infty\sqrt{m\delta}.
			\end{equation}
		\end{enumerate}
	\end{lemma}
	\begin{proof}
		(i) Conditional Jensen's inequality and \ref{ass:hf-process} give
		\[
		\begin{aligned}
		\E|P_tU(Z_s)|^q
		&\le(\varpi P_{s+t/2})(|P_{t/2}U|^q)\\
		&\le\mu(|P_{t/2}U|^q)+C\|U\|_\infty^qe^{-\kappa_{\rm erg}(s+t/2)}.
		\end{aligned}
		\]
		Since $|P_{t/2}U|^q\le\|U\|_\infty^{q-1}|P_{t/2}U|$, \ref{ass:hf-process}
		and $\mu(V_{\rm L})<\infty$ give \eqref{eq:semigroup-decay-initial-law}.

		(ii) Write $\E_z$ for expectation at $\theta_0$ with $Z_0=z$.
		Group $a\coloneqq\lceil1/\delta\rceil$ observations per block, with
		$\ell\coloneqq a\delta\in[1,2]$ and $J\coloneqq\lfloor m/a\rfloor$. Let
		$W_j\coloneqq\delta\sum_{k<a}U(Z_{j\ell+k\delta})$, $f_\delta(z)\coloneqq\E_zW_0$
		and $u_j\coloneqq\sum_{r=0}^{J-j-1}P_{r\ell}f_\delta$.
		Since $\mu P_t=\mu$, we have
		$\mu(f_\delta)=\delta\sum_{k<a}\mu(P_{k\delta}U)=0$.
		With $\|f_\delta\|_\infty\le2\|U\|_\infty$, (i) gives
		$\|u_j(Z_{j\ell})\|_{L^q}\lesssim_q\|U\|_\infty$. From $u_J=0$ and
		$u_j-P_\ell u_{j+1}=f_\delta$,
		$D_{j+1}\coloneqq W_j+u_{j+1}(Z_{(j+1)\ell})-u_j(Z_{j\ell})$ are martingale
		differences bounded in $L^q$ by $C\|U\|_\infty$. The
		Burkholder--Davis--Gundy inequality gives
		$\|\sum_{j<J}W_j\|_{L^q}=\|u_0(Z_0)+\sum_{j<J}D_{j+1}\|_{L^q}
		\lesssim_q(1+\sqrt J)\|U\|_\infty$.
		The remaining $m-Ja<a$ terms contribute at most
		$(a-1)\delta\|U\|_\infty\le\|U\|_\infty$. Since $J\le m\delta$,
		this proves \eqref{eq:additive-grid-bound}.

	\end{proof}
	\section{Filtering formulas and second moments of the slow scores}\label{app:filter-appendix}
	\subsection{Filtering the regime within its covariance group}\label{hg:filter}
	We obtain the likelihood of the position record by conditioning the
	joint likelihood on the observed positions. Parts~(a) and~(b) of
	Lemma~\ref{hg:group-filter} prove Proposition~\ref{prop:filter-likelihood}.
	Part~(c) gives the likelihood ratio used in Section~\ref{hg:slow-claims}.

	\paragraph*{Reference law and within-group regime filter}
	To construct the \emph{reference law} $\mathbb Q$ of
	$(X^{\mathbb Q},\Lambda^{\mathbb Q})$, draw
	$(X_0^{\mathbb Q},\Lambda_0^{\mathbb Q})\sim\varpi$ and start the autonomous
	Markov chain $\Lambda^{\mathbb Q}$ at $\Lambda_0^{\mathbb Q}$. For
	$i\in\mathcal P_g$ its off-diagonal rates are
	\[
	q_{ij}^{\mathbb Q}\coloneqq
	\begin{cases}
		1,& j\in\mathcal P_g,\ j\ne i,\\
		|\mathcal P_{g'}|^{-1},&j\in\mathcal P_{g'},\ g'\ne g .
	\end{cases}
	\]
	Write $G_t^{\mathbb Q}=g$ when $\Lambda_t^{\mathbb Q}\in\mathcal P_g$.
	With a Brownian motion $B^{\mathbb Q}$ independent of $(X_0^{\mathbb Q},\Lambda^{\mathbb Q})$,
	solve $\dd X_t^{\mathbb Q}=(A_t^{\mathbb Q})^{1/2}\dd B_t^{\mathbb Q}$, where
	$A_t^{\mathbb Q}\coloneqq A^{(G_{t-}^{\mathbb Q})}(X_t^{\mathbb Q})$.
	Let $\mathscr X_t^{\mathbb Q}\coloneqq\sigma(X_s^{\mathbb Q}:0\le s\le t)$
	with the usual augmentation.
	Under $\mathbb Q$ the rate from any regime in $g$ to each group $g'\ne g$
	is one, with uniform destination in $\mathcal P_{g'}$. The conditional law
	of $X^{\mathbb Q}$ given $(X_0^{\mathbb Q},\Lambda^{\mathbb Q})$ depends on
	$\Lambda^{\mathbb Q}$ only through $G^{\mathbb Q}$.

	With $v_i^\xi$ from Proposition~\ref{prop:filter-likelihood}(i),
	Girsanov's theorem and the counting-process likelihood formula give the
	likelihood of the candidate law $\Prob_\xi$ relative to $\mathbb Q$ through $t$,
	evaluated at $(X^{\mathbb Q},\Lambda^{\mathbb Q})$,
	\[
	\begin{aligned}
		\mathcal L_t^\xi
		&\coloneqq\exp\!\left\{\int_0^t v_{\Lambda_{s-}^{\mathbb Q}}^\xi(X_s^{\mathbb Q})^\top\dd X_s^{\mathbb Q}
		-\tfrac12\int_0^t\big|(A_s^{\mathbb Q})^{1/2}v_{\Lambda_{s-}^{\mathbb Q}}^\xi(X_s^{\mathbb Q})\big|^2\dd s\right\}\\
		&{}\times\exp\!\left\{\sum_i\int_0^t\mathbf1_{\{\Lambda_{s-}^{\mathbb Q}=i\}}
		\big(q_{ii}^\xi(X_s^{\mathbb Q})-q_{ii}^{\mathbb Q}\big)\dd s\right\}
		\prod_{i\ne j}\prod_{\substack{0<s\le t\\\Lambda_{s-}^{\mathbb Q}=i,\,\Lambda_s^{\mathbb Q}=j}}
		\frac{q_{ij}^\xi(X_s^{\mathbb Q})}{q_{ij}^{\mathbb Q}} .
	\end{aligned}
	\]
	For a position path $x$, let $\tau_R(x)\coloneqq\inf\{s:|x_s|\ge R\}$.
	Localization and nonexplosion give
	$\E_{\mathbb Q}[\mathcal L_t^\xi\mathbf1_{\{\tau_R(X^{\mathbb Q})>t\}}]
	=\Prob_\xi(\tau_R(X^\xi)>t)\to1$ as $R\to\infty$.

	Write $U_{t,i}^\xi(X^{\mathbb Q})$ for the weights in
	\eqref{eq:within-group-recursion} on the reference position record,
	with initial probabilities from $\varpi$ conditional on
	$(X_0^{\mathbb Q},G_0^{\mathbb Q})$. Write $L_t^\xi(X^{\mathbb Q})$
	for the position likelihood on that record. We omit the argument on $X$.

	Omit $\xi$ at $\xi_0$ in the predictors $\bar B_t^\xi,\bar Q_{gg',t}^\xi$.
	Recall the processes $W^X$ and $M_{gg'}^G$ from Step~1 of
	Section~\ref{hg:grid-slow}. Write
	$V_t^\xi\coloneqq A_t^{-1/2}(\bar B_t^\xi-\bar B_t)$ and
	$\varrho_{gg',t}^\xi\coloneqq\bar Q_{gg',t}^\xi/\bar Q_{gg',t}$.

	\begin{lemma}[Projection of the joint likelihood]\label{hg:group-filter}
		Assume \ref{ass:well-posedness}, \textup{\ref{ass:joint-lan}} and the covariance partition in \textup{\ref{ass:hidden-covariance-groups}} at $\eta_0$, and
		take $(\eta_0,\xi)$ in the parameter neighborhood of \textup{\ref{ass:joint-lan}}.

		\textup{(a)} On the reference record,
		\[
		\begin{aligned}
			U_{t,i}^\xi(X^{\mathbb Q})&=\E_{\mathbb Q}
			[\mathbf1_{\{\Lambda_t^{\mathbb Q}=i\}}\mathcal L_t^\xi\mid\mathscr X_t^{\mathbb Q}],\\
			L_t^\xi(X^{\mathbb Q})&=\sum_i U_{t,i}^\xi(X^{\mathbb Q})
			=\E_{\mathbb Q}[\mathcal L_t^\xi\mid\mathscr X_t^{\mathbb Q}].
		\end{aligned}
		\]
		On the observed record the within-group regime filter satisfies
		$\Pi_{t,i}^{\xi,\mathrm{fin}}=U_{t,i}^\xi(X)/L_t^\xi(X)$.

		\textup{(b)} On the candidate record $X^\xi$ under $\Prob_\xi$, the drift in the
		position filtration is $\bar B_t^\xi$ and the intensity of $N^G_{gg'}$
		is $\mathbf1_{\{G_{t-}=g\}}\bar Q_{gg',t}^\xi$.
		On the observed record $X$, the log likelihood satisfies
		(\ref{eq:position-likelihood}).

		\textup{(c)} Under $\Prob_{\xi_0}$, $W^X$ is a Brownian motion and the
		$M_{gg'}^G$ are martingales in $(\mathscr X_t^c)$. For every $T>0$,
		\begin{align}
			\log(L_T^\xi/L_T^{\xi_0})
			&=\int_0^T(V_t^\xi)^\top\dd W_t^X-\tfrac12\int_0^T|V_t^\xi|^2\dd t
			+\sum_{g\ne g'}\int_0^T\log \varrho_{gg',t}^\xi\,\dd M_{gg'}^G(t)\notag\\
			&\quad+\sum_{g\ne g'}\int_0^T\mathbf1_{\{G_{t-}=g\}}\bar Q_{gg',t}
			\{\log \varrho_{gg',t}^\xi-\varrho_{gg',t}^\xi+1\}\dd t .\label{hg:continuous-ratio}
		\end{align}
	\end{lemma}
	\begin{proof}
		\textup{(a)} Put $\widehat U_{t,i}\coloneqq
		\E_{\mathbb Q}[\mathbf1_{\{\Lambda_t^{\mathbb Q}=i\}}\mathcal L_t^\xi\mid\mathscr X_t^{\mathbb Q}]$.
		Between group changes, It\^o's formula expands
		$\mathbf1_{\{\Lambda_t^{\mathbb Q}=i\}}\mathcal L_t^\xi$ into the term
		$\mathbf1_{\{\Lambda_{t-}^{\mathbb Q}=i\}}\mathcal L_{t-}^\xi
		\{v_i^\xi(X_t^{\mathbb Q})^\top\dd X_t^{\mathbb Q}
		+(q_{ii}^\xi(X_t^{\mathbb Q})-q_{ii}^{\mathbb Q})\dd t\}$ and the jumps within the
		group into and out of $i$. Since the exit rates to each other group are
		constant across $\mathcal P_g$, conditioning on the group path preserves
		the unit rates between distinct states of $\mathcal P_g$ on each sojourn
		in $g$. Given $X_0^{\mathbb Q}$ and the path of $G^{\mathbb Q}$, we can
		therefore average over the internal chain in the integral against $X^{\mathbb Q}$.
		Its integrand becomes $\widehat U_{t-,i}v_i^\xi(X_t^{\mathbb Q})^\top$.
		In the following rate identities $q_{ij}^\xi$ is evaluated at $X_t^{\mathbb Q}$.
		Weighting the internal jumps and using
		$-q_{ii}^{\mathbb Q}=(|\mathcal P_g|-1)+(N_{\rm v}-1)$ gives the drift
		in (\ref{eq:within-group-recursion}) for $\widehat U$ through the identity
		\[
		\sum_{j\in\mathcal P_g\setminus\{i\}}q_{ji}^\xi\widehat U_{t,j}
		+\{q_{ii}^\xi-q_{ii}^{\mathbb Q}-(|\mathcal P_g|-1)\}\widehat U_{t,i}
		=\sum_{j\in\mathcal P_g}q_{ji}^\xi\widehat U_{t,j}+(N_{\rm v}-1)\widehat U_{t,i}.
		\]
		At an observed change $g\to g'$ the reference destination is uniform on
		$\mathcal P_{g'}$, and $\mathcal L^\xi$ is multiplied by
		$q_{ij}^\xi/q_{ij}^{\mathbb Q}=|\mathcal P_{g'}|q_{ij}^\xi$. Hence
		$\widehat U_{t,j}=\sum_iq_{ij}^\xi\widehat U_{t-,i}$. Both initial
		weights use $\varpi$, so uniqueness in (\ref{eq:within-group-recursion}) gives
		$\widehat U_{t,i}=U_{t,i}^\xi(X^{\mathbb Q})$. Summing over $i$ gives
		the conditional expectation of $\mathcal L_t^\xi$. For every bounded measurable
		function $f$ of the position record through $t$, the change of law gives
		\[
		\E_\xi[f(X^\xi)\mathbf1_{\{\Lambda_t^\xi=i\}}]
		=\E_{\mathbb Q}[f(X^{\mathbb Q})U_{t,i}^\xi(X^{\mathbb Q})].
		\]
		Summing over $i$ identifies $\sum_i U_{t,i}^\xi(X^{\mathbb Q})$ as the
		density $L_t^\xi(X^{\mathbb Q})$ of the law of $X^\xi_{[0,t]}$
		relative to that of $X^{\mathbb Q}_{[0,t]}$.
		Bayes' formula gives the conditional probabilities for $\Lambda_t^\xi$,
		which we evaluate on $X$.

		\textup{(b)} Under $\Prob_\xi$, projecting the drift of $X^\xi$ and
		the group transition intensities onto the position filtration gives
		$\bar B_t^\xi$ and $\mathbf1_{\{G_{t-}=g\}}\bar Q_{gg',t}^\xi$ by (a).
		On the observed record $X$, consider a sojourn in group $g$.
		The rows of $(q_{ij}^\xi)$ sum to zero, so
		$\sum_{i\in\mathcal P_g}\sum_{j\in\mathcal P_g}q_{ji}^\xi U_{t,j}^\xi
		=-L_t^\xi\sum_{g'\ne g}\bar Q_{gg',t}^\xi$. Also
		$\sum_iU_{t,i}^\xi v_i^\xi=L_t^\xi A_t^{-1}\bar B_t^\xi$. Summing
		(\ref{eq:within-group-recursion}) over $i$ therefore gives
		\[
		\dd L_t^\xi=L_{t-}^\xi\Big\{(\bar B_t^\xi)^\top A_t^{-1}\dd X_t
		-\sum_{g'\ne g}(\bar Q_{gg',t}^\xi-1)\dd t\Big\}
		\]
		between group changes and $L_t^\xi=\bar Q_{gg',t}^\xi L_{t-}^\xi$ at a
		change $g\to g'$. It\^o's formula and $L_0^\xi=1$ give
		(\ref{eq:position-likelihood}).

		\textup{(c)} By (b) at $\xi_0$, $W^X$ and $M_{gg'}^G$ are
		martingales, and $[W^X]_t=tI_d$ gives the Brownian property by L\'evy's
		characterization. Substituting
		\[
		\dd X_t=\bar B_t\dd t+A_t^{1/2}\dd W_t^X,\qquad
		\dd N_{gg'}^G=\dd M_{gg'}^G+\mathbf1_{\{G_{t-}=g\}}\bar Q_{gg',t}\dd t
		\]
		in the difference of (\ref{eq:position-likelihood}) at $\xi$ and $\xi_0$
		gives \eqref{hg:continuous-ratio}.
	\end{proof}
	\subsection{Second moments of the slow scores}\label{app:slow-score-moments}
	We use the slow scores $\mathsf S_{G,n}^Z$ and $\mathsf S_{G,n}^X$
	from \eqref{eq:hidden-projected-scores}. Write the Brownian and jump
	integrands of $S_G^{\rm full}$ as
	\[
	w_B(x,i)\coloneqq(\partial_\xi b_i)(x)^\top A_i(x)^{-1}\sigma_i(x),
	\qquad w_{ij}(x)\coloneqq\nabla_\xi\log q_{ij}(x),\quad i\ne j .
	\]

	\begin{lemma}[Second moments of the slow scores]\label{lem:slow-score-moments}
		Assume \ref{ass:well-posedness}--\ref{ass:hf-process} and
		\textup{\ref{ass:joint-lan}}, and let $T_n\to\infty$.
		\begin{enumerate}[label=(\roman*)]
			\item $\E\mathsf S_{G,n}^Z=0$, and the fourth moments of
			$\mathsf S_{G,n}^Z$ and $\mathsf S_{G,n}^X$ are uniformly bounded.
			\item $\E[\mathsf S_{G,n}^Z(\mathsf S_{G,n}^Z)^\top]\to\mathcal I_G$.
			\item Under the hypotheses of Proposition~\ref{prop:slow-experiment},
			$\E[\mathsf S_{G,n}^X(\mathsf S_{G,n}^X)^\top]\to\mathcal J_X$.
		\end{enumerate}
	\end{lemma}
	\begin{proof}
		(i) By \textup{\ref{ass:joint-lan}}, $|w_B(x,i)|\lesssim(1+|x|)^{m_b}$ and $|w_{ij}|\lesssim1$.
		Let $N_\Lambda(T)$ count the regime changes by time $T$. Its intensity
		is at most $(N-1)q^*$, so $\E N_\Lambda(T)^2\lesssim T+T^2$ by Poisson domination.
		The Burkholder--Davis--Gundy inequality and \textup{\ref{ass:joint-lan}} give
		\[
		\E|S_G^{\rm full}(T)|^4\lesssim
		T\int_0^T\E|w_B(Z_t)|^4\dd t+\E N_\Lambda(T)^2
		\lesssim T+T^2.
		\]
		Since $T_n\to\infty$, $\sup_n\E|\mathsf S_{G,n}^Z|^4<\infty$.
		The martingale $S_G^{\rm full}$ starts at zero, and conditional
		Jensen's inequality gives $\E|\mathsf S_{G,n}^X|^4\le\E|\mathsf S_{G,n}^Z|^4$.

		(ii) Let $J_G$ be the integrand in (\ref{eq:joint-grid-information}).
		For $J_G^{(M)}\coloneqq J_G\mathbf1_{\{\|J_G\|\le M\}}$,
		\ref{ass:hf-process} gives $\E J_G^{(M)}(Z_t)\to\mu(J_G^{(M)})$ as
		$t\to\infty$. Since $\sup_t\E\|J_G(Z_t)\|^2<\infty$ by
		\textup{\ref{ass:joint-lan}}, the truncation argument in
		Appendix~\ref{app:grid-frozen-tv} gives $\E J_G(Z_t)\to\mu(J_G)$.
		The martingale isometry and time averaging give
		\[
		\E[\mathsf S_{G,n}^Z(\mathsf S_{G,n}^Z)^\top]
		=T_n^{-1}\int_0^{T_n}\E J_G(Z_t)\dd t\to\mu(J_G)=\mathcal I_G .
		\]

		(iii) Proposition~\ref{prop:slow-experiment} gives
		$\mathsf S_{G,n}^X\Rightarrow\mathcal N(0,\mathcal J_X)$. By (i),
		$(|\mathsf S_{G,n}^X|^2)_n$ is uniformly integrable, so $\E[\mathsf S_{G,n}^X(\mathsf S_{G,n}^X)^\top]\to\mathcal J_X$.
	\end{proof}

\section{Proofs and computations for the three models}\label{app:models}
\subsection{Proof of Proposition~\ref{prop:model-information}}\label{app:model-verification}
\begin{proof}
	All three models have $d=1$, constant variances, constant switching rates and
	drifts $b_i(x)=-\alpha_ix+\delta_i$ with $\alpha_i>0$ and $\delta_i\in\R$.
	The MMOU model has $\delta_i=0$ and $A_i=c_i$. Run-and-tumble motion
	has $N=2$, $\alpha_i=\kappa$, $A_i=c$, $(\delta_1,\delta_2)=(-m,m)$ and
	$q_{12}=q_{21}=\lambda$. The active/passive model has $N=3$,
	$\alpha_i=\kappa$, $(\delta_1,\delta_2,\delta_3)=(-m,m,0)$, regime
	variances $(A_1,A_2,A_3)=(c_1,c_1,c_2)$ and the rates in \eqref{eq:ps-model}.

	\emph{Coefficient conditions.} The drift is affine in $x$ with
	$\partial_xb_i=-\alpha_i$, and the coefficients are polynomial in the
	parameters. On a compact box of positive parameters the variances and the
	switching rates are bounded above and away from zero. This gives
	\ref{ass:well-posedness} and the coefficient conditions in
	\textup{\ref{ass:joint-lan}}, with $m_b=1$.

	\emph{Lyapunov bounds and ergodicity.} Write $\mathcal A_\theta$
	and $P_t^\theta$ for the generator and transition semigroup of $Z^\theta$.
	For $V_q(x,i)\coloneqq1+x^{2q}$ and integers $q\ge1$, Young's inequality gives
	\[
	\mathcal A_\theta V_q(x,i)
	=-2q\alpha_i x^{2q}+2q\delta_i x^{2q-1}+q(2q-1)A_i x^{2q-2}
	\le-a_qV_q(x,i)+b_q
	\]
	for some $a_q,b_q>0$. The lower bound on $\alpha_i$ and the upper bounds on
	$|\delta_i|$ and $A_i$ give the same $a_q,b_q$ for every parameter in a
	small ball about $\theta_0$. It\^o's formula with localization gives
	$P_t^\theta V_q\le e^{-a_qt}V_q+b_q/a_q$. Integrating against $\varpi$ gives the
	moment bounds in \textup{\ref{ass:joint-lan}}. At $\theta_0$ and $q=1$, the Foster--Lyapunov criterion
	of \citet[Theorem~6.1]{MeynTweedie1993III} gives a unique invariant law
	$\mu$ with $\mu(V_1)<\infty$ and
	\[
	\|P_t((x,i),\cdot)-\mu\|_{\rm TV}\lesssim e^{-\kappa_{\rm erg}t}(1+x^2)
	\]
	for some $\kappa_{\rm erg}>0$. The compact-set hypothesis of this criterion
	follows from \citet[Theorems~1.7 and~1.12]{KunwaiZhu2020} and
	\citet[Theorem~6.2.5(ii)]{MeynTweedie2009}. Since $\E X_0^2<\infty$, this
	proves \ref{ass:hf-process} with $V_{\rm L}=C(1+x^2)$.

	\emph{Covariance groups.} In the MMOU model the variances $c_i$ are
	distinct on the box, so each regime forms its own group and
	$\delta_A=\min_{i\ne j}|c_i-c_j|>0$ at $\eta_0$. In run-and-tumble motion
	the two regimes share the variance $c$ and form one group. In the
	active/passive model, with $\eta=(c_1,c_2)$, regimes $1$ and $2$ have
	variance $c_1$ for every $\eta$ and regime $3$ has variance $c_2$, so the
	groups are $\{1,2\}$ and $\{3\}$ with $\delta_A=c_2-c_1>0$ at $\eta_0$.
	This gives \textup{\ref{ass:hidden-covariance-groups}}.

	\emph{Invariant law.} Consider the stationary process
	$Z^\mu=(X^\mu,\Lambda^\mu)$ of Section~\ref{sec:stationary-filter}. Its
	regime chain is autonomous with stationary law $\pi$ and independent of
	the Brownian motion. Put $W_{s,t}\coloneqq\exp(-\int_s^t\alpha_{\Lambda^\mu_r}\dd r)$
	for $s\le t$. Variation of constants and the conditional Gaussian formula
	of \citet[Section~2]{Huang2016} give
	\begin{equation}\label{eq:scalar-conditional-gaussian}
		X^\mu_t\mid(\Lambda^\mu_s)_{s\le t}\sim\mathcal N(M_t,Q_t),\quad
		M_t\coloneqq\int_{-\infty}^t W_{s,t}\delta_{\Lambda^\mu_s}\dd s,\quad
		Q_t\coloneqq\int_{-\infty}^t W_{s,t}^2A_{\Lambda^\mu_s}\dd s,
	\end{equation}
	with $|M_t|\le\max_i|\delta_i|/\min_i\alpha_i$ and
	$\min_i A_i/(2\max_i\alpha_i)\le Q_t\le\max_i A_i/(2\min_i\alpha_i)$.
	Writing $\varphi_v$ for the $\mathcal N(0,v)$ density, we obtain
	the density of $\mu_i$ as
	$\E_\mu[\mathbf1_{\{\Lambda^\mu_t=i\}}\varphi_{Q_t}(x-M_t)]$.
	It is positive because $\pi_i>0$ and continuous by the dominated
	convergence theorem. The bounds on $M_t$ and $Q_t$ give finite moments
	of every order. The regime marginal of $\mu$
	is $\pi$, so $\mu_i(\R)=\pi_i$.

	\emph{Information in the MMOU model.} Here $\eta=c$, $\partial_{c_a}A_i=\mathbf1_{\{i=a\}}$,
	$\partial_{\alpha_l}b_i=-x\mathbf1_{\{i=l\}}$ and
	$\partial_{\gamma_{ab}}q_{ij}=\mathbf1_{\{(i,j)=(a,b)\}}$. Substitution in
	\eqref{eq:calibration-information-bound} and
	\eqref{eq:joint-grid-information} gives the diagonal matrices
	\[
	\mathcal I_C=\diag\Bigl(\frac{\pi_i}{2c_i^2}\Bigr)_i,\qquad
	\mathcal I_G=\diag\Bigl(\Bigl(\frac{\int x^2\mu_i(\dd x)}{c_i}\Bigr)_i,
	\Bigl(\frac{\pi_i}{\gamma_{ij}}\Bigr)_{i\ne j}\Bigr),
	\]
	which are positive definite because each $\mu_i$ has a positive density.
	Under complete separation Theorem~\ref{thm:hidden-grid-lan} gives
	$\mathcal J_X=\mathcal I_G$, so $\mathcal I_X=\mathcal I$, and inversion gives
	the stated formula.

	\emph{Information in run-and-tumble motion.} Here
	$\partial_cA_i=1$, so $\mathcal I_C=1/(2c^2)$. With
	$(\varepsilon_1,\varepsilon_2)\coloneqq(-1,1)$ we have
	$\partial_\kappa b_i=-x$, $\partial_mb_i=\varepsilon_i$, $\partial_\lambda b_i=0$
	and $\partial_\lambda q_{12}=\partial_\lambda q_{21}=1$, so
	\eqref{eq:joint-grid-information} gives
	\[
	\mathcal I_G=\frac1c\begin{pmatrix}
	\E_\mu[(X^\mu_0)^2]&-\E_\mu[\varepsilon_{\Lambda^\mu_0}X^\mu_0]&0\\
	-\E_\mu[\varepsilon_{\Lambda^\mu_0}X^\mu_0]&1&0\\
	0&0&0\end{pmatrix}
	+\diag(0,0,1/\lambda).
	\]
	In \eqref{eq:scalar-conditional-gaussian},
	$M_t=m\int_{-\infty}^te^{-\kappa(t-s)}\varepsilon_{\Lambda^\mu_s}\dd s$ and
	$Q_t=c/(2\kappa)$, so $X^\mu_0=M_0+Y_0$ with
	$Y_0\sim\mathcal N(0,c/(2\kappa))$ independent of the regime history.
	The pair $(M,\Lambda^\mu)$ is a stationary Markov process with
	$\dd M_t=(-\kappa M_t+m\varepsilon_{\Lambda^\mu_t})\dd t$, and the sign
	$\varepsilon_{\Lambda^\mu}$ reverses at rate $\lambda$. Since $M$ is
	bounded, the stationary means of its generator applied to $y^2$ and
	$\varepsilon_iy$ vanish, giving
	\[
	-2\kappa\E_\mu M_0^2+2m\E_\mu[\varepsilon_{\Lambda^\mu_0}M_0]=0,\qquad
	-(\kappa+2\lambda)\E_\mu[\varepsilon_{\Lambda^\mu_0}M_0]+m=0 .
	\]
	Hence $\E_\mu[\varepsilon_{\Lambda^\mu_0}X^\mu_0]
	=\E_\mu[\varepsilon_{\Lambda^\mu_0}M_0]=m/(\kappa+2\lambda)$ and
	$\E_\mu[(X^\mu_0)^2]=c/(2\kappa)+m^2/\{\kappa(\kappa+2\lambda)\}$, which gives the
	stated $\mathcal I_G$. Its upper left $2\times2$ block has determinant
	\[
	\frac1{2c\kappa}+\frac{m^2}{c^2(\kappa+2\lambda)}
	\Bigl(\frac1\kappa-\frac1{\kappa+2\lambda}\Bigr)>0,
	\]
	so $\mathcal I_G\succ0$.
\end{proof}

\subsection{Computation for run-and-tumble motion}\label{app:num-information}
For each parameter setting in Table~\ref{tab:relative-information},
we use $\mathcal I_G$ from Proposition~\ref{prop:model-information}.
With one covariance group only the predicted drift contributes to
\eqref{eq:hidden-slow-information}. We approximate this term on 256
independent paths of length $1{,}200$ at mesh $\Delta_n=1/400$.
We use the same seeds across settings. Starting from $X_0=0$ and
$\Lambda_0=1$, we simulate the reversal times and use the exact
Gaussian transitions between reversals.

Let $H_k$ approximate the conditional mean of the propulsion sign
$\varepsilon_{\Lambda_{t_k}}$ given the positions through $t_k$.
The symmetric splitting applies the transition of the regime chain
over half an interval on either side of the observation update.
Starting from $H_0\coloneqq0$, we use
\[
\begin{aligned}
	a&\coloneqq e^{-\lambda\Delta_n},\qquad
	U_k\coloneqq\tanh\!\left[\frac{m}{c}\left\{\Delta_kX+
	\frac{\kappa\Delta_n}{2}(X_{t_k}+X_{t_{k+1}})\right\}\right],\\
	H_{k+1}&\coloneqq a\,\frac{aH_k+U_k}{1+aH_kU_k}.
\end{aligned}
\]
For $\xi=(\kappa,m,\lambda)^\top$, differentiating this recursion
with the positions fixed and $\partial_\xi H_0=0$ gives the gradient
of the predicted drift,
\[
D_{n,k}\coloneqq\partial_\xi(-\kappa X_{t_k}+mH_k)
=(-X_{t_k},H_k,0)^\top+m\,\partial_\xi H_k .
\]
After discarding the first 40 time units of each path, we average
$D_{n,k}D_{n,k}^\top/c$ over all remaining left endpoints and all paths.
At $(c,\kappa,m,\lambda)=(1,1,2,1/4)$ this gives
\[
\widehat{\mathcal J}_X=
\begin{pmatrix}
2.68913&-1.30363&0.36187\\
-1.30363&0.88819&-0.20491\\
0.36187&-0.20491&2.07358
\end{pmatrix},
\]
with eigenvalues $0.204171$, $1.952104$ and $3.494627$. The diagonals of
$\mathcal I_G^{-1}$ and $\widehat{\mathcal J}_X^{-1}$ are, respectively,
\[
(0.720,\,2.280,\,0.250)\qquad\text{and}\qquad(1.292,\,3.909,\,0.495).
\]
Dividing by $T_n$ gives the variance bounds for joint estimation.

The leave-one-path-out jackknife gives Monte Carlo standard errors below $0.012$ for
the variance ratios and $0.2$ percentage points for the information fractions.
Changing the filter mesh to $1/200$ or the discarded initial time to $100$
changes every variance ratio by less than $0.004$.

\subsection{Proof of Proposition~\ref{prop:ps-information}}\label{app:ps-information}
\begin{proof}
	\emph{Stationary moments.} Let $\mathcal A$ be the generator,
	\[
	\mathcal Af(x,i)=b_i(x)f'(x,i)+\tfrac12 A_i f''(x,i)
	+\sum_{j\ne i}q_{ij}\{f(x,j)-f(x,i)\}.
	\]
	For $f$ polynomial in $x$, It\^o's formula under the stationary law gives
	$\E_\mu f(Z_t^\mu)-\E_\mu f(Z_0^\mu)=t\,\mu(\mathcal Af)$, because $\mu$
	has moments of every order (Proposition~\ref{prop:model-information}) and
	the stochastic integral is a martingale. Hence $\mu(\mathcal Af)=0$.
	Write $J(i)\coloneqq\varepsilon_i$ and $H(i)\coloneqq\varepsilon_i^2$
	for $\varepsilon\coloneqq(-1,1,0)$. Then $b_i=-\kappa x+m\varepsilon_i$ and
	\[
	\begin{aligned}
		\mathcal AH&=-rH+s(1-H),\\
		\mathcal A(xJ)&=-(\kappa+2\lambda+r)xJ+mH,\\
		\mathcal A(x^2H)&=-(2\kappa+r)x^2H+s\,x^2(1-H)+2m\,xJ+c_1H,\\
		\mathcal A\{x^2(1-H)\}&=r\,x^2H-(2\kappa+s)x^2(1-H)+c_2(1-H).
	\end{aligned}
	\]
	Taking $\mu$-expectations gives the moments in (i).

	\emph{Information with observed regimes.} Here $\partial_{c_1}A_i=H(i)$,
	$\partial_{c_2}A_i=1-H(i)$, $\partial_\kappa b_i=-x$,
	$\partial_mb_i=\varepsilon_i$, $\partial_\lambda q_{12}=\partial_\lambda q_{21}=1$,
	$\partial_rq_{13}=\partial_rq_{23}=1$ and $\partial_sq_{31}=\partial_sq_{32}=1/2$,
	and every other derivative of the coefficients vanishes. Each rate
	depends on one parameter only, so the switching part of
	\eqref{eq:joint-grid-information} is diagonal, with entries
	$(\pi_1+\pi_2)/\lambda=b_0/\lambda$, $(\pi_1+\pi_2)/r=b_0/r$ and
	$2\pi_3(1/2)^2/(s/2)=d_0/s$. The drift part has entries
	$\E[X^2H]/c_1+\E[X^2(1-H)]/c_2$, $-\E[XJ]/c_1$ and $\E[H]/c_1$ in the
	$(\kappa,m)$ block. Substitution in \eqref{eq:calibration-information-bound}
	gives $\mathcal I_C$. The $(\kappa,m)$ block of $\mathcal I_G^{\rm dr}$ has
	determinant
	$b_0d_2/(c_1c_2)+(b_0b_2-e^2)/c_1^2$, which is positive because
	$e^2=\E[XJ]^2\le\E[X^2H]\,\E[H]=b_0b_2$ by the Cauchy--Schwarz
	inequality and $d_2>0$.

	\emph{The filter.} In \eqref{eq:within-group-recursion}, for $i\in\{1,2\}$,
	\[
	\sum_{j\in\{1,2\}}q_{ji}^\xi U_{t,j}^\xi+(N_{\mathrm v}-1)U_{t,i}^\xi
	=\lambda U_{t,3-i}^\xi-\lambda U_{t,i}^\xi+(1-r)U_{t,i}^\xi .
	\]
	The last term multiplies $(U_{t,1}^\xi,U_{t,2}^\xi)$ by the common factor
	$e^{(1-r)(t-\tau)}$ after a time $\tau$ and leaves the normalized weights
	unchanged. At an entry into the active group, the jump in
	\eqref{eq:within-group-recursion} gives
	$U_{t,1}^\xi=U_{t,2}^\xi=(s/2)U_{t-,3}^\xi$, so the filter restarts from
	$(1/2,1/2)$. On the passive group the filter is the point mass at $3$.
	Thus the filter started at time $a$ from the uniform prior on
	$\mathcal P_{G_a}$ does not depend on $(r,s)$, and by
	Proposition~\ref{hg:stationary-filter} neither does the stationary filter.
	On $\{G_{0-}^\mu=1\}$ we have
	$\bar Q_{12,0}^{\xi,\infty}=\sum_{i=1}^2\Pi_{0-,i}^{\xi,\infty}q_{i3}^\xi=r$.
	On $\{G_{0-}^\mu=2\}$ we have
	$\bar Q_{21,0}^{\xi,\infty}=q_{31}^\xi+q_{32}^\xi=s$. This proves (ii).

	\emph{Information with hidden regimes.} By (ii),
	$\partial_r\bar B_0^{\xi,\infty}=\partial_s\bar B_0^{\xi,\infty}=0$.
	The rate term in \eqref{eq:hidden-slow-information} contributes
	$\diag(b_0/r,d_0/s)$ in $(r,s)$ and zero elsewhere. On the passive group
	the predicted drift \mbox{$\bar B^{\xi,\infty}_0=-\kappa X_0^\mu$} has
	gradient $(-X_0^\mu,0,0)^\top$ in $(\kappa,m,\lambda)$.
	Substitution in \eqref{eq:hidden-slow-information},
	with $\Prob_\mu(G_0^\mu=1)=b_0$ and $\E_\mu[(X_0^\mu)^2\mathbf1_{\{G_0^\mu=2\}}]=d_2$,
	gives the formula for $\mathcal J_X$ in (iii). The blocks of
	$\mathcal I_G$ and $\mathcal J_X$ for $(r,s)$ agree, and both matrices
	are block diagonal. If $\mathcal J_X^{\rm dr}\succ0$, the
	$(c_1,c_2,r,s)$ diagonal entries of $\mathcal I_X^{-1}$ and
	$\mathcal I^{-1}$ are those of $\mathcal I_C^{-1}$ and
	$\diag(r/b_0,s/d_0)$.
\end{proof}

\subsection{Computation for the active/passive model}\label{app:num-ps}
By Proposition~\ref{prop:ps-information}(iii), only the active part of
$\mathcal J_X^{\rm dr}$ in Table~\ref{tab:ps-information} requires simulation. At $\theta_*=(1,2,1,1,1,1,1)$,
$b_0=d_0=1/2$, $e=1/8$, $b_2=13/32$ and $d_2=15/32$, so that
\[
\mathcal I_G^{\rm dr}=
\begin{pmatrix}
	41/64&-1/8&0\\-1/8&1/2&0\\0&0&1/2
\end{pmatrix},\qquad
\diag\{(\mathcal I_G^{\rm dr})^{-1}\}=(64/39,\,82/39,\,2).
\]
Starting from $X_0=0$ and $\Lambda_0=1$, we simulate $256$ independent
paths of length $1{,}200$ at mesh $\Delta_n=1/400$, using the exact
regime chain and the exact Gaussian transitions between switches.
We read the covariance group path from the simulated chain, since
quadratic variation identifies this path under continuous observation.
Within each active period we use the recursion and the gradient
$D_{n,k}$ of Appendix~\ref{app:num-information} with $c=c_1$, setting $H_k$ and its
derivatives with respect to $(\kappa,m,\lambda)$ to zero at the first
grid point of the period. After discarding the first $40$ time units
of each path, we average $\mathbf1_{\{G_{t_k}=1\}}D_{n,k}D_{n,k}^\top/c_1$
over all remaining left endpoints and all paths, and add
$(15/64)e_1e_1^\top$. This gives
\[
\widehat{\mathcal J}_X^{\rm dr}=
\begin{pmatrix}
	0.5359491 & -0.1732243 & 0.0386646\\
	-0.1732243 & 0.1971284 & -0.0300141\\
	0.0386646 & -0.0300141 & 0.0140422
\end{pmatrix},
\]
with eigenvalues $0.008924$, $0.125626$ and $0.612570$. The diagonal entries
of its inverse are $2.719$, $8.782$ and $110.148$.
The generalized eigenvalues of $(\widehat{\mathcal J}_X^{\rm dr},\mathcal I_G^{\rm dr})$
are $1.8\%$, $29.0\%$ and $87.2\%$.

The leave-one-path-out jackknife gives Monte Carlo standard errors of
$0.0025$, $0.0089$ and $0.1811$ for the variance ratios of
$\kappa$, $m$ and $\lambda$, respectively, and below $0.20$ percentage
points for the information fractions. On the same paths, changing the
filter mesh to $1/200$ or discarding the first $100$ time units
changes each variance ratio by less than $0.15\%$.

\phantomsection
\addcontentsline{toc}{section}{Statement on AI use}
\section*{Statement on AI use}
During the preparation of this work the author used GPT-6 Astra and
OpenAI Codex to assist with literature searches, proof strategies, proof checking, editing the text,
designing simulation codes, and
preparing tables and figures. After using these tools, the author reviewed
and edited the content as necessary and takes full responsibility for
the content of the publication.

\phantomsection

\end{document}